\pdfoutput=1
\RequirePackage{fix-cm}
\documentclass[a4paper,reqno]{amsart}

\usepackage[margin=1.06in]{geometry}
\usepackage{amsmath,amssymb,amsthm}
\usepackage[expansion=false]{microtype}
\usepackage{enumitem}
\usepackage{mathtools}
\usepackage{booktabs}
\usepackage{float}
\usepackage{tikz}
\usetikzlibrary{arrows.meta}
\usepackage[hidelinks]{hyperref}

\usepackage{csquotes}

\theoremstyle{plain}
\newtheorem{theorem}{Theorem}[section]
\newtheorem{proposition}[theorem]{Proposition}

\newtheorem{corollary}[theorem]{Corollary}
\newtheorem{lemma}[theorem]{Lemma}

\newtheorem{question}[theorem]{Question}

\theoremstyle{definition}

\newtheorem{example}[theorem]{Example}

\newtheorem{remark}[theorem]{Remark}

\newcommand{\ints}{\mathbb{Z}}
\newcommand{\nats}{\mathbb{N}}

\newcommand{\abs}[1]{\left\lvert#1\right\rvert}
\newcommand{\lesslex}{<_{\text{lex}}}
\newcommand{\leqlex}{\leq_{\text{lex}}}
\newcommand{\lesscolex}{<_{\text{sq}}}
\newcommand{\leqcolex}{\leq_{\text{sq}}}

\newcommand{\symdif}{\bigtriangleup}

\newcommand{\F}{\mathcal{F}}
\newcommand{\G}{\mathcal{G}}
\newcommand{\A}{\mathcal{A}}
\newcommand{\B}{\mathcal{B}}
\newcommand{\D}{\mathcal{D}}
\newcommand{\U}{\mathcal{U}}

\newcommand{\down}[1]{#1^{\downarrow}}
\newcommand{\up}[1]{#1^{\uparrow}}
\newcommand{\ud}[1]{#1^{\updownarrow}}

\newcommand{\Isq}[1]{\mathcal{I}^{\mathrm{sq}}_{#1}}
\newcommand{\Irl}[1]{\mathcal{I}^{\mathrm{lex}}_{#1}}

\newcommand{\HH}{\mathcal{H}}

\newcommand{\aifig}{}
\colorlet{DarkGreen}{green!70!black}
\tikzset{c4node/.style={rounded corners=1.5pt,draw=black!45,fill=white,inner sep=1.2pt,minimum width=6.4mm,minimum height=3.2mm,font=\tiny},
         c4num/.style={font=\tiny,inner sep=0pt,text=black},
         c4edge/.style={black!80,line width=1.4pt}}

\expandafter\def\csname cfgrid@6\endcsname{%
\fill[blue!9](7,0)rectangle+(1,1);%
\fill[blue!9](3,0)rectangle+(1,1);%
\fill[blue!9](5,0)rectangle+(1,1);%
\fill[red!50](1,0)rectangle+(1,1);%
\fill[blue!9](6,0)rectangle+(1,1);%
\fill[blue!9](2,0)rectangle+(1,1);%
\fill[blue!9](4,0)rectangle+(1,1);%
\fill[blue!50](0,0)rectangle+(1,1);%
\fill[blue!9](7,1)rectangle+(1,1);%
\fill[blue!9](3,1)rectangle+(1,1);%
\fill[blue!9](5,1)rectangle+(1,1);%
\fill[blue!50](1,1)rectangle+(1,1);%
\fill[blue!9](6,1)rectangle+(1,1);%
\fill[red!80](2,1)rectangle+(1,1);%
\fill[blue!9](4,1)rectangle+(1,1);%
\fill[blue!50](0,1)rectangle+(1,1);%
\fill[red!10](1,2)rectangle+(1,1);%
\fill[red!10](0,2)rectangle+(1,1);%
\fill[red!10](1,3)rectangle+(1,1);%
\fill[red!30](2,3)rectangle+(1,1);%
\fill[red!10](0,3)rectangle+(1,1);%
\fill[red!10](1,4)rectangle+(1,1);%
\fill[red!10](0,4)rectangle+(1,1);%
\fill[red!10](1,5)rectangle+(1,1);%
\fill[red!30](2,5)rectangle+(1,1);%
\fill[red!10](0,5)rectangle+(1,1);%
\fill[red!10](1,6)rectangle+(1,1);%
\fill[red!10](0,6)rectangle+(1,1);%
\fill[red!10](1,7)rectangle+(1,1);%
\fill[red!30](2,7)rectangle+(1,1);%
\fill[red!10](0,7)rectangle+(1,1);%
\pgftext[at=\pgfpointxy{0.5}{0.5}]{\scriptsize 1}%
\pgftext[at=\pgfpointxy{1.5}{0.5}]{\scriptsize 2}%
\pgftext[at=\pgfpointxy{1.5}{1.5}]{\scriptsize 3}%
\pgftext[at=\pgfpointxy{0.5}{1.5}]{\scriptsize 4}%
\pgftext[at=\pgfpointxy{2.5}{1.5}]{\scriptsize\color{white}\textbf{5}}}

\expandafter\def\csname cfhasse@6\endcsname{%
\draw[c4edge](-1.0,1.05)--(-1.0,2.1);%
\draw[c4edge](-1.0,1.05)--(0.0,2.1);%
\draw[c4edge](-1.0,2.1)--(0.0,3.1500000000000004);%
\draw[c4edge](0.0,2.1)--(0.0,3.1500000000000004);%
\draw[c4edge](1.0,2.1)--(0.0,3.1500000000000004);%
\node[c4node,fill=blue!9] at(0.0,0.0){1};%
\node[c4node,fill=red!50] at(-1.0,1.05){12};%
\node[c4num] at(-0.6799999999999999,1.3800000000000001){2};%
\node[c4node,fill=blue!9] at(0.0,1.05){13};%
\node[c4node,fill=blue!50] at(-1.0,2.1){123};%
\node[c4num] at(-0.6799999999999999,2.43){1};%
\node[c4node,fill=blue!9] at(1.0,1.05){14};%
\node[c4node,fill=blue!50] at(0.0,2.1){124};%
\node[c4num] at(0.32,2.43){3};%
\node[c4node,fill=red!80] at(1.0,2.1){\color{white}\textbf{134}};%
\node[c4num] at(1.32,2.43){5};%
\node[c4node,fill=blue!50] at(0.0,3.1500000000000004){1234};%
\node[c4num] at(0.32,3.4800000000000004){4};%
\node[c4node,fill=red!10] at(2.6,2.1){125};%
\node[c4node,fill=red!10] at(2.6,3.1500000000000004){1235};%
\node[c4node,fill=red!10] at(3.6,3.1500000000000004){1245};%
\node[c4node,fill=red!30] at(4.6,3.1500000000000004){1345};%
\node[c4node,fill=red!10] at(3.6,4.2){12345};}

\expandafter\def\csname cfgrid@13\endcsname{%
\fill[blue!9](7,0)rectangle+(1,1);%
\fill[red!80](3,0)rectangle+(1,1);%
\fill[blue!9](5,0)rectangle+(1,1);%
\fill[red!50](1,0)rectangle+(1,1);%
\fill[blue!9](6,0)rectangle+(1,1);%
\fill[red!50](2,0)rectangle+(1,1);%
\fill[blue!9](4,0)rectangle+(1,1);%
\fill[blue!50](0,0)rectangle+(1,1);%
\fill[blue!9](7,1)rectangle+(1,1);%
\fill[red!50](3,1)rectangle+(1,1);%
\fill[blue!9](5,1)rectangle+(1,1);%
\fill[blue!50](1,1)rectangle+(1,1);%
\fill[blue!9](6,1)rectangle+(1,1);%
\fill[red!50](2,1)rectangle+(1,1);%
\fill[blue!9](4,1)rectangle+(1,1);%
\fill[blue!50](0,1)rectangle+(1,1);%
\fill[blue!9](7,2)rectangle+(1,1);%
\fill[red!50](3,2)rectangle+(1,1);%
\fill[blue!9](5,2)rectangle+(1,1);%
\fill[blue!50](1,2)rectangle+(1,1);%
\fill[blue!9](6,2)rectangle+(1,1);%
\fill[blue!50](2,2)rectangle+(1,1);%
\fill[blue!9](4,2)rectangle+(1,1);%
\fill[blue!50](0,2)rectangle+(1,1);%
\fill[red!10](3,3)rectangle+(1,1);%
\fill[red!10](1,3)rectangle+(1,1);%
\fill[red!10](2,3)rectangle+(1,1);%
\fill[red!10](0,3)rectangle+(1,1);%
\fill[red!30](3,4)rectangle+(1,1);%
\fill[red!10](1,4)rectangle+(1,1);%
\fill[red!10](2,4)rectangle+(1,1);%
\fill[red!10](0,4)rectangle+(1,1);%
\fill[red!10](3,5)rectangle+(1,1);%
\fill[red!10](1,5)rectangle+(1,1);%
\fill[red!10](2,5)rectangle+(1,1);%
\fill[red!10](0,5)rectangle+(1,1);%
\fill[red!10](3,6)rectangle+(1,1);%
\fill[red!10](1,6)rectangle+(1,1);%
\fill[red!10](2,6)rectangle+(1,1);%
\fill[red!10](0,6)rectangle+(1,1);%
\fill[red!10](3,7)rectangle+(1,1);%
\fill[red!10](1,7)rectangle+(1,1);%
\fill[red!10](2,7)rectangle+(1,1);%
\fill[red!10](0,7)rectangle+(1,1);%
\pgftext[at=\pgfpointxy{0.5}{0.5}]{\scriptsize 1}%
\pgftext[at=\pgfpointxy{1.5}{0.5}]{\scriptsize 2}%
\pgftext[at=\pgfpointxy{1.5}{1.5}]{\scriptsize 3}%
\pgftext[at=\pgfpointxy{0.5}{1.5}]{\scriptsize 4}%
\pgftext[at=\pgfpointxy{2.5}{1.5}]{\scriptsize 5}%
\pgftext[at=\pgfpointxy{2.5}{0.5}]{\scriptsize 6}%
\pgftext[at=\pgfpointxy{1.5}{2.5}]{\scriptsize 7}%
\pgftext[at=\pgfpointxy{2.5}{2.5}]{\scriptsize 8}%
\pgftext[at=\pgfpointxy{0.5}{2.5}]{\scriptsize 9}%
\pgftext[at=\pgfpointxy{3.5}{1.5}]{\scriptsize 10}%
\pgftext[at=\pgfpointxy{3.5}{2.5}]{\scriptsize 11}%
\pgftext[at=\pgfpointxy{3.5}{0.5}]{\scriptsize\color{white}\textbf{12}}}

\expandafter\def\csname cfhasse@13\endcsname{%
\draw[c4edge](0.0,0.0)--(-1.0,1.05);%
\draw[c4edge](0.0,0.0)--(0.0,1.05);%
\draw[c4edge](0.0,0.0)--(1.0,1.05);%
\draw[c4edge](0.0,0.0)--(3.6,1.05);%
\draw[c4edge](-1.0,1.05)--(-1.0,2.1);%
\draw[c4edge](-1.0,1.05)--(0.0,2.1);%
\draw[c4edge](-1.0,1.05)--(2.6,2.1);%
\draw[c4edge](0.0,1.05)--(-1.0,2.1);%
\draw[c4edge](0.0,1.05)--(1.0,2.1);%
\draw[c4edge](0.0,1.05)--(3.6,2.1);%
\draw[c4edge](-1.0,2.1)--(0.0,3.1500000000000004);%
\draw[c4edge](-1.0,2.1)--(2.6,3.1500000000000004);%
\draw[c4edge](1.0,1.05)--(0.0,2.1);%
\draw[c4edge](1.0,1.05)--(1.0,2.1);%
\draw[c4edge](0.0,2.1)--(0.0,3.1500000000000004);%
\draw[c4edge](1.0,2.1)--(0.0,3.1500000000000004);%
\draw[c4edge](3.6,1.05)--(2.6,2.1);%
\draw[c4edge](3.6,1.05)--(3.6,2.1);%
\draw[c4edge](2.6,2.1)--(2.6,3.1500000000000004);%
\draw[c4edge](3.6,2.1)--(2.6,3.1500000000000004);%
\node[c4node,fill=red!80] at(0.0,0.0){\color{white}\textbf{1}};%
\node[c4num] at(0.32,0.33){12};%
\node[c4node,fill=red!50] at(-1.0,1.05){12};%
\node[c4num] at(-0.6799999999999999,1.3800000000000001){2};%
\node[c4node,fill=red!50] at(0.0,1.05){13};%
\node[c4num] at(0.32,1.3800000000000001){6};%
\node[c4node,fill=blue!50] at(-1.0,2.1){123};%
\node[c4num] at(-0.6799999999999999,2.43){1};%
\node[c4node,fill=red!50] at(1.0,1.05){14};%
\node[c4num] at(1.32,1.3800000000000001){10};%
\node[c4node,fill=blue!50] at(0.0,2.1){124};%
\node[c4num] at(0.32,2.43){3};%
\node[c4node,fill=red!50] at(1.0,2.1){134};%
\node[c4num] at(1.32,2.43){5};%
\node[c4node,fill=blue!50] at(0.0,3.1500000000000004){1234};%
\node[c4num] at(0.32,3.4800000000000004){4};%
\node[c4node,fill=red!50] at(3.6,1.05){15};%
\node[c4num] at(3.92,1.3800000000000001){11};%
\node[c4node,fill=blue!50] at(2.6,2.1){125};%
\node[c4num] at(2.92,2.43){7};%
\node[c4node,fill=blue!50] at(3.6,2.1){135};%
\node[c4num] at(3.92,2.43){8};%
\node[c4node,fill=blue!50] at(2.6,3.1500000000000004){1235};%
\node[c4num] at(2.92,3.4800000000000004){9};%
\node[c4node,fill=red!10] at(4.6,2.1){145};%
\node[c4node,fill=red!10] at(3.6,3.1500000000000004){1245};%
\node[c4node,fill=red!10] at(4.6,3.1500000000000004){1345};%
\node[c4node,fill=red!10] at(3.6,4.2){12345};}

\newcommand{\cubefourgrid}[1]{%
\begin{tikzpicture}[x=0.52cm,y=0.52cm]
  \csname cfgrid@#1\endcsname
  \foreach \t in {1,...,7}{\draw[gray!50,very thin] (\t,0)--(\t,8); \draw[gray!50,very thin] (0,\t)--(8,\t);}
  \draw[thick] (0,0) rectangle (8,8);
  \draw[very thick,DarkGreen] (0,0) rectangle (4,4);
  \node[below,font=\tiny] at (0.5,-0.05) {$123$};
  \node[below,font=\tiny] at (1.5,-0.05) {$12$};
  \node[below,font=\tiny] at (2.5,-0.05) {$13$};
  \node[below,font=\tiny] at (3.5,-0.05) {$1$};
  \node[below,font=\tiny] at (4.5,-0.05) {$23$};
  \node[below,font=\tiny] at (5.5,-0.05) {$2$};
  \node[below,font=\tiny] at (6.5,-0.05) {$3$};
  \node[below,font=\tiny] at (7.5,-0.05) {$\emptyset$};
  \node[left,font=\tiny] at (-0.05,0.5) {$\emptyset$};
  \node[left,font=\tiny] at (-0.05,1.5) {$4$};
  \node[left,font=\tiny] at (-0.05,2.5) {$5$};
  \node[left,font=\tiny] at (-0.05,3.5) {$45$};
  \node[left,font=\tiny] at (-0.05,4.5) {$6$};
  \node[left,font=\tiny] at (-0.05,5.5) {$46$};
  \node[left,font=\tiny] at (-0.05,6.5) {$56$};
  \node[left,font=\tiny] at (-0.05,7.5) {$456$};
  \node[font=\scriptsize] at (4,-1.05) {$z$: $A\cap\{1,2,3\}$ in lex order};
  \node[font=\scriptsize,rotate=90] at (-1.25,4) {$z'$: $A\cap\{4,5,6\}$ squashed};
\end{tikzpicture}}

\newcommand{\cubefourhasse}[1]{%
\begin{tikzpicture}[x=0.82cm,y=0.9cm]
  \node[font=\scriptsize] at (0,-0.6) {$\color{black!55}5\notin A$};
  \node[font=\scriptsize] at (3.6,0.45) {$\color{black!55}5\in A$};
  \draw[black!40] (0.0,0.0)--(-1.0,1.05);
  \draw[black!40] (0.0,0.0)--(0.0,1.05);
  \draw[black!40] (0.0,0.0)--(1.0,1.05);
  \draw[black!25,dashed] (0.0,0.0)--(3.6,1.05);
  \draw[black!40] (-1.0,1.05)--(-1.0,2.1);
  \draw[black!40] (-1.0,1.05)--(0.0,2.1);
  \draw[black!25,dashed] (-1.0,1.05)--(2.6,2.1);
  \draw[black!40] (0.0,1.05)--(-1.0,2.1);
  \draw[black!40] (0.0,1.05)--(1.0,2.1);
  \draw[black!25,dashed] (0.0,1.05)--(3.6,2.1);
  \draw[black!40] (-1.0,2.1)--(0.0,3.1500000000000004);
  \draw[black!25,dashed] (-1.0,2.1)--(2.6,3.1500000000000004);
  \draw[black!40] (1.0,1.05)--(0.0,2.1);
  \draw[black!40] (1.0,1.05)--(1.0,2.1);
  \draw[black!25,dashed] (1.0,1.05)--(4.6,2.1);
  \draw[black!40] (0.0,2.1)--(0.0,3.1500000000000004);
  \draw[black!25,dashed] (0.0,2.1)--(3.6,3.1500000000000004);
  \draw[black!40] (1.0,2.1)--(0.0,3.1500000000000004);
  \draw[black!25,dashed] (1.0,2.1)--(4.6,3.1500000000000004);
  \draw[black!25,dashed] (0.0,3.1500000000000004)--(3.6,4.2);
  \draw[black!40] (3.6,1.05)--(2.6,2.1);
  \draw[black!40] (3.6,1.05)--(3.6,2.1);
  \draw[black!40] (3.6,1.05)--(4.6,2.1);
  \draw[black!40] (2.6,2.1)--(2.6,3.1500000000000004);
  \draw[black!40] (2.6,2.1)--(3.6,3.1500000000000004);
  \draw[black!40] (3.6,2.1)--(2.6,3.1500000000000004);
  \draw[black!40] (3.6,2.1)--(4.6,3.1500000000000004);
  \draw[black!40] (2.6,3.1500000000000004)--(3.6,4.2);
  \draw[black!40] (4.6,2.1)--(3.6,3.1500000000000004);
  \draw[black!40] (4.6,2.1)--(4.6,3.1500000000000004);
  \draw[black!40] (3.6,3.1500000000000004)--(3.6,4.2);
  \draw[black!40] (4.6,3.1500000000000004)--(3.6,4.2);
  \node[c4node] at (0.0,0.0) {1};
  \node[c4node] at (-1.0,1.05) {12};
  \node[c4node] at (0.0,1.05) {13};
  \node[c4node] at (-1.0,2.1) {123};
  \node[c4node] at (1.0,1.05) {14};
  \node[c4node] at (0.0,2.1) {124};
  \node[c4node] at (1.0,2.1) {134};
  \node[c4node] at (0.0,3.1500000000000004) {1234};
  \node[c4node] at (3.6,1.05) {15};
  \node[c4node] at (2.6,2.1) {125};
  \node[c4node] at (3.6,2.1) {135};
  \node[c4node] at (2.6,3.1500000000000004) {1235};
  \node[c4node] at (4.6,2.1) {145};
  \node[c4node] at (3.6,3.1500000000000004) {1245};
  \node[c4node] at (4.6,3.1500000000000004) {1345};
  \node[c4node] at (3.6,4.2) {12345};
  \csname cfhasse@#1\endcsname
\end{tikzpicture}}

\newcommand{\cubelegend}{{\footnotesize
    \tikz\fill[blue!85] (0,0) rectangle (.22,.22);\,\tikz\fill[red!80] (0,0) rectangle (.22,.22); new set $A_m$ \quad
    \tikz\fill[blue!50] (0,0) rectangle (.22,.22);\,\tikz\fill[red!50] (0,0) rectangle (.22,.22); earlier members of $\F_m$ \quad
    \tikz\fill[blue!27] (0,0) rectangle (.22,.22);\,\tikz\fill[red!30] (0,0) rectangle (.22,.22); newly comparable \quad
    \tikz\fill[blue!9] (0,0) rectangle (.22,.22);\,\tikz\fill[red!10] (0,0) rectangle (.22,.22); comparable before}}

\tikzset{c6node/.style={rounded corners=1.2pt,draw=black!45,inner sep=0.8pt,minimum width=5.6mm,minimum height=2.9mm,font=\fontsize{5.2}{6}\selectfont},
         c6num/.style={font=\fontsize{5.2}{6}\selectfont,inner sep=0.3pt,text=black,fill=white,fill opacity=0.85,text opacity=1},
         c6thin/.style={black!35,very thin},
         c6thininter/.style={black!15,very thin,dashed},
         c6thick/.style={black!80,line width=1.3pt},
         c6thickinter/.style={black!40,line width=0.7pt,dashed}}
\expandafter\def\csname csix@35\endcsname{%
\draw[c6thininter](0,0)--(0.4,6);%
\draw[c6thin](0,0)--(-1,1.05);%
\draw[c6thin](0,0)--(0,1.05);%
\draw[c6thin](0,0)--(1,1.05);%
\draw[c6thin](0,0)--(3.6,1.05);%
\draw[c6thininter](0,0)--(6.6,1.05);%
\draw[c6thick](0.4,6)--(-0.6,7.05);%
\draw[c6thick](0.4,6)--(0.4,7.05);%
\draw[c6thick](0.4,6)--(1.4,7.05);%
\draw[c6thick](0.4,6)--(4,7.05);%
\draw[c6thickinter](0.4,6)--(7,7.05);%
\draw[c6thickinter](-1,1.05)--(-0.6,7.05);%
\draw[c6thick](-1,1.05)--(-1,2.1);%
\draw[c6thick](-1,1.05)--(0,2.1);%
\draw[c6thick](-1,1.05)--(2.6,2.1);%
\draw[c6thickinter](-1,1.05)--(5.6,2.1);%
\draw[c6thick](-0.6,7.05)--(-0.6,8.1);%
\draw[c6thick](-0.6,7.05)--(0.4,8.1);%
\draw[c6thick](-0.6,7.05)--(3,8.1);%
\draw[c6thickinter](-0.6,7.05)--(6,8.1);%
\draw[c6thininter](0,1.05)--(0.4,7.05);%
\draw[c6thin](0,1.05)--(-1,2.1);%
\draw[c6thin](0,1.05)--(1,2.1);%
\draw[c6thin](0,1.05)--(3.6,2.1);%
\draw[c6thininter](0,1.05)--(6.6,2.1);%
\draw[c6thick](0.4,7.05)--(-0.6,8.1);%
\draw[c6thick](0.4,7.05)--(1.4,8.1);%
\draw[c6thick](0.4,7.05)--(4,8.1);%
\draw[c6thickinter](0.4,7.05)--(7,8.1);%
\draw[c6thickinter](-1,2.1)--(-0.6,8.1);%
\draw[c6thick](-1,2.1)--(0,3.15);%
\draw[c6thick](-1,2.1)--(2.6,3.15);%
\draw[c6thickinter](-1,2.1)--(5.6,3.15);%
\draw[c6thick](-0.6,8.1)--(0.4,9.15);%
\draw[c6thick](-0.6,8.1)--(3,9.15);%
\draw[c6thickinter](-0.6,8.1)--(6,9.15);%
\draw[c6thininter](1,1.05)--(1.4,7.05);%
\draw[c6thin](1,1.05)--(0,2.1);%
\draw[c6thin](1,1.05)--(1,2.1);%
\draw[c6thin](1,1.05)--(4.6,2.1);%
\draw[c6thininter](1,1.05)--(7.6,2.1);%
\draw[c6thick](1.4,7.05)--(0.4,8.1);%
\draw[c6thick](1.4,7.05)--(1.4,8.1);%
\draw[c6thick](1.4,7.05)--(5,8.1);%
\draw[c6thickinter](1.4,7.05)--(8,8.1);%
\draw[c6thickinter](0,2.1)--(0.4,8.1);%
\draw[c6thick](0,2.1)--(0,3.15);%
\draw[c6thick](0,2.1)--(3.6,3.15);%
\draw[c6thickinter](0,2.1)--(6.6,3.15);%
\draw[c6thick](0.4,8.1)--(0.4,9.15);%
\draw[c6thick](0.4,8.1)--(4,9.15);%
\draw[c6thickinter](0.4,8.1)--(7,9.15);%
\draw[c6thininter](1,2.1)--(1.4,8.1);%
\draw[c6thin](1,2.1)--(0,3.15);%
\draw[c6thin](1,2.1)--(4.6,3.15);%
\draw[c6thininter](1,2.1)--(7.6,3.15);%
\draw[c6thick](1.4,8.1)--(0.4,9.15);%
\draw[c6thick](1.4,8.1)--(5,9.15);%
\draw[c6thickinter](1.4,8.1)--(8,9.15);%
\draw[c6thickinter](0,3.15)--(0.4,9.15);%
\draw[c6thick](0,3.15)--(3.6,4.2);%
\draw[c6thickinter](0,3.15)--(6.6,4.2);%
\draw[c6thick](0.4,9.15)--(4,10.2);%
\draw[c6thininter](0.4,9.15)--(7,10.2);%
\draw[c6thininter](3.6,1.05)--(4,7.05);%
\draw[c6thin](3.6,1.05)--(2.6,2.1);%
\draw[c6thin](3.6,1.05)--(3.6,2.1);%
\draw[c6thin](3.6,1.05)--(4.6,2.1);%
\draw[c6thininter](3.6,1.05)--(10.2,2.1);%
\draw[c6thick](4,7.05)--(3,8.1);%
\draw[c6thick](4,7.05)--(4,8.1);%
\draw[c6thick](4,7.05)--(5,8.1);%
\draw[c6thininter](4,7.05)--(10.6,8.1);%
\draw[c6thickinter](2.6,2.1)--(3,8.1);%
\draw[c6thick](2.6,2.1)--(2.6,3.15);%
\draw[c6thick](2.6,2.1)--(3.6,3.15);%
\draw[c6thininter](2.6,2.1)--(9.2,3.15);%
\draw[c6thick](3,8.1)--(3,9.15);%
\draw[c6thick](3,8.1)--(4,9.15);%
\draw[c6thininter](3,8.1)--(9.6,9.15);%
\draw[c6thininter](3.6,2.1)--(4,8.1);%
\draw[c6thin](3.6,2.1)--(2.6,3.15);%
\draw[c6thin](3.6,2.1)--(4.6,3.15);%
\draw[c6thininter](3.6,2.1)--(10.2,3.15);%
\draw[c6thick](4,8.1)--(3,9.15);%
\draw[c6thick](4,8.1)--(5,9.15);%
\draw[c6thininter](4,8.1)--(10.6,9.15);%
\draw[c6thickinter](2.6,3.15)--(3,9.15);%
\draw[c6thick](2.6,3.15)--(3.6,4.2);%
\draw[c6thininter](2.6,3.15)--(9.2,4.2);%
\draw[c6thick](3,9.15)--(4,10.2);%
\draw[c6thininter](3,9.15)--(9.6,10.2);%
\draw[c6thininter](4.6,2.1)--(5,8.1);%
\draw[c6thin](4.6,2.1)--(3.6,3.15);%
\draw[c6thin](4.6,2.1)--(4.6,3.15);%
\draw[c6thininter](4.6,2.1)--(11.2,3.15);%
\draw[c6thick](5,8.1)--(4,9.15);%
\draw[c6thick](5,8.1)--(5,9.15);%
\draw[c6thininter](5,8.1)--(11.6,9.15);%
\draw[c6thickinter](3.6,3.15)--(4,9.15);%
\draw[c6thick](3.6,3.15)--(3.6,4.2);%
\draw[c6thininter](3.6,3.15)--(10.2,4.2);%
\draw[c6thick](4,9.15)--(4,10.2);%
\draw[c6thininter](4,9.15)--(10.6,10.2);%
\draw[c6thininter](4.6,3.15)--(5,9.15);%
\draw[c6thin](4.6,3.15)--(3.6,4.2);%
\draw[c6thininter](4.6,3.15)--(11.2,4.2);%
\draw[c6thick](5,9.15)--(4,10.2);%
\draw[c6thininter](5,9.15)--(11.6,10.2);%
\draw[c6thickinter](3.6,4.2)--(4,10.2);%
\draw[c6thininter](3.6,4.2)--(10.2,5.25);%
\draw[c6thininter](4,10.2)--(10.6,11.25);%
\draw[c6thininter](6.6,1.05)--(7,7.05);%
\draw[c6thin](6.6,1.05)--(5.6,2.1);%
\draw[c6thin](6.6,1.05)--(6.6,2.1);%
\draw[c6thin](6.6,1.05)--(7.6,2.1);%
\draw[c6thin](6.6,1.05)--(10.2,2.1);%
\draw[c6thick](7,7.05)--(6,8.1);%
\draw[c6thick](7,7.05)--(7,8.1);%
\draw[c6thick](7,7.05)--(8,8.1);%
\draw[c6thin](7,7.05)--(10.6,8.1);%
\draw[c6thickinter](5.6,2.1)--(6,8.1);%
\draw[c6thick](5.6,2.1)--(5.6,3.15);%
\draw[c6thick](5.6,2.1)--(6.6,3.15);%
\draw[c6thin](5.6,2.1)--(9.2,3.15);%
\draw[c6thick](6,8.1)--(6,9.15);%
\draw[c6thick](6,8.1)--(7,9.15);%
\draw[c6thin](6,8.1)--(9.6,9.15);%
\draw[c6thininter](6.6,2.1)--(7,8.1);%
\draw[c6thin](6.6,2.1)--(5.6,3.15);%
\draw[c6thin](6.6,2.1)--(7.6,3.15);%
\draw[c6thin](6.6,2.1)--(10.2,3.15);%
\draw[c6thick](7,8.1)--(6,9.15);%
\draw[c6thick](7,8.1)--(8,9.15);%
\draw[c6thin](7,8.1)--(10.6,9.15);%
\draw[c6thickinter](5.6,3.15)--(6,9.15);%
\draw[c6thick](5.6,3.15)--(6.6,4.2);%
\draw[c6thin](5.6,3.15)--(9.2,4.2);%
\draw[c6thin](6,9.15)--(7,10.2);%
\draw[c6thin](6,9.15)--(9.6,10.2);%
\draw[c6thininter](7.6,2.1)--(8,8.1);%
\draw[c6thin](7.6,2.1)--(6.6,3.15);%
\draw[c6thin](7.6,2.1)--(7.6,3.15);%
\draw[c6thin](7.6,2.1)--(11.2,3.15);%
\draw[c6thick](8,8.1)--(7,9.15);%
\draw[c6thick](8,8.1)--(8,9.15);%
\draw[c6thin](8,8.1)--(11.6,9.15);%
\draw[c6thickinter](6.6,3.15)--(7,9.15);%
\draw[c6thick](6.6,3.15)--(6.6,4.2);%
\draw[c6thin](6.6,3.15)--(10.2,4.2);%
\draw[c6thin](7,9.15)--(7,10.2);%
\draw[c6thin](7,9.15)--(10.6,10.2);%
\draw[c6thininter](7.6,3.15)--(8,9.15);%
\draw[c6thin](7.6,3.15)--(6.6,4.2);%
\draw[c6thin](7.6,3.15)--(11.2,4.2);%
\draw[c6thin](8,9.15)--(7,10.2);%
\draw[c6thin](8,9.15)--(11.6,10.2);%
\draw[c6thininter](6.6,4.2)--(7,10.2);%
\draw[c6thin](6.6,4.2)--(10.2,5.25);%
\draw[c6thin](7,10.2)--(10.6,11.25);%
\draw[c6thininter](10.2,2.1)--(10.6,8.1);%
\draw[c6thin](10.2,2.1)--(9.2,3.15);%
\draw[c6thin](10.2,2.1)--(10.2,3.15);%
\draw[c6thin](10.2,2.1)--(11.2,3.15);%
\draw[c6thin](10.6,8.1)--(9.6,9.15);%
\draw[c6thin](10.6,8.1)--(10.6,9.15);%
\draw[c6thin](10.6,8.1)--(11.6,9.15);%
\draw[c6thininter](9.2,3.15)--(9.6,9.15);%
\draw[c6thin](9.2,3.15)--(9.2,4.2);%
\draw[c6thin](9.2,3.15)--(10.2,4.2);%
\draw[c6thin](9.6,9.15)--(9.6,10.2);%
\draw[c6thin](9.6,9.15)--(10.6,10.2);%
\draw[c6thininter](10.2,3.15)--(10.6,9.15);%
\draw[c6thin](10.2,3.15)--(9.2,4.2);%
\draw[c6thin](10.2,3.15)--(11.2,4.2);%
\draw[c6thin](10.6,9.15)--(9.6,10.2);%
\draw[c6thin](10.6,9.15)--(11.6,10.2);%
\draw[c6thininter](9.2,4.2)--(9.6,10.2);%
\draw[c6thin](9.2,4.2)--(10.2,5.25);%
\draw[c6thin](9.6,10.2)--(10.6,11.25);%
\draw[c6thininter](11.2,3.15)--(11.6,9.15);%
\draw[c6thin](11.2,3.15)--(10.2,4.2);%
\draw[c6thin](11.2,3.15)--(11.2,4.2);%
\draw[c6thin](11.6,9.15)--(10.6,10.2);%
\draw[c6thin](11.6,9.15)--(11.6,10.2);%
\draw[c6thininter](10.2,4.2)--(10.6,10.2);%
\draw[c6thin](10.2,4.2)--(10.2,5.25);%
\draw[c6thin](10.6,10.2)--(10.6,11.25);%
\draw[c6thininter](11.2,4.2)--(11.6,10.2);%
\draw[c6thin](11.2,4.2)--(10.2,5.25);%
\draw[c6thin](11.6,10.2)--(10.6,11.25);%
\draw[c6thininter](10.2,5.25)--(10.6,11.25);%
\node[c6node,fill=blue!9]at(0,0){$\emptyset$};%
\node[c6node,fill=red!50]at(0.4,6){1};%
\node[c6node,fill=red!50]at(-1,1.05){2};%
\node[c6node,fill=red!50]at(-0.6,7.05){12};%
\node[c6node,fill=blue!9]at(0,1.05){3};%
\node[c6node,fill=red!50]at(0.4,7.05){13};%
\node[c6node,fill=red!50]at(-1,2.1){23};%
\node[c6node,fill=blue!50]at(-0.6,8.1){123};%
\node[c6node,fill=blue!9]at(1,1.05){4};%
\node[c6node,fill=red!50]at(1.4,7.05){14};%
\node[c6node,fill=red!50]at(0,2.1){24};%
\node[c6node,fill=blue!50]at(0.4,8.1){124};%
\node[c6node,fill=blue!9]at(1,2.1){34};%
\node[c6node,fill=red!50]at(1.4,8.1){134};%
\node[c6node,fill=red!50]at(0,3.15){234};%
\node[c6node,fill=blue!50]at(0.4,9.15){1234};%
\node[c6node,fill=blue!9]at(3.6,1.05){5};%
\node[c6node,fill=red!50]at(4,7.05){15};%
\node[c6node,fill=red!50]at(2.6,2.1){25};%
\node[c6node,fill=blue!50]at(3,8.1){125};%
\node[c6node,fill=blue!9]at(3.6,2.1){35};%
\node[c6node,fill=blue!50]at(4,8.1){135};%
\node[c6node,fill=red!50]at(2.6,3.15){235};%
\node[c6node,fill=blue!50]at(3,9.15){1235};%
\node[c6node,fill=blue!9]at(4.6,2.1){45};%
\node[c6node,fill=blue!50]at(5,8.1){145};%
\node[c6node,fill=red!50]at(3.6,3.15){245};%
\node[c6node,fill=blue!50]at(4,9.15){1245};%
\node[c6node,fill=blue!9]at(4.6,3.15){345};%
\node[c6node,fill=blue!50]at(5,9.15){1345};%
\node[c6node,fill=red!50]at(3.6,4.2){2345};%
\node[c6node,fill=blue!50]at(4,10.2){12345};%
\node[c6node,fill=blue!9]at(6.6,1.05){6};%
\node[c6node,fill=blue!50]at(7,7.05){16};%
\node[c6node,fill=red!50]at(5.6,2.1){26};%
\node[c6node,fill=blue!50]at(6,8.1){126};%
\node[c6node,fill=blue!9]at(6.6,2.1){36};%
\node[c6node,fill=blue!50]at(7,8.1){136};%
\node[c6node,fill=blue!50]at(5.6,3.15){236};%
\node[c6node,fill=blue!50]at(6,9.15){1236};%
\node[c6node,fill=blue!9]at(7.6,2.1){46};%
\node[c6node,fill=blue!50]at(8,8.1){146};%
\node[c6node,fill=blue!50]at(6.6,3.15){246};%
\node[c6node,fill=blue!50]at(7,9.15){1246};%
\node[c6node,fill=blue!9]at(7.6,3.15){346};%
\node[c6node,fill=blue!50]at(8,9.15){1346};%
\node[c6node,fill=blue!85]at(6.6,4.2){\color{white}\textbf{2346}};%
\node[c6node,fill=red!10]at(7,10.2){12346};%
\node[c6node,fill=white]at(10.2,2.1){56};%
\node[c6node,fill=red!10]at(10.6,8.1){156};%
\node[c6node,fill=red!10]at(9.2,3.15){256};%
\node[c6node,fill=red!10]at(9.6,9.15){1256};%
\node[c6node,fill=white]at(10.2,3.15){356};%
\node[c6node,fill=red!10]at(10.6,9.15){1356};%
\node[c6node,fill=red!10]at(9.2,4.2){2356};%
\node[c6node,fill=red!10]at(9.6,10.2){12356};%
\node[c6node,fill=white]at(11.2,3.15){456};%
\node[c6node,fill=red!10]at(11.6,9.15){1456};%
\node[c6node,fill=red!10]at(10.2,4.2){2456};%
\node[c6node,fill=red!10]at(10.6,10.2){12456};%
\node[c6node,fill=white]at(11.2,4.2){3456};%
\node[c6node,fill=red!10]at(11.6,10.2){13456};%
\node[c6node,fill=red!10]at(10.2,5.25){23456};%
\node[c6node,fill=red!10]at(10.6,11.25){123456};%
\node[c6num]at(0.72,6.45){12};%
\node[c6num]at(-0.68,1.5){30};%
\node[c6num]at(-0.28,7.5){2};%
\node[c6num]at(0.72,7.5){6};%
\node[c6num]at(-0.68,2.55){20};%
\node[c6num]at(-0.28,8.55){1};%
\node[c6num]at(1.72,7.5){10};%
\node[c6num]at(0.32,2.55){27};%
\node[c6num]at(0.72,8.55){3};%
\node[c6num]at(1.72,8.55){5};%
\node[c6num]at(0.32,3.6){18};%
\node[c6num]at(0.72,9.6){4};%
\node[c6num]at(4.32,7.5){11};%
\node[c6num]at(2.92,2.55){28};%
\node[c6num]at(3.32,8.55){7};%
\node[c6num]at(4.32,8.55){8};%
\node[c6num]at(2.92,3.6){19};%
\node[c6num]at(3.32,9.6){9};%
\node[c6num]at(5.32,8.55){13};%
\node[c6num]at(3.92,3.6){26};%
\node[c6num]at(4.32,9.6){14};%
\node[c6num]at(5.32,9.6){15};%
\node[c6num]at(3.92,4.65){17};%
\node[c6num]at(4.32,10.65){16};%
\node[c6num]at(7.32,7.5){21};%
\node[c6num]at(5.92,2.55){29};%
\node[c6num]at(6.32,8.55){22};%
\node[c6num]at(7.32,8.55){23};%
\node[c6num]at(5.92,3.6){24};%
\node[c6num]at(6.32,9.6){25};%
\node[c6num]at(8.32,8.55){31};%
\node[c6num]at(6.92,3.6){32};%
\node[c6num]at(7.32,9.6){33};%
\node[c6num]at(8.32,9.6){34};%
\node[c6num]at(6.92,4.65){35};}
\expandafter\def\csname csix@48\endcsname{%
\draw[c6thininter](0,0)--(0.4,6);%
\draw[c6thin](0,0)--(-1,1.05);%
\draw[c6thin](0,0)--(0,1.05);%
\draw[c6thin](0,0)--(1,1.05);%
\draw[c6thin](0,0)--(3.6,1.05);%
\draw[c6thininter](0,0)--(6.6,1.05);%
\draw[c6thick](0.4,6)--(-0.6,7.05);%
\draw[c6thick](0.4,6)--(0.4,7.05);%
\draw[c6thick](0.4,6)--(1.4,7.05);%
\draw[c6thick](0.4,6)--(4,7.05);%
\draw[c6thickinter](0.4,6)--(7,7.05);%
\draw[c6thickinter](-1,1.05)--(-0.6,7.05);%
\draw[c6thick](-1,1.05)--(-1,2.1);%
\draw[c6thick](-1,1.05)--(0,2.1);%
\draw[c6thick](-1,1.05)--(2.6,2.1);%
\draw[c6thickinter](-1,1.05)--(5.6,2.1);%
\draw[c6thick](-0.6,7.05)--(-0.6,8.1);%
\draw[c6thick](-0.6,7.05)--(0.4,8.1);%
\draw[c6thick](-0.6,7.05)--(3,8.1);%
\draw[c6thickinter](-0.6,7.05)--(6,8.1);%
\draw[c6thickinter](0,1.05)--(0.4,7.05);%
\draw[c6thick](0,1.05)--(-1,2.1);%
\draw[c6thick](0,1.05)--(1,2.1);%
\draw[c6thick](0,1.05)--(3.6,2.1);%
\draw[c6thickinter](0,1.05)--(6.6,2.1);%
\draw[c6thick](0.4,7.05)--(-0.6,8.1);%
\draw[c6thick](0.4,7.05)--(1.4,8.1);%
\draw[c6thick](0.4,7.05)--(4,8.1);%
\draw[c6thickinter](0.4,7.05)--(7,8.1);%
\draw[c6thickinter](-1,2.1)--(-0.6,8.1);%
\draw[c6thick](-1,2.1)--(0,3.15);%
\draw[c6thick](-1,2.1)--(2.6,3.15);%
\draw[c6thickinter](-1,2.1)--(5.6,3.15);%
\draw[c6thick](-0.6,8.1)--(0.4,9.15);%
\draw[c6thick](-0.6,8.1)--(3,9.15);%
\draw[c6thickinter](-0.6,8.1)--(6,9.15);%
\draw[c6thininter](1,1.05)--(1.4,7.05);%
\draw[c6thin](1,1.05)--(0,2.1);%
\draw[c6thin](1,1.05)--(1,2.1);%
\draw[c6thin](1,1.05)--(4.6,2.1);%
\draw[c6thininter](1,1.05)--(7.6,2.1);%
\draw[c6thick](1.4,7.05)--(0.4,8.1);%
\draw[c6thick](1.4,7.05)--(1.4,8.1);%
\draw[c6thick](1.4,7.05)--(5,8.1);%
\draw[c6thickinter](1.4,7.05)--(8,8.1);%
\draw[c6thickinter](0,2.1)--(0.4,8.1);%
\draw[c6thick](0,2.1)--(0,3.15);%
\draw[c6thick](0,2.1)--(3.6,3.15);%
\draw[c6thickinter](0,2.1)--(6.6,3.15);%
\draw[c6thick](0.4,8.1)--(0.4,9.15);%
\draw[c6thick](0.4,8.1)--(4,9.15);%
\draw[c6thickinter](0.4,8.1)--(7,9.15);%
\draw[c6thickinter](1,2.1)--(1.4,8.1);%
\draw[c6thick](1,2.1)--(0,3.15);%
\draw[c6thick](1,2.1)--(4.6,3.15);%
\draw[c6thickinter](1,2.1)--(7.6,3.15);%
\draw[c6thick](1.4,8.1)--(0.4,9.15);%
\draw[c6thick](1.4,8.1)--(5,9.15);%
\draw[c6thickinter](1.4,8.1)--(8,9.15);%
\draw[c6thickinter](0,3.15)--(0.4,9.15);%
\draw[c6thick](0,3.15)--(3.6,4.2);%
\draw[c6thickinter](0,3.15)--(6.6,4.2);%
\draw[c6thick](0.4,9.15)--(4,10.2);%
\draw[c6thickinter](0.4,9.15)--(7,10.2);%
\draw[c6thininter](3.6,1.05)--(4,7.05);%
\draw[c6thin](3.6,1.05)--(2.6,2.1);%
\draw[c6thin](3.6,1.05)--(3.6,2.1);%
\draw[c6thin](3.6,1.05)--(4.6,2.1);%
\draw[c6thininter](3.6,1.05)--(10.2,2.1);%
\draw[c6thick](4,7.05)--(3,8.1);%
\draw[c6thick](4,7.05)--(4,8.1);%
\draw[c6thick](4,7.05)--(5,8.1);%
\draw[c6thickinter](4,7.05)--(10.6,8.1);%
\draw[c6thickinter](2.6,2.1)--(3,8.1);%
\draw[c6thick](2.6,2.1)--(2.6,3.15);%
\draw[c6thick](2.6,2.1)--(3.6,3.15);%
\draw[c6thickinter](2.6,2.1)--(9.2,3.15);%
\draw[c6thick](3,8.1)--(3,9.15);%
\draw[c6thick](3,8.1)--(4,9.15);%
\draw[c6thickinter](3,8.1)--(9.6,9.15);%
\draw[c6thickinter](3.6,2.1)--(4,8.1);%
\draw[c6thick](3.6,2.1)--(2.6,3.15);%
\draw[c6thick](3.6,2.1)--(4.6,3.15);%
\draw[c6thickinter](3.6,2.1)--(10.2,3.15);%
\draw[c6thick](4,8.1)--(3,9.15);%
\draw[c6thick](4,8.1)--(5,9.15);%
\draw[c6thickinter](4,8.1)--(10.6,9.15);%
\draw[c6thickinter](2.6,3.15)--(3,9.15);%
\draw[c6thick](2.6,3.15)--(3.6,4.2);%
\draw[c6thickinter](2.6,3.15)--(9.2,4.2);%
\draw[c6thick](3,9.15)--(4,10.2);%
\draw[c6thininter](3,9.15)--(9.6,10.2);%
\draw[c6thininter](4.6,2.1)--(5,8.1);%
\draw[c6thin](4.6,2.1)--(3.6,3.15);%
\draw[c6thin](4.6,2.1)--(4.6,3.15);%
\draw[c6thininter](4.6,2.1)--(11.2,3.15);%
\draw[c6thick](5,8.1)--(4,9.15);%
\draw[c6thick](5,8.1)--(5,9.15);%
\draw[c6thininter](5,8.1)--(11.6,9.15);%
\draw[c6thickinter](3.6,3.15)--(4,9.15);%
\draw[c6thick](3.6,3.15)--(3.6,4.2);%
\draw[c6thininter](3.6,3.15)--(10.2,4.2);%
\draw[c6thick](4,9.15)--(4,10.2);%
\draw[c6thininter](4,9.15)--(10.6,10.2);%
\draw[c6thickinter](4.6,3.15)--(5,9.15);%
\draw[c6thick](4.6,3.15)--(3.6,4.2);%
\draw[c6thininter](4.6,3.15)--(11.2,4.2);%
\draw[c6thick](5,9.15)--(4,10.2);%
\draw[c6thininter](5,9.15)--(11.6,10.2);%
\draw[c6thickinter](3.6,4.2)--(4,10.2);%
\draw[c6thininter](3.6,4.2)--(10.2,5.25);%
\draw[c6thininter](4,10.2)--(10.6,11.25);%
\draw[c6thininter](6.6,1.05)--(7,7.05);%
\draw[c6thin](6.6,1.05)--(5.6,2.1);%
\draw[c6thin](6.6,1.05)--(6.6,2.1);%
\draw[c6thin](6.6,1.05)--(7.6,2.1);%
\draw[c6thin](6.6,1.05)--(10.2,2.1);%
\draw[c6thick](7,7.05)--(6,8.1);%
\draw[c6thick](7,7.05)--(7,8.1);%
\draw[c6thick](7,7.05)--(8,8.1);%
\draw[c6thick](7,7.05)--(10.6,8.1);%
\draw[c6thickinter](5.6,2.1)--(6,8.1);%
\draw[c6thick](5.6,2.1)--(5.6,3.15);%
\draw[c6thick](5.6,2.1)--(6.6,3.15);%
\draw[c6thick](5.6,2.1)--(9.2,3.15);%
\draw[c6thick](6,8.1)--(6,9.15);%
\draw[c6thick](6,8.1)--(7,9.15);%
\draw[c6thick](6,8.1)--(9.6,9.15);%
\draw[c6thickinter](6.6,2.1)--(7,8.1);%
\draw[c6thick](6.6,2.1)--(5.6,3.15);%
\draw[c6thick](6.6,2.1)--(7.6,3.15);%
\draw[c6thick](6.6,2.1)--(10.2,3.15);%
\draw[c6thick](7,8.1)--(6,9.15);%
\draw[c6thick](7,8.1)--(8,9.15);%
\draw[c6thick](7,8.1)--(10.6,9.15);%
\draw[c6thickinter](5.6,3.15)--(6,9.15);%
\draw[c6thick](5.6,3.15)--(6.6,4.2);%
\draw[c6thick](5.6,3.15)--(9.2,4.2);%
\draw[c6thick](6,9.15)--(7,10.2);%
\draw[c6thin](6,9.15)--(9.6,10.2);%
\draw[c6thininter](7.6,2.1)--(8,8.1);%
\draw[c6thin](7.6,2.1)--(6.6,3.15);%
\draw[c6thin](7.6,2.1)--(7.6,3.15);%
\draw[c6thin](7.6,2.1)--(11.2,3.15);%
\draw[c6thick](8,8.1)--(7,9.15);%
\draw[c6thick](8,8.1)--(8,9.15);%
\draw[c6thin](8,8.1)--(11.6,9.15);%
\draw[c6thickinter](6.6,3.15)--(7,9.15);%
\draw[c6thick](6.6,3.15)--(6.6,4.2);%
\draw[c6thin](6.6,3.15)--(10.2,4.2);%
\draw[c6thick](7,9.15)--(7,10.2);%
\draw[c6thin](7,9.15)--(10.6,10.2);%
\draw[c6thickinter](7.6,3.15)--(8,9.15);%
\draw[c6thick](7.6,3.15)--(6.6,4.2);%
\draw[c6thin](7.6,3.15)--(11.2,4.2);%
\draw[c6thick](8,9.15)--(7,10.2);%
\draw[c6thin](8,9.15)--(11.6,10.2);%
\draw[c6thickinter](6.6,4.2)--(7,10.2);%
\draw[c6thin](6.6,4.2)--(10.2,5.25);%
\draw[c6thin](7,10.2)--(10.6,11.25);%
\draw[c6thininter](10.2,2.1)--(10.6,8.1);%
\draw[c6thin](10.2,2.1)--(9.2,3.15);%
\draw[c6thin](10.2,2.1)--(10.2,3.15);%
\draw[c6thin](10.2,2.1)--(11.2,3.15);%
\draw[c6thick](10.6,8.1)--(9.6,9.15);%
\draw[c6thick](10.6,8.1)--(10.6,9.15);%
\draw[c6thin](10.6,8.1)--(11.6,9.15);%
\draw[c6thickinter](9.2,3.15)--(9.6,9.15);%
\draw[c6thick](9.2,3.15)--(9.2,4.2);%
\draw[c6thin](9.2,3.15)--(10.2,4.2);%
\draw[c6thin](9.6,9.15)--(9.6,10.2);%
\draw[c6thin](9.6,9.15)--(10.6,10.2);%
\draw[c6thickinter](10.2,3.15)--(10.6,9.15);%
\draw[c6thick](10.2,3.15)--(9.2,4.2);%
\draw[c6thin](10.2,3.15)--(11.2,4.2);%
\draw[c6thin](10.6,9.15)--(9.6,10.2);%
\draw[c6thin](10.6,9.15)--(11.6,10.2);%
\draw[c6thininter](9.2,4.2)--(9.6,10.2);%
\draw[c6thin](9.2,4.2)--(10.2,5.25);%
\draw[c6thin](9.6,10.2)--(10.6,11.25);%
\draw[c6thininter](11.2,3.15)--(11.6,9.15);%
\draw[c6thin](11.2,3.15)--(10.2,4.2);%
\draw[c6thin](11.2,3.15)--(11.2,4.2);%
\draw[c6thin](11.6,9.15)--(10.6,10.2);%
\draw[c6thin](11.6,9.15)--(11.6,10.2);%
\draw[c6thininter](10.2,4.2)--(10.6,10.2);%
\draw[c6thin](10.2,4.2)--(10.2,5.25);%
\draw[c6thin](10.6,10.2)--(10.6,11.25);%
\draw[c6thininter](11.2,4.2)--(11.6,10.2);%
\draw[c6thin](11.2,4.2)--(10.2,5.25);%
\draw[c6thin](11.6,10.2)--(10.6,11.25);%
\draw[c6thininter](10.2,5.25)--(10.6,11.25);%
\node[c6node,fill=blue!9]at(0,0){$\emptyset$};%
\node[c6node,fill=red!50]at(0.4,6){1};%
\node[c6node,fill=red!50]at(-1,1.05){2};%
\node[c6node,fill=red!50]at(-0.6,7.05){12};%
\node[c6node,fill=red!50]at(0,1.05){3};%
\node[c6node,fill=red!50]at(0.4,7.05){13};%
\node[c6node,fill=red!50]at(-1,2.1){23};%
\node[c6node,fill=blue!50]at(-0.6,8.1){123};%
\node[c6node,fill=blue!9]at(1,1.05){4};%
\node[c6node,fill=red!50]at(1.4,7.05){14};%
\node[c6node,fill=red!50]at(0,2.1){24};%
\node[c6node,fill=blue!50]at(0.4,8.1){124};%
\node[c6node,fill=red!50]at(1,2.1){34};%
\node[c6node,fill=red!50]at(1.4,8.1){134};%
\node[c6node,fill=red!50]at(0,3.15){234};%
\node[c6node,fill=blue!50]at(0.4,9.15){1234};%
\node[c6node,fill=blue!9]at(3.6,1.05){5};%
\node[c6node,fill=red!50]at(4,7.05){15};%
\node[c6node,fill=red!50]at(2.6,2.1){25};%
\node[c6node,fill=blue!50]at(3,8.1){125};%
\node[c6node,fill=red!50]at(3.6,2.1){35};%
\node[c6node,fill=blue!50]at(4,8.1){135};%
\node[c6node,fill=red!50]at(2.6,3.15){235};%
\node[c6node,fill=blue!50]at(3,9.15){1235};%
\node[c6node,fill=blue!9]at(4.6,2.1){45};%
\node[c6node,fill=blue!50]at(5,8.1){145};%
\node[c6node,fill=red!50]at(3.6,3.15){245};%
\node[c6node,fill=blue!50]at(4,9.15){1245};%
\node[c6node,fill=red!50]at(4.6,3.15){345};%
\node[c6node,fill=blue!50]at(5,9.15){1345};%
\node[c6node,fill=red!50]at(3.6,4.2){2345};%
\node[c6node,fill=blue!50]at(4,10.2){12345};%
\node[c6node,fill=blue!9]at(6.6,1.05){6};%
\node[c6node,fill=blue!50]at(7,7.05){16};%
\node[c6node,fill=red!50]at(5.6,2.1){26};%
\node[c6node,fill=blue!50]at(6,8.1){126};%
\node[c6node,fill=red!50]at(6.6,2.1){36};%
\node[c6node,fill=blue!50]at(7,8.1){136};%
\node[c6node,fill=blue!50]at(5.6,3.15){236};%
\node[c6node,fill=blue!50]at(6,9.15){1236};%
\node[c6node,fill=blue!9]at(7.6,2.1){46};%
\node[c6node,fill=blue!50]at(8,8.1){146};%
\node[c6node,fill=blue!50]at(6.6,3.15){246};%
\node[c6node,fill=blue!50]at(7,9.15){1246};%
\node[c6node,fill=red!50]at(7.6,3.15){346};%
\node[c6node,fill=blue!50]at(8,9.15){1346};%
\node[c6node,fill=blue!50]at(6.6,4.2){2346};%
\node[c6node,fill=blue!50]at(7,10.2){12346};%
\node[c6node,fill=blue!9]at(10.2,2.1){56};%
\node[c6node,fill=blue!50]at(10.6,8.1){156};%
\node[c6node,fill=blue!50]at(9.2,3.15){256};%
\node[c6node,fill=blue!50]at(9.6,9.15){1256};%
\node[c6node,fill=blue!50]at(10.2,3.15){356};%
\node[c6node,fill=blue!50]at(10.6,9.15){1356};%
\node[c6node,fill=blue!85]at(9.2,4.2){\color{white}\textbf{2356}};%
\node[c6node,fill=red!10]at(9.6,10.2){12356};%
\node[c6node,fill=white]at(11.2,3.15){456};%
\node[c6node,fill=red!10]at(11.6,9.15){1456};%
\node[c6node,fill=red!10]at(10.2,4.2){2456};%
\node[c6node,fill=red!10]at(10.6,10.2){12456};%
\node[c6node,fill=red!10]at(11.2,4.2){3456};%
\node[c6node,fill=red!10]at(11.6,10.2){13456};%
\node[c6node,fill=red!10]at(10.2,5.25){23456};%
\node[c6node,fill=red!10]at(10.6,11.25){123456};%
\node[c6num]at(0.72,6.45){12};%
\node[c6num]at(-0.68,1.5){30};%
\node[c6num]at(-0.28,7.5){2};%
\node[c6num]at(0.32,1.5){42};%
\node[c6num]at(0.72,7.5){6};%
\node[c6num]at(-0.68,2.55){20};%
\node[c6num]at(-0.28,8.55){1};%
\node[c6num]at(1.72,7.5){10};%
\node[c6num]at(0.32,2.55){27};%
\node[c6num]at(0.72,8.55){3};%
\node[c6num]at(1.32,2.55){39};%
\node[c6num]at(1.72,8.55){5};%
\node[c6num]at(0.32,3.6){18};%
\node[c6num]at(0.72,9.6){4};%
\node[c6num]at(4.32,7.5){11};%
\node[c6num]at(2.92,2.55){28};%
\node[c6num]at(3.32,8.55){7};%
\node[c6num]at(3.92,2.55){40};%
\node[c6num]at(4.32,8.55){8};%
\node[c6num]at(2.92,3.6){19};%
\node[c6num]at(3.32,9.6){9};%
\node[c6num]at(5.32,8.55){13};%
\node[c6num]at(3.92,3.6){26};%
\node[c6num]at(4.32,9.6){14};%
\node[c6num]at(4.92,3.6){37};%
\node[c6num]at(5.32,9.6){15};%
\node[c6num]at(3.92,4.65){17};%
\node[c6num]at(4.32,10.65){16};%
\node[c6num]at(7.32,7.5){21};%
\node[c6num]at(5.92,2.55){29};%
\node[c6num]at(6.32,8.55){22};%
\node[c6num]at(6.92,2.55){41};%
\node[c6num]at(7.32,8.55){23};%
\node[c6num]at(5.92,3.6){24};%
\node[c6num]at(6.32,9.6){25};%
\node[c6num]at(8.32,8.55){31};%
\node[c6num]at(6.92,3.6){32};%
\node[c6num]at(7.32,9.6){33};%
\node[c6num]at(7.92,3.6){38};%
\node[c6num]at(8.32,9.6){34};%
\node[c6num]at(6.92,4.65){35};%
\node[c6num]at(7.32,10.65){36};%
\node[c6num]at(10.92,8.55){43};%
\node[c6num]at(9.52,3.6){44};%
\node[c6num]at(9.92,9.6){45};%
\node[c6num]at(10.52,3.6){46};%
\node[c6num]at(10.92,9.6){47};%
\node[c6num]at(9.52,4.65){48};}

\newcommand{\cubesixpicture}[1]{%
\begin{tikzpicture}[x=0.85cm,y=0.62cm]
  \useasboundingbox (-1.45,-0.45) rectangle (11.65,11.7);
  \node[font=\scriptsize] at (2.4,5.85) {\everymath{}\color{black!55}$1\in A,\ 6\notin A$};
  \node[font=\scriptsize] at (9,6.9) {\everymath{}\color{black!55}$1,6\in A$};
  \node[font=\scriptsize] at (2,-0.15) {\everymath{}\color{black!55}$1,6\notin A$};
  \node[font=\scriptsize] at (8.6,0.9) {\everymath{}\color{black!55}$1\notin A,\ 6\in A$};
  \csname csix@#1\endcsname
\end{tikzpicture}}

\DeclareMathOperator{\val}{val}

\let\leq\leqslant
\let\geq\geqslant
\let\le\leqslant
\let\ge\geqslant
\let\phi\varphi

\title{An explicit order minimising the number of comparable sets}

\author[PJ~Couch]{PJ Couch$^1$}
\author[T.~Kalinowski]{Thomas Kalinowski$^2$}
\author[U.~Leck]{Uwe Leck$^3$}
\author[A.~Mammoliti]{Adam Mammoliti$^4$}
\author[J.~Montgomery]{Jason Montgomery$^1$}
\author[I.~Roberts]{Ian T. Roberts$^5$}

\address{$^1$Department of Mathematics, Lamar University, U.S.A.}
\address{$^2$Institut f\"ur Mathematik, Universit\"at Rostock, Germany}
\address{$^3$Institut f\"ur Mathematik, Europa-Universit\"at Flensburg, Germany}
\address{$^4$School of Mathematics and Statistics, University of New South Wales, Australia}
\address{$^5$Faculty of Arts and Society, Charles Darwin University, Australia}

\email[PJ~Couch]{pjcouch@lamar.edu}
\email[T.~Kalinowski]{thomas.kalinowski@uni-rostock.de}
\email[U.~Leck]{Uwe.Leck@uni-flensburg.de}
\email[A.~Mammoliti]{adam.mammoliti@outlook.com.au}
\email[J.~Montgomery]{jwmontgomer@lamar.edu}
\email[I.~Roberts]{ian.roberts@cdu.edu.au}

\begin{document}

\dedicatory{Dedicated to Gyula O.\,H.~Katona on the occasion of his 85th birthday}

\begin{abstract}
For a family $\F$ of $m$ subsets of $[n]=\{1,\dots,n\}$, let $\ud{\F}$ denote the family of all
subsets of $[n]$ that are a subset or a superset of at least one member of $\F$, and let
$\Phi(n,m)$ be the minimum of $|\ud{\F}|$ over all such families. Gowty, Horsley and Mammoliti determined $\Phi(n,m)$ and showed that
there is a total order on $2^{[n]}$ all of whose initial segments are extremal. Answering a question of theirs, we exhibit an
\emph{explicit} such order, which interleaves the squashed and the lexicographic order. Every initial segment of
our order is the intersection of an initial segment of the squashed order with an initial segment of the
lexicographic order, and its down-closure and up-closure are exactly these two initial segments.
To prove optimality, we show that the initial segments of our order satisfy the recursion for $\Phi(n,m)$ found by Gowty, Horsley and Mammoliti;
the two cases of the recursion correspond to a self-similarity and a conjugation symmetry of the order. Independently, we derive the recursion
from a theorem of Daykin, Kleitman and West, so that our proof does not depend on the generalised shifting of Gowty, Horsley and Mammoliti. As a by-product we recover their closed formula for $\Phi(n,m)$. We also characterise the extremal families
when $m2^n$ is a perfect square: they are products of a downset and an upset on complementary sets of coordinates.
\end{abstract}

\maketitle

\section{Introduction}\label{sec:intro}

Let $[n]=\{1,\dots,n\}$ and write $2^X$ for the power set of a set $X$. For integers $a$ and $b$, we also write $[a,b]$ for the discrete interval $\{k\in\ints\,:\,a\leq k\leq b\}$.
For a family $\F\subseteq 2^{[n]}$ define
\[\down{\F}=\{A\subseteq[n]: A\subseteq F\text{ for some }F\in\F\},\qquad
\up{\F}=\{A\subseteq[n]: F\subseteq A\text{ for some }F\in\F\},\]
the \emph{down-closure} and \emph{up-closure} of $\F$, and let $\ud{\F}=\down{\F}\cup\up{\F}$ be the family of all sets
\emph{comparable} to at least one member of $\F$. Following Gowty, Horsley and Mammoliti~\cite{Gowty2024}, for $0\le m\le 2^n$ we set
\[\Phi(n,m)\;=\;\min\bigl\{\,|\ud{\F}|\;:\;\F\subseteq 2^{[n]},\ |\F|=m\,\bigr\}.\]
Following~\cite{Gowty2024}, we call a family $\F\subseteq 2^{[n]}$ with $\abs{\F}=m$ and $\abs{\ud{\F}}=\Phi(n,m)$ an $(n,m)$-\emph{witness family} (or just a witness family).

\subsection*{Background}
The problem of determining $\Phi(n,m)$ is a natural ``two-sided'' relative of the Kruskal--Katona theorem~\cite{Katona1968,Kruskal1963}:
there one minimises the shadow of a uniform family, here one minimises the total number of comparable sets over
families with sets of arbitrary sizes. The relation is closer than an analogy: the extremal families of the Kruskal--Katona theorem are the initial segments of the squashed order on the $k$-subsets of $[n]$
(also called the colex order), and the squashed order on all of $2^{[n]}$ is one of the two building blocks of the order we construct below, the other one being the lexicographic order,
which is its image under the inclusion-reversing map $A\mapsto[n]\setminus\{n+1-i\,:\,i\in A\}$. A different two-sided variant, in which the family consists of $k$-sets and one minimises
the number of $(k-1)$-sets and $(k+1)$-sets comparable to at least one of its members, was studied by Bashov~
\cite{Bashov2011a,Bashov2011,Bashov2013},
who showed that in general no Kruskal--Katona type theorem holds for this \emph{double-sided shadow}~\cite{Bashov2013b}.

Equivalently, $\Phi(n,m)-m$ is the minimum size of the vertex boundary of a set of $m$ vertices in the graph with vertex set $2^{[n]}$ in which two sets are adjacent whenever
one is a subset of the other. This graph contains the hypercube, whose vertex-isoperimetric problem is solved by Harper's theorem~\cite{Harper1966};
for uniqueness and stability versions of Harper's theorem see~\cite{Keevash2020,Raty2020}. A recurring theme in
vertex-isoperimetric problems is the existence of \emph{nested solutions},
that is, of a total order on the vertex set all of whose initial segments are optimal, as in Harper's theorem; see Harper's book~\cite{Harper2004} and Bezrukov's survey~\cite{Bezrukov1994}.
For orders whose initial segments minimise shadows in ranked posets, as in the Kruskal--Katona theorem, see the survey on Macaulay posets by Bezrukov and Leck~\cite{Bezrukov2004}.
Our main result provides such an order for the comparability graph of $2^{[n]}$.

A third motivation, which historically came first, concerns \emph{cross-Sperner} pairs: families $\F,\G$ such that no member of $\F$ is comparable to any member of $\G$ (the
name refers to Sperner's theorem on antichains~\cite{Sperner1928}; for general background on
Sperner theory see Engel~\cite{Engel1997}). Cross-Sperner pairs were studied by Seymour~\cite{Seymour1973} and by Gerbner, Lemons, Palmer, Patk\'os and Sz\'ecsi~\cite{Gerbner2012a},
who considered both the sum and the product of the sizes of the two families; improved bounds were obtained recently by Behague, Kuperus, Morrison and Wright~\cite{Behague2024}.
Since $\G$ is cross-Sperner with $\F$ precisely when $\G\subseteq 2^{[n]}\setminus\ud{\F}$, the maximum, over all families $\F$ of size $m$,
of the size of a largest cross-Sperner partner of $\F$ is exactly $2^n-\Phi(n,m)$; determining this quantity answers a question arising from~\cite{Gerbner2012a} (see~\cite{Gowty2024}).
A related but different problem asks for the minimum number of comparable pairs \emph{inside} a family of $m$ subsets of $[n]$. It goes back to a conjecture of Erd\H{o}s and Katona,
which was proved by Kleitman~\cite{Kleitman1968}, and it was studied more recently by Alon, Das, Glebov and Sudakov~\cite{Alon2015}.

\subsection*{Known results}
Throughout, for $0\le m\le 2^n$ we write
\begin{equation}\label{eq:f}
f(n,m)\;=\;2\sqrt{2^{n}m}-m\;=\;\sqrt{2^{n+2}m}-m.
\end{equation}
The following theorem collects the results proved in~\cite{Behague2024,Gowty2024}.
\begin{theorem}\label{thm:known}
Let $n\ge 0$ and $0\le m\le 2^n$.
\begin{enumerate}[label=(\roman*)]
\item\label{item:correlation_lb} \textup{(Lower bound~\cite[Corollary 1.2]{Gowty2024} and~\cite[Theorem 2.3]{Behague2024}).}
\begin{equation}\label{eq:correlation_lb}
 \Phi(n,m)\ \ge\ f(n,m)
\end{equation}
with equality if and only if $m2^{n}$ is a perfect square.
\item\label{item:GHM-recursion} \textup{(Recursion~\cite[Theorem 1.1]{Gowty2024}.)} For $n\in\{0,1\}$ the values are
\[\Phi(0,0)=\Phi(1,0)=0,\qquad\Phi(0,1)=1,\qquad\Phi(1,1)=\Phi(1,2)=2,\]
and for $n\ge2$,
\begin{equation}\label{eq:GHM-recursion}
    \Phi(n,m)=
\begin{cases}
2\,\Phi(n-2,m)+m, & 0\le m\le 2^{n-2},\\[2pt]
2^{n}-\max\{s\le2^{n-2}:\Phi(n,s)\le2^{n}-m\}, & 2^{n-2}<m\le2^{n} .
\end{cases}
\end{equation}
\item\label{item:GHM-formula} \textup{(Closed formula~\cite[Theorem 1.3]{Gowty2024}.)}
Let $1\le m\le 2^n$, let $\kappa=1$ if $n$ is even and $\kappa=2$ if $n$ is odd, and
let $k\ge1$ be the integer with $\kappa k(k-1)\le m<\kappa k(k+1)$. Then
\[\Phi(n,m)\;=\;\sqrt{\kappa2^{n}}\,\Bigl(2k-1+2\,\delta_{2\kappa k}\bigl(m-\kappa
k(k-1)\bigr)\Bigr)\;-\;m,\]
where the functions $\delta_i:\{0,1,\dots,i\}\to[0,1]$ are defined by $\delta_1(x)=x$ for $x\in\{0,1\}$, and for $i\geq 2$,
\begin{equation}\label{eq:def_delta}
    \delta_{i}(x)=
\begin{cases}
\tfrac12\,\delta_{\lfloor i/2\rfloor}(x), & 0\le x\le\lfloor i/2\rfloor,\\[2pt]
\tfrac12+\tfrac12\,\delta_{\lceil i/2\rceil}\bigl(x-\lfloor i/2\rfloor\bigr),& \lfloor i/2\rfloor+1\le x\le i .
\end{cases}
\end{equation}
\item\label{item:GHM-nested} \textup{(Nestedness~\cite[Theorem 1.4]{Gowty2024}.)}
    There is a chain $\F_{0}\subsetneq\F_{1}\subsetneq\cdots\subsetneq\F_{2^{n}}$ of families of subsets of $[n]$ with $|\F_{m}|=m$ and $|\ud{\F_{m}}|=\Phi(n,m)$ for every $m$.
\end{enumerate}
\end{theorem}
The recursion~\ref{item:GHM-recursion} is proved in~\cite{Gowty2024} by a generalised shifting argument. The chain in~\ref{item:GHM-nested} is constructed recursively~\cite[Section~6]{Gowty2024}: the families of size at most $2^{n-2}$ are obtained from the chain for $n-2$, their conjugates $2^{[n]}\setminus\ud{\rho(\F)}$ (with $\rho$ the reflection $i\mapsto n+1-i$ of the ground set) form a subchain of families of size at least $2^{n-2}$, and the gaps between consecutive conjugates are filled by an interpolation argument. So the construction does not give an explicit description of the chain. The paper~\cite{Gowty2024} closes with \enquote{By analogy to Harper’s theorem, it would be of interest to find a concise definition
for a total ordering of the subsets of [n] that induces a chain of families satisfying the conditions of Theorem 1.4.}

\subsection*{The order and the main result}
Our main result is an explicit total order on $2^{[n]}$ whose initial segments form a chain as in Theorem~\ref{thm:known}\ref{item:GHM-nested}.
It is built from two classical orders, the \emph{squashed order} $\lesscolex$ and the \emph{lexicographic order} $\lesslex$ (\emph{lex order} for short)\footnote{
If each set is written as the word of its elements in increasing order, then $\lesslex$ is
the dictionary order on these words, with the convention that a word comes \emph{after} all of its
extensions (as if every word ended with a letter larger than all elements of $[n]$); for $n=3$ the
lex order is $123,\,12,\,13,\,1,\,23,\,2,\,3,\,\emptyset$. This convention, opposite to that of an
ordinary dictionary, makes supersets precede their subsets, ensuring that initial intervals of the order are upsets. On sets of equal size it plays no role,
and $\lesslex$ restricts to the usual lexicographic order on $\binom{[n]}{k}$.
}, defined by
\begin{align*}
    A \lesscolex B &\iff\max A\symdif B\in B, & A \lesslex B &\iff\min A\symdif B\in A.
\end{align*}
For $x\in[2^n]$, let $\Isq{x}$ and $\Irl{x}$ denote the collections of the first $x$ sets in squashed and in lex order, respectively.
Moreover, $\Isq{0}=\Irl{0}=\emptyset$. Every $\Isq{x}$ is a downset and every $\Irl{y}$ is an upset of $2^{[n]}$.

Let $h=\lfloor n/2\rfloor$ and $\kappa=n+1-2h$, that is, $\kappa=1$ if $n$ is even, and $\kappa=2$ if $n$ is odd.
We introduce two functions $z,z':2^{[n]}\to\{1,2,\dots,2^{h}\}$:
\begin{itemize}
  \item $z(A)$ is the position of $A\cap[h]$ in lex order on the subsets of $[h]$, and
  \item $z'(A)$ is the position of $A\cap[n-h+1,n]$ in squashed order on the subsets of $[n-h+1,n]$.
\end{itemize}
We partition $2^{[n]}$ into \emph{blocks}
\[\begin{aligned}
\D_k&=\{A:\ z(A)\le k,\ z'(A)=k\} &&(1\le k\le 2^{h}),\\
\U_k&=\{A:\ z(A)=k+1,\ z'(A)\le k\} &&(1\le k\le 2^{h}-1),
\end{aligned}\]
so that $|\D_k|=|\U_k|=\kappa k$ (one of $k$ admissible halves, one forced half, and a free middle element when $n$ is odd), and
$\sum_k|\D_k|+\sum_k|\U_k|=\kappa2^{2h}=2^{n}$. We write $\D=\bigcup_{k}\D_k$ and $\U=\bigcup_{k}\U_k$, and define a total order $\le^{n}_{\ast}$
on $2^{[n]}$ by the following three rules:
\begin{enumerate}
    \item $\D_1<\U_1<\D_2<\U_2<\cdots<\U_{2^{h}-1}<\D_{2^{h}}$;
    \item inside each $\D_k$, sets appear in squashed order;
    \item inside each $\U_k$, sets appear in lex order.
\end{enumerate}
 For
$0\le m\le 2^{n}$, let $\F_m$ denote the family of the first $m$ sets, and write
$A_1<^{n}_{\ast}A_2<^{n}_{\ast}\cdots<^{n}_{\ast}A_{2^{n}}$ for the sets in order. We drop the
superscript $n$ whenever the ground set is clear. For example, for $n=4$ we have $h=2$ and $\kappa=1$, and the order is
\[12\ \big|\ 1\ \big|\ 13,\,123\ \big|\ 23,\,2\ \big|\ 14,\,24,\,124\ \big|\ 3,\,4,\,\emptyset\ \big|\ 34,\,134,\,234,\,1234,\]
where $13$ stands for $\{1,3\}$ and so on, and vertical bars separate the blocks $\D_1,\U_1,\dots,\D_4$.
For $n=3$ we have $h=1$ and $\kappa=2$, and the order is $1,\,12\ \big|\ 2,\,\emptyset\ \big|\ 3,\,13,\,23,\,123$.
More details for $n=4$ and $n=6$ are given in Table~\ref{tab:order_4} and Figure~\ref{fig:order_6} in Section~\ref{sec:order}.

\begin{theorem}\label{thm:main}
Let $n\ge0$, let $1\le m\le 2^n$, and let $a_m$ and $b_m$ be the smallest integers with $\F_m\subseteq\Isq{a_m}$ and $\F_m\subseteq\Irl{b_m}$, respectively.
\begin{enumerate}[label=(\roman*)]
  \item\label{item:main_intersection} $\F_m=\Isq{a_m}\cap\Irl{b_m}$.
  \item\label{item:main_closures} $\F_m^{\downarrow}=\Isq{a_m}$ and $\F_m^{\uparrow}=\Irl{b_m}$. In particular, $\ud{\F_m}=\Isq{a_m}\cup\Irl{b_m}$ and $\lvert\ud{\F_m}\rvert=a_m+b_m-m$.
  \item\label{item:main_opt} $\lvert\ud{\F_m}\rvert=\Phi(n,m)$, that is, every initial segment of $\le^n_\ast$ is a witness family.
\end{enumerate}
\end{theorem}
The numbers $a_m$ and $b_m$ are given explicitly in Proposition~\ref{prop:ab}, in terms of the functions $\delta_i$ from~\eqref{eq:def_delta}.
\begin{remark}\label{rem:KK}
The squashed order restricted to the $k$-subsets of $[n]$ is the colex order of the Kruskal--Katona theorem, whose initial segments have the smallest shadow among all families of $k$-sets of the same size.
By Theorem~\ref{thm:main}\ref{item:main_closures}, the down-closure $\down{\F_m}=\Isq{a_m}$ is an initial segment of the squashed order, so each of its layers is an initial segment of the colex order.
Dually, the map $\tau(A)=[n]\setminus\{n+1-i\,:\,i\in A\}$ reverses inclusion and maps initial segments of the lex order to initial segments of the squashed order (see the proof of Lemma~\ref{lem:sq_lex_closure}),
so $\tau$ maps each layer of the up-closure $\up{\F_m}=\Irl{b_m}$ to an initial segment of the colex order on the complementary layer. In this sense, both closures of our extremal families are compressed in the sense of the Kruskal--Katona theorem.
\end{remark}

\subsection*{Proof strategy and organisation}
A key tool is a theorem of Daykin, Kleitman and West~\cite{Daykin1979} (Theorem~\ref{thm:DKW} below): among all pairs consisting of a downset of size $x$ and an upset of size $y$,
the intersection is largest for the pair $(\Isq{x},\Irl{y})$. Since every family $\F$ satisfies $\F\subseteq\down{\F}\cap\up{\F}$, it follows that for every $(n,m)$ there is
a witness family of the form $\Isq{x}\cap\Irl{y}$ (Remark~\ref{rem:sq_lex_witness}). Theorem~\ref{thm:main} says considerably more:
the pairs $(a_m,b_m)$ can be chosen coordinatewise nondecreasing in $m$ with $\lvert\Isq{a_m}\cap\Irl{b_m}\rvert=m$, so that the witness families are nested,
the two closures of each of them are exactly the two initial segments, and the resulting chain has an explicit description.

Section~\ref{sec:prelim} collects preliminaries. In Section~\ref{sec:products} we characterise the witness families for the values of $m$ with equality in~\eqref{eq:correlation_lb}:
they are products of a downset and an upset on complementary sets of coordinates. Section~\ref{sec:duality} contains a duality between $\Phi(n,m)$ and cross-Sperner pairs~\cite[Lemma~2.1]{Gowty2024},
and Section~\ref{sec:bitreversal} the bit reversal permutations and the functions $\delta_i$.
Section~\ref{sec:order} analyses the order $\le_\ast$. Its blocks correspond to two partitions of $2^{[n]}$ into subcubes of dimension $\lceil n/2\rceil$, the initial segments
consisting of complete blocks are products, and the down- and up-closures grow by one subcube per block (Section~\ref{sec:geometry}).
The numbers $\lvert\ud{\F_m}\rvert$ satisfy the recursion of Theorem~\ref{thm:known}\ref{item:GHM-recursion}, and its two cases correspond to two symmetries of the order,
a self-similarity and a conjugation (Section~\ref{sec:selfsim_conj}).
Parts~\ref{item:main_intersection} and~\ref{item:main_closures} of Theorem~\ref{thm:main} are proved in Section~\ref{sec:closures}, and $a_m$ and $b_m$ are determined in Section~\ref{sec:ab}.
The recursion for $\Phi(n,m)$ was proved in~\cite{Gowty2024} by generalised shifting. In Section~\ref{sec:independent_proof} we give an independent proof, based on the theorem of Daykin,
Kleitman and West and the Harris--Kleitman inequality. In Section~\ref{sec:optimality} we put the two recursions together and prove Theorem~\ref{thm:main}\ref{item:main_opt}, so that our proof of Theorem~\ref{thm:main}
does not depend on generalised shifting. Combined with Section~\ref{sec:ab}, this yields a new proof of the closed formula in Theorem~\ref{thm:known}\ref{item:GHM-formula} (Corollary~\ref{cor:closed_formula}),
and of course Theorem~\ref{thm:main} implies Theorem~\ref{thm:known}\ref{item:GHM-nested}. Section~\ref{sec:optimality} also discusses algorithmic consequences: $\Phi(n,m)$ can be computed with $O(n)$
arithmetic operations, and membership in the extremal family $\F_m$ can be decided in time $O(n)$.
We conclude in Section~\ref{sec:conclusion} with some remarks on product constructions for general $m$ and a list of open questions.

\subsection*{Use of generative AI in this work}
Here we describe how generative AI was used in the research for this paper. Its use in the preparation of the manuscript is described in the declaration at the end of the paper. AI was used to draft parts of the arguments in Sections~\ref{sec:prelim}--\ref{sec:optimality}, which were then checked, and where necessary corrected, by the authors. The original contributions of the authors are (1)~the order $\le_\ast$ itself, (2)~initial versions of some of the proofs in Section~\ref{sec:order}, which were refined and extended in an iterative process with the AI tool, (3)~the geometric picture described in Section~\ref{sec:geometry}, and (4)~the verification of all statements.

\section{Preliminaries}\label{sec:prelim}
In this section we collect the tools that are used in Sections~\ref{sec:order}--\ref{sec:optimality}: products of a downset and an upset, which describe the witness families
in the equality case of~\eqref{eq:correlation_lb} (Section~\ref{sec:products}), a duality between $\Phi(n,m)$ and cross-Sperner pairs (Section~\ref{sec:duality}), and the bit reversal permutations
together with the functions $\delta_i$ from~\eqref{eq:def_delta} (Section~\ref{sec:bitreversal}).

\subsection{Products and the equality case}\label{sec:products}
A family $\mathcal X\subseteq 2^{[n]}$ is a \emph{downset} if $S\subseteq X\in\mathcal X$ implies $S\in\mathcal X$,
and $\mathcal Y$ is an \emph{upset} if $S\supseteq Y\in\mathcal Y$ implies $S\in\mathcal Y$. Clearly $\down{\F}$ is the
smallest downset containing $\F$ and $\up{\F}$ the smallest upset.
A family $\F$ is \emph{convex} if $\down{\F}\cap\up{\F}=\F$; equivalently, if $F_1\subseteq A\subseteq F_2$ with $F_1,F_2\in\F$ implies $A\in\F$.
As observed in~\cite{Behague2024,Gowty2024}, for every $(n,m)$ there is always a convex witness family.

In~\cite{Behague2024}, the lower bound~\eqref{eq:correlation_lb} is derived from the Harris--Kleitman inequality~\cite{Harris1960,Kleitman1966}; for the characterisation of the equality case see~\cite{Ahlswede1995}.
\begin{lemma}[Harris--Kleitman inequality]\label{lem:HK_ineq}
If $\mathcal X\subseteq 2^{[n]}$ is a downset and $\mathcal Y\subseteq2^{[n]}$ is an upset, then
\begin{equation}\label{eq:HK_ineq}
    \frac{|\mathcal X\cap\mathcal Y|}{2^n}\;\le\;\frac{|\mathcal X|}{2^n}\,\frac{|\mathcal Y|}{2^n}\,,
\end{equation}
with equality if and only if there are a partition $[n]=X\cup Y$, a downset $\A\subseteq 2^{X}$ and an upset $\B\subseteq 2^{Y}$ with
\[\mathcal X=\{S\subseteq[n]\,:\,S\cap X\in\A\}\qquad\text{and}\qquad\mathcal Y=\{S\subseteq[n]\,:\,S\cap Y\in\B\}.\]
\end{lemma}
The families appearing in the equality case give rise to the following construction.
\begin{lemma}[Product construction]\label{lem:product}
Let $[n]=X\cup Y$ be a partition of the ground set, let $\A\subseteq2^{X}$ be a nonempty downset and $\B\subseteq2^{Y}$ a nonempty upset, and set
\[\F\;=\;\{S\subseteq[n]:\ S\cap X\in\A,\ S\cap Y\in\B\}=\{A\cup B\,:\,A\in\A,\,B\in\B\}.\]
Then $\down{\F}=\{T: T\cap X\in\A\}$, $\up{\F}=\{T: T\cap Y\in\B\}$, so that
\[|\F|=\abs{\A}\abs{\B},\qquad |\ud{\F}|\;=\;\abs{\A}2^{\abs{Y}}+\abs{\B}2^{\abs{X}}-\abs{\A}\abs{\B}.\]
\end{lemma}
\begin{proof}
Straightforward.
\end{proof}
From Lemma~\ref{lem:HK_ineq} we deduce a complete description of the witness families achieving equality in~\eqref{eq:correlation_lb}.
\begin{theorem}\label{thm:structure}
Let $1\le m< 2^{n}$ such that $m2^n$ is a square.
Then $\Phi(n,m)=f(n,m)=2\sqrt{2^{n}m}-m$, and a family
$\F$ with $|\F|=m$ satisfies $|\ud{\F}|=\Phi(n,m)$ if and only if there are a partition
$[n]=X\cup Y$, a downset $\A\subseteq2^{X}$ and an upset $\B\subseteq2^{Y}$ such that
\[\F=\{S\subseteq[n]:\ S\cap X\in\A,\ S\cap Y\in\B\}\qquad\text{and}\qquad
|\A|\,2^{\abs{Y}}\;=\;|\B|\,2^{\abs{X}}\;=\;\sqrt{2^{n}m}.\]
\end{theorem}
\begin{proof}
    By Theorem~\ref{thm:known}\ref{item:correlation_lb}, $\Phi(n,m)=f(n,m)$. Let $\F$ be an $(n,m)$-witness family, that is, $|\F|=m$ and $|\ud{\F}|=f(n,m)$, and put $\mathcal X=\down{\F}$, $\mathcal Y=\up{\F}$,
$t=|\mathcal X\cap\mathcal Y|\ge m$. Then
\[f(n,m)=|\mathcal X|+|\mathcal Y|-t\;{\ge}\;2\sqrt{|\mathcal X||\mathcal Y|}-t\;\ge\;2\sqrt{2^nt}-t\;\ge\;2\sqrt{2^nm}-m=f(n,m),\]
where the first inequality is the AM--GM inequality, the second one is~\eqref{eq:HK_ineq}, and the third one is the fact that
the function $t\mapsto 2\sqrt{2^nt}-t$ is strictly increasing on the interval $[0,2^n]$.
In this chain, every inequality is an equality, hence $t=m$, $\abs{\mathcal X}=\abs{\mathcal Y}$,
and equality in~\eqref{eq:HK_ineq} holds. Lemma~\ref{lem:HK_ineq} implies that $\mathcal F$ has the
claimed structure. The converse direction (that every family with the described structure is a witness)
    follows from Lemma~\ref{lem:product}.
\end{proof}
In general, the witness families in Theorem~\ref{thm:structure} are not unique, and different witness families may come from different partitions $[n]=X\cup Y$.
For example, $\{56,\,456,\,156,\,1456\}$ (with $X=\{1,2,3\}$, $\A=\{\emptyset,\{1\}\}$, $\B=\{\{5,6\},\{4,5,6\}\}$) and $\{56,\,156,\,256,\,356\}$ (with $X=\{1,2,3,4\}$,
$\A=\{\emptyset,\{1\},\{2\},\{3\}\}$, $\B=\{\{5,6\}\}$) are both $(6,4)$-witness families: in both cases $\abs{\A}2^{\abs{Y}}=\abs{\B}2^{\abs{X}}=16=\sqrt{2^6\cdot4}$.
A product with $X=\{4,5,6\}$ and $Y=\{1,2,3\}$ is shown in Figure~\ref{fig:F9}(a) in Section~\ref{sec:order}.

\begin{remark}\label{remark:products_for_nice_2-powers}
    The theorem covers in particular $m=2^{a}$ with $a\equiv n\pmod 2$, where one may take $X=\{i\in[n]\,:\,i> n/2\}$,
$Y=\{i\in[n]\,:\,i\leq n/2\}$, $\A=\{A\in 2^X\,:\,A\subseteq\left[\frac{n+a}{2}\right]\}$, $\B=\{A\,:\,[\frac{n-a}{2}]\subseteq A\subseteq Y\}$ and recover the \emph{centred subcube} $\mathcal{C}_{n,a}$ of~\cite{Gowty2024}:
$\mathcal C_{n,a}=\left\{A\subseteq[n]\,:\,[\tfrac{n-a}{2}]\subseteq A\subseteq[\tfrac{n+a}{2}]\right\}$.
The initial segments $\F_{2^a}$ of our order are exactly these centred subcubes (Corollary~\ref{cor:cube_filtration}), and more generally, every initial segment $\F_m$ with $m2^n$ a square is a product as in Theorem~\ref{thm:structure} (Remark~\ref{rem:products}).
\end{remark}

Products of a downset and an upset also give upper bounds on $\Phi(n,m)$ for general $m$. We come back to this in Section~\ref{sec:conclusion}.

\subsection{Complements of comparability families}\label{sec:duality}
The following duality is the basis of the second case of the recursion~\eqref{eq:GHM-recursion}. It is~
\cite[Lemma~2.1]{Gowty2024}, but we include the short proof, which uses neither shifting nor the recursion.
\begin{lemma}\label{lem:duality}
For all $n\ge 0$ and $0\le m\le 2^n$,
\[\Phi(n,m)=2^n-\max\left\{s\in\{0,1,\dots,2^n\}\,:\,\Phi(n,s)\le 2^n-m\right\}.\]
\end{lemma}
\begin{proof}
Note that two families $\F$ and $\G$ form a cross-Sperner pair, that is, no member of $\F$ is comparable to a member of $\G$, if and only if $\G\cap\ud{\F}=\emptyset$, if and only if $\F\cap\ud{\G}=\emptyset$.
Let $s\in\{0,1,\dots,2^n\}$ with $\Phi(n,s)\le 2^n-m$, and let $\G$ be an $(n,s)$-witness family. Then $2^{[n]}\setminus\ud{\G}$ has at least $m$ members, and we choose a family $\F$ of
$m$ of them. As $\F\cap\ud{\G}=\emptyset$, we have $\G\cap\ud{\F}=\emptyset$, hence $\Phi(n,m)\le\lvert\ud{\F}\rvert\le 2^n-\lvert\G\rvert=2^n-s$. Conversely, let $\F$ be an $(n,m)$-witness family and
$\G=2^{[n]}\setminus\ud{\F}$, so that $s_0\coloneqq\lvert\G\rvert=2^n-\Phi(n,m)$. As $\G\cap\ud{\F}=\emptyset$, we have $\F\cap\ud{\G}=\emptyset$, hence $\Phi(n,s_0)\le\lvert\ud{\G}\rvert\le 2^n-m$.
So the maximum is at least $s_0=2^n-\Phi(n,m)$, and together with the first part this proves the lemma.
\end{proof}

\subsection{Bit reversal and the functions \texorpdfstring{$\delta_i$}{delta\_i}}\label{sec:bitreversal}
We use the bijections $\val:2^{[n]}\to\{0,1,\dots,2^n-1\}$  and $\rho:2^{[n]}\to 2^{[n]}$ defined by
\begin{align*}
    \val(A)&=\sum_{i\in A}2^{i-1}, & \rho(A) &= \{n+1-x\,:\,x\in A\},
\end{align*}
by which the squashed and the lex order can be characterised as follows:
\begin{align*}
    A \lesscolex B &\iff\val(A)<\val(B), & A \lesslex B &\iff\val(\rho A)>\val(\rho B).
\end{align*}
As usual, we extend the map $\rho$ to families $\F\subseteq 2^{[n]}$ by $\rho(\F)=\left\{\rho(A)\,:\,A\in\F\right\}$.

Every $\delta_i$ can be interpreted as a sequence of length $i+1$. To illustrate the recursive structure and to guide the intuition, we write down the first few of these sequences.
\begin{itemize}\itemsep=.2cm
    \item[] $\delta_1:\ 0,\,1$;\qquad$\delta_2$: $0,\,\frac12,\,1$;\qquad $\delta_3$: $0,\,\frac12,\,\frac34,\,1$;\qquad $\delta_4$: $0,\,\frac14,\,\frac12,\,\frac34,\,1$;\qquad $\delta_5:\ 0,\,\frac14,\,\frac12,\,\frac34,\,\frac78,\,1$
    \item[] $\delta_6:\ 0,\,\frac14,\,\frac38,\,\frac12,\,\frac34,\,\frac78,\,1$;\qquad $\delta_7:\ 0,\,\frac14,\,\frac38,\,\frac12,\,\frac58,\,\frac34,\,\frac78,\,1$;\qquad $\delta_8:\ 0,\,\frac18,\,\frac14,\,\frac38,\,\frac12,\,\frac58,\,\frac34,\,\frac78,\,1$
\end{itemize}
We need some properties of the functions $\delta_i$.
\begin{lemma}\label{lem:prop_delta}
    Let $i$ be a positive integer, let $\delta_i:\{0,1,\dots,i\}\to[0,1]$ be defined by~\eqref{eq:def_delta}, and let $r$ be an integer with $2^r\geq i$.
    \begin{enumerate}[label=(\roman*)]
        \item\label{item:delta_inc} $\delta_i$ is strictly increasing. More precisely, $\delta_i(t)\geq\delta_i(t-1)+\frac{1}{2^r}$ for all $t\in\{1,2,\dots,i\}$.
        \item\label{item:delta_integer} $2^r\delta_i(t)$ is an integer for every $t\in\{0,1,\dots,i\}$.
        \item\label{item:delta_2powers} If $i=2^r$ then $\delta_i(t)=t/2^r$ for every $t\in\{0,1,\dots,i\}$.
    \end{enumerate}
\end{lemma}
\begin{proof}
We use induction on $i$. For $i=1$ all three statements are clear. Let $i\ge 2$, so that $r\ge 1$, and put $x=\lfloor i/2\rfloor$ and $y=\lceil i/2\rceil$. Then $2^{r-1}\ge y\ge x\ge 1$, as $2^{r-1}$ is an integer with $2^{r-1}\ge i/2$.
By induction, $\delta_j(0)=0$ and $\delta_j(j)=1$ for all $j$. By~\eqref{eq:def_delta}, the difference $\delta_i(t)-\delta_i(t-1)$ equals $\frac12(\delta_x(t)-\delta_x(t-1))$ for $t\le x$,
$\frac12\delta_y(1)=\frac12(\delta_y(1)-\delta_y(0))$ for $t=x+1$, and $\frac12(\delta_y(t-x)-\delta_y(t-x-1))$ for $t\ge x+2$. So~(i) follows from the induction hypothesis for $\delta_x$ and $\delta_y$
with $r-1$ in place of $r$. Similarly, $2^r\delta_i(t)$ equals $2^{r-1}\delta_x(t)$ or $2^{r-1}+2^{r-1}\delta_y(t-x)$, which gives~(ii). If $i=2^r$, then $x=y=2^{r-1}$, and by induction
$\delta_i(t)=\frac12\cdot t/2^{r-1}=t/2^r$ for $t\le x$ and $\delta_i(t)=\frac12+\frac12(t-x)/2^{r-1}=t/2^r$ for $t>x$, which is~(iii).
\end{proof}

In Section~\ref{sec:ab}, we need a formal description of the process ``take the first $k$ sets with respect to one order and sort them according to the other order''. This can be achieved nicely using the \emph{bit reversal permutations}. For each nonnegative integer $r$, let $\beta_r$ be the permutation of the set $\{0,1,\dots,2^r-1\}$ defined by
\begin{equation}\label{eq:def_beta}
    \beta_r\left(\sum_{i=1}^{r}x_{i}2^{i-1}\right)=\sum_{i=1}^{r}x_{i}2^{r-i}\qquad\text{for every $(x_1,\dots,x_r)\in\{0,1\}^r$.}
\end{equation}
Bit reversal is the counterpart of the reflection $i\mapsto r+1-i$ of the ground set: for $B\subseteq[r]$ and $\rho_r(B)=\{r+1-i\,:\,i\in B\}$ we have $\val(\rho_r(B))=\beta_r(\val(B))$. As a consequence,
the lex order on $2^{[r]}$ lists the sets $B$ in decreasing order of $\beta_r(\val(B))$, while the squashed order lists them in increasing order of $\val(B)$. Note also that $\beta_r$ is an involution
and that $\beta_r(2^r-1-u)=2^r-1-\beta_r(u)$ for all $u$.
\begin{lemma}\label{lem:beta-delta}
    Let $r\ge 0$ and $1\le k\le 2^r$, and let $\lambda_1(k)<\lambda_2(k)<\dots<\lambda_k(k)$ be the elements of the set $\beta_r(\{0,1,\dots,k-1\})$ in increasing order. Then
    \[\lambda_{k+1-t}(k)=2^r\left(1-\delta_k(t)\right)\qquad\text{for }t=1,2,\dots,k.\]
\end{lemma}
\begin{proof}
    Induction on $k$. For $k=1$ and $t=1$, $\lambda_1(1)=0=2^r(1-\delta_1(1))$. For $k\geq 2$ (hence $r\ge 1$), set $x=\lfloor k/2\rfloor$ and $y=\lceil k/2\rceil$, so that $x+y=k$. We split the set $\{0,1,\dots,k-1\}$ into the even and the odd numbers:
    \begin{itemize}
        \item For $v=2u$ ($u=0,1,\dots,y-1$), $\beta_r(v)=\frac12\beta_r(u)<2^{r-1}$,
        \item For $v=2u+1$ ($u=0,1,\dots,x-1$), $\beta_r(v)=2^{r-1}+\frac12\beta_r(u)\geq 2^{r-1}$.
    \end{itemize}
    As a consequence, the sequence $(\lambda_1(k),\dots,\lambda_k(k))$ starts with the $y$ elements $\beta_r(2u)$ followed by the $x$ elements $\beta_r(2u+1)$, and then we can use the induction hypothesis:
    \begin{description}
        \item[Case 1 ($t\geq x+1$)] Then $k+1-t\leq y$ and $\delta_k(t)=\frac12+\frac12\delta_y(t-x)$, hence
        \[\lambda_{k+1-t}(k)=\lambda_{y+1-(t-x)}(k)=\frac12\lambda_{y+1-(t-x)}(y)=2^r\left(\frac12-\frac12\delta_y(t-x)\right){=}2^r\left(1-\delta_k(t)\right).\]
        \item[Case 2 ($t\leq x$)] Then $k+1-t>y$ and $\delta_k(t)=\frac12\delta_x(t)$, hence
        \[\lambda_{k+1-t}(k)=2^{r-1}+\frac12\lambda_{x+1-t}(x)=2^{r-1}+2^r\left(\frac12-\frac12\delta_x(t)\right){=}2^r\left(1-\delta_k(t)\right).\qedhere\]
    \end{description}
\end{proof}
The bit reversal permutation is a classical tool, for instance in fast Fourier transform algorithms (see~\cite{Karp1996}), and the sets $\beta_r(\{0,1,\dots,k-1\})$ appearing in Lemma~\ref{lem:beta-delta} are studied under the name \emph{pruned bit reversal permutations}~\cite{Mansour2013,Mansour2013a}. Equivalently, Lemma~\ref{lem:beta-delta} says that $\{1-\delta_k(t)\,:\,1\le t\le k\}$ is the set of the first $k$ terms of the \emph{van der Corput sequence} $0,\frac12,\frac14,\frac34,\frac18,\frac58,\dots$ (see~\cite{Faure2015}).

\section{The order}\label{sec:order}
In this section we analyse the order $\le_\ast$ defined in Section~\ref{sec:intro} and prove parts~\ref{item:main_intersection} and~\ref{item:main_closures} of Theorem~\ref{thm:main}; part~\ref{item:main_opt} is proved in Section~\ref{sec:optimality}; the structure of the argument is outlined at the end of Section~\ref{sec:intro}.

\subsection{Notation and an example}
Recall the parameters $h=\lfloor n/2\rfloor$ and $\kappa=n+1-2h$ from Section~\ref{sec:intro}. Throughout we abbreviate
\begin{equation}\label{eq:sidelength}
M\;=\;2^{n-h}\;=\;\kappa2^{h}\;=\;2^{\lceil n/2\rceil}\;=\;\sqrt{\kappa2^{n}}.
\end{equation}

We use the bijections $\val$ and $\rho$ from Section~\ref{sec:bitreversal}; recall that $A\lesscolex B$ if and only if $\val(A)<\val(B)$, and $A\lesslex B$ if and only if $\val(\rho A)>\val(\rho B)$.

For $A\subseteq[n]$, we define the \emph{first half} $F(A)=A\cap[h]$ and the \emph{second half} $S(A)=A\cap[n-h+1,n]$. So $z(A)$ is the position of $F(A)$ in lex order on the subsets of $[h]$, and $z'(A)$ is the position of $S(A)$ in squashed order on the subsets of $[n-h+1,n]$. Both $z(A)$ and $z'(A)$ depend on $A$ only through $F(A)$, respectively $S(A)$; accordingly we also write $z(F)$ for $F\subseteq[h]$ and $z'(S)$ for $S\subseteq[n-h+1,n]$. The functions $z$ and $z'$ can be expressed using the maps $\val$ and $\rho$:
    \begin{equation}\label{eq:z-val}
    z(A) = 2^h-\left\lfloor\frac{\val(\rho A)}{M}\right\rfloor,\qquad z'(A) = 1+\left\lfloor\frac{\val(A)}{M}\right\rfloor.
    \end{equation}

By~\eqref{eq:z-val}, every set of $\D_j$ precedes every set of $\D_k$ in squashed order for $j<k$, and likewise for the $\U_k$ in lex order; hence $\leq^n_\ast$ agrees globally with the squashed order on $\D$ and with the lex order on $\U$:
\begin{align*}
    \forall A,B\in\D&: A\leq^n_\ast B\iff A\leqcolex B, & \forall A,B\in\U&: A\leq^n_\ast B\iff A\leqlex B.
\end{align*}

The initial segments which are unions of complete blocks will play a special role:
\begin{align*}
  \G_k =\F_{\kappa k^2} &= \D_1\cup\U_1\cup\dots\cup\D_{k-1}\cup\U_{k-1}\cup\D_k\\ &=\{A\subseteq[n]\,:\,\max\{z(A),\,z'(A)\}\leq k\} &&\text{for }k=1,2,\dots,2^h, \\
  \HH_k =\F_{\kappa k(k+1)} &= \D_1\cup\U_1\cup\dots\cup\D_{k-1}\cup\U_{k-1}\cup\D_k\cup\U_k\\ &=\{A\subseteq[n]\,:\,\max\{z(A)-1,z'(A)\}\leq k\} &&\text{for }k=1,2,\dots,2^h-1.
\end{align*}
Furthermore, we put $\G_0=\HH_0=\emptyset$.
\begin{example}\label{ex:order6}
Table~\ref{tab:order_4} shows the order $\le^4_\ast$ together with the numbers from Theorem~\ref{thm:main}, and Figure~\ref{fig:order_6} shows the order $\le^6_\ast$ in the $z$-$z'$ plane.
In both cases $a_m$ and $b_m$ never decrease, and at most one of them changes when a set is added; this is explained in Section~\ref{sec:closures}.
The positions $1,\dots,16$ in the lower left $4\times 4$ square of Figure~\ref{fig:order_6} have the same $z$- and $z'$-values as the sets $A_1,\dots,A_{16}$ in Table~\ref{tab:order_4},
an instance of the self-similarity in Proposition~\ref{prop:selfsim}.
\begin{table}[htb]
    \centering
    \caption{The order $\le^4_\ast$, with $z(A_m)$, $z'(A_m)$, the numbers $a_m$ and $b_m$ of Theorem~\ref{thm:main}, and $\lvert\ud{\F_m}\rvert=a_m+b_m-m$. Vertical rules separate the blocks.}\label{tab:order_4}
    {\small\setlength{\tabcolsep}{3.2pt}
    \begin{tabular}{@{}l|c|c|cc|cc|ccc|ccc|cccc@{}}
    \toprule
     & $\D_1$ & $\U_1$ & \multicolumn{2}{c|}{$\D_2$} & \multicolumn{2}{c|}{$\U_2$} & \multicolumn{3}{c|}{$\D_3$} & \multicolumn{3}{c|}{$\U_3$} & \multicolumn{4}{c}{$\D_4$}\\ \midrule
    $m$ & 1 & 2 & 3 & 4 & 5 & 6 & 7 & 8 & 9 & 10 & 11 & 12 & 13 & 14 & 15 & 16\\
    $A_m$ & $12$ & $1$ & $13$ & $123$ & $23$ & $2$ & $14$ & $24$ & $124$ & $3$ & $4$ & $\emptyset$ & $34$ & $134$ & $234$ & $1234$\\
    $z(A_m)$ & 1 & 2 & 2 & 1 & 3 & 3 & 2 & 3 & 1 & 4 & 4 & 4 & 4 & 2 & 3 & 1\\
    $z'(A_m)$ & 1 & 1 & 2 & 2 & 2 & 1 & 3 & 3 & 3 & 2 & 3 & 1 & 4 & 4 & 4 & 4\\ \midrule
    $a_m$ & 4 & 4 & 6 & 8 & 8 & 8 & 10 & 11 & 12 & 12 & 12 & 12 & 13 & 14 & 15 & 16\\
    $b_m$ & 4 & 8 & 8 & 8 & 10 & 12 & 12 & 12 & 12 & 14 & 15 & 16 & 16 & 16 & 16 & 16\\
    $\lvert\ud{\F_m}\rvert$ & 7 & 10 & 11 & 12 & 13 & 14 & 15 & 15 & 15 & 16 & 16 & 16 & 16 & 16 & 16 & 16\\
    \bottomrule
    \end{tabular}}
\end{table}
\begin{figure}[htb]
    \centering
    \scalebox{1.3}{\begin{tikzpicture}[scale=0.72,>=Stealth,every node/.style={font=\small}]
    \foreach \k in {1,...,8}{\fill[blue!12] (0,\k-1) rectangle (\k,\k);}
    \foreach \k in {1,...,7}{\fill[red!14]  (\k,0) rectangle (\k+1,\k);}
    \fill[red!28]  (5,0) rectangle (6,5);
    \fill[blue!24]  (0,4) rectangle (5,5);
    \draw[gray!45,very thin] (0,0) grid (8,8);
    \draw[thick] (0,0) rectangle (8,8);
    \draw[black!35,dashed,thin] (0,8) -- (8,0);
    \draw[line width=1.3pt] (0,0) rectangle (4,4);
    \node at (0.5,0.5) {\tiny$1$};
    \node at (1.5,0.5) {\tiny$2$};
    \node at (2.5,0.5) {\tiny$6$};
    \node at (3.5,0.5) {\tiny$12$};
    \node at (4.5,0.5) {\tiny$20$};
    \node at (5.5,0.5) {\tiny$30$};
    \node at (6.5,0.5) {\tiny$42$};
    \node at (7.5,0.5) {\tiny$56$};
    \node at (0.5,1.5) {\tiny$4$};
    \node at (1.5,1.5) {\tiny$3$};
    \node at (2.5,1.5) {\tiny$5$};
    \node at (3.5,1.5) {\tiny$10$};
    \node at (4.5,1.5) {\tiny$18$};
    \node at (5.5,1.5) {\tiny$27$};
    \node at (6.5,1.5) {\tiny$39$};
    \node at (7.5,1.5) {\tiny$52$};
    \node at (0.5,2.5) {\tiny$9$};
    \node at (1.5,2.5) {\tiny$7$};
    \node at (2.5,2.5) {\tiny$8$};
    \node at (3.5,2.5) {\tiny$11$};
    \node at (4.5,2.5) {\tiny$19$};
    \node at (5.5,2.5) {\tiny$28$};
    \node at (6.5,2.5) {\tiny$40$};
    \node at (7.5,2.5) {\tiny$54$};
    \node at (0.5,3.5) {\tiny$16$};
    \node at (1.5,3.5) {\tiny$14$};
    \node at (2.5,3.5) {\tiny$15$};
    \node at (3.5,3.5) {\tiny$13$};
    \node at (4.5,3.5) {\tiny$17$};
    \node at (5.5,3.5) {\tiny$26$};
    \node at (6.5,3.5) {\tiny$37$};
    \node at (7.5,3.5) {\tiny$50$};
    \node at (0.5,4.5) {\tiny$25$};
    \node at (1.5,4.5) {\tiny$22$};
    \node at (2.5,4.5) {\tiny$23$};
    \node at (3.5,4.5) {\tiny$21$};
    \node at (4.5,4.5) {\tiny$24$};
    \node at (5.5,4.5) {\tiny$29$};
    \node at (6.5,4.5) {\tiny$41$};
    \node at (7.5,4.5) {\tiny$55$};
    \node at (0.5,5.5) {\tiny$36$};
    \node at (1.5,5.5) {\tiny$33$};
    \node at (2.5,5.5) {\tiny$34$};
    \node at (3.5,5.5) {\tiny$31$};
    \node at (4.5,5.5) {\tiny$35$};
    \node at (5.5,5.5) {\tiny$32$};
    \node at (6.5,5.5) {\tiny$38$};
    \node at (7.5,5.5) {\tiny$51$};
    \node at (0.5,6.5) {\tiny$49$};
    \node at (1.5,6.5) {\tiny$45$};
    \node at (2.5,6.5) {\tiny$47$};
    \node at (3.5,6.5) {\tiny$43$};
    \node at (4.5,6.5) {\tiny$48$};
    \node at (5.5,6.5) {\tiny$44$};
    \node at (6.5,6.5) {\tiny$46$};
    \node at (7.5,6.5) {\tiny$53$};
    \node at (0.5,7.5) {\tiny$64$};
    \node at (1.5,7.5) {\tiny$60$};
    \node at (2.5,7.5) {\tiny$62$};
    \node at (3.5,7.5) {\tiny$58$};
    \node at (4.5,7.5) {\tiny$63$};
    \node at (5.5,7.5) {\tiny$59$};
    \node at (6.5,7.5) {\tiny$61$};
    \node at (7.5,7.5) {\tiny$57$};
    \node[below,font=\tiny] at (0.5,-0.10) {$1$};
    \node[below,font=\tiny] at (0.5,-0.58) {$123$};
    \node[below,font=\tiny] at (1.5,-0.10) {$2$};
    \node[below,font=\tiny] at (1.5,-0.58) {$12$};
    \node[below,font=\tiny] at (2.5,-0.10) {$3$};
    \node[below,font=\tiny] at (2.5,-0.58) {$13$};
    \node[below,font=\tiny] at (3.5,-0.10) {$4$};
    \node[below,font=\tiny] at (3.5,-0.58) {$1$};
    \node[below,font=\tiny] at (4.5,-0.10) {$5$};
    \node[below,font=\tiny] at (4.5,-0.58) {$23$};
    \node[below,font=\tiny] at (5.5,-0.10) {$6$};
    \node[below,font=\tiny] at (5.5,-0.58) {$2$};
    \node[below,font=\tiny] at (6.5,-0.10) {$7$};
    \node[below,font=\tiny] at (6.5,-0.58) {$3$};
    \node[below,font=\tiny] at (7.5,-0.10) {$8$};
    \node[below,font=\tiny] at (7.5,-0.58) {$\emptyset$};
    \node[left,font=\tiny] at (-0.10,0.5) {$1$};
    \node[left,font=\tiny] at (-0.62,0.5) {$\emptyset$};
    \node[left,font=\tiny] at (-0.10,1.5) {$2$};
    \node[left,font=\tiny] at (-0.62,1.5) {$4$};
    \node[left,font=\tiny] at (-0.10,2.5) {$3$};
    \node[left,font=\tiny] at (-0.62,2.5) {$5$};
    \node[left,font=\tiny] at (-0.10,3.5) {$4$};
    \node[left,font=\tiny] at (-0.62,3.5) {$45$};
    \node[left,font=\tiny] at (-0.10,4.5) {$5$};
    \node[left,font=\tiny] at (-0.62,4.5) {$6$};
    \node[left,font=\tiny] at (-0.10,5.5) {$6$};
    \node[left,font=\tiny] at (-0.62,5.5) {$46$};
    \node[left,font=\tiny] at (-0.10,6.5) {$7$};
    \node[left,font=\tiny] at (-0.62,6.5) {$56$};
    \node[left,font=\tiny] at (-0.10,7.5) {$8$};
    \node[left,font=\tiny] at (-0.62,7.5) {$456$};

%    \node[below,font=\scriptsize] at (4,-1.15) {$z(A)$, i.e.\ $F(A)=A\cap\{1,2,3\}$ in lex order $\longrightarrow$};
%    \node[font=\scriptsize,rotate=90,anchor=south] at (-1.75,4) {$z'(A)$, i.e.\ $S(A)=A\cap\{4,5,6\}$ in squashed order $\longrightarrow$};
  \end{tikzpicture}}
    \caption{The order $\le^{6}_{\ast}$ in the $z$-$z'$ plane. The columns are labelled with the $z$-values and the corresponding subsets of $\{1,2,3\}$, the rows with the $z'$-values and the corresponding subsets of $\{4,5,6\}$. The entry in each cell is the position of the corresponding set in the order $\le^{6}_{\ast}$. Blue cells form the blocks $\D_k$ and red cells the blocks $\U_k$; the blocks $\D_5$ and $\U_5$ are highlighted. The thick square is $\F_{16}=\G_4$, a copy of $\le^4_\ast$ (Proposition~\ref{prop:selfsim}), and $\rho$ acts as the reflection in the dashed antidiagonal (see~\eqref{eq:z_rho}). \aifig}\label{fig:order_6}
\end{figure}
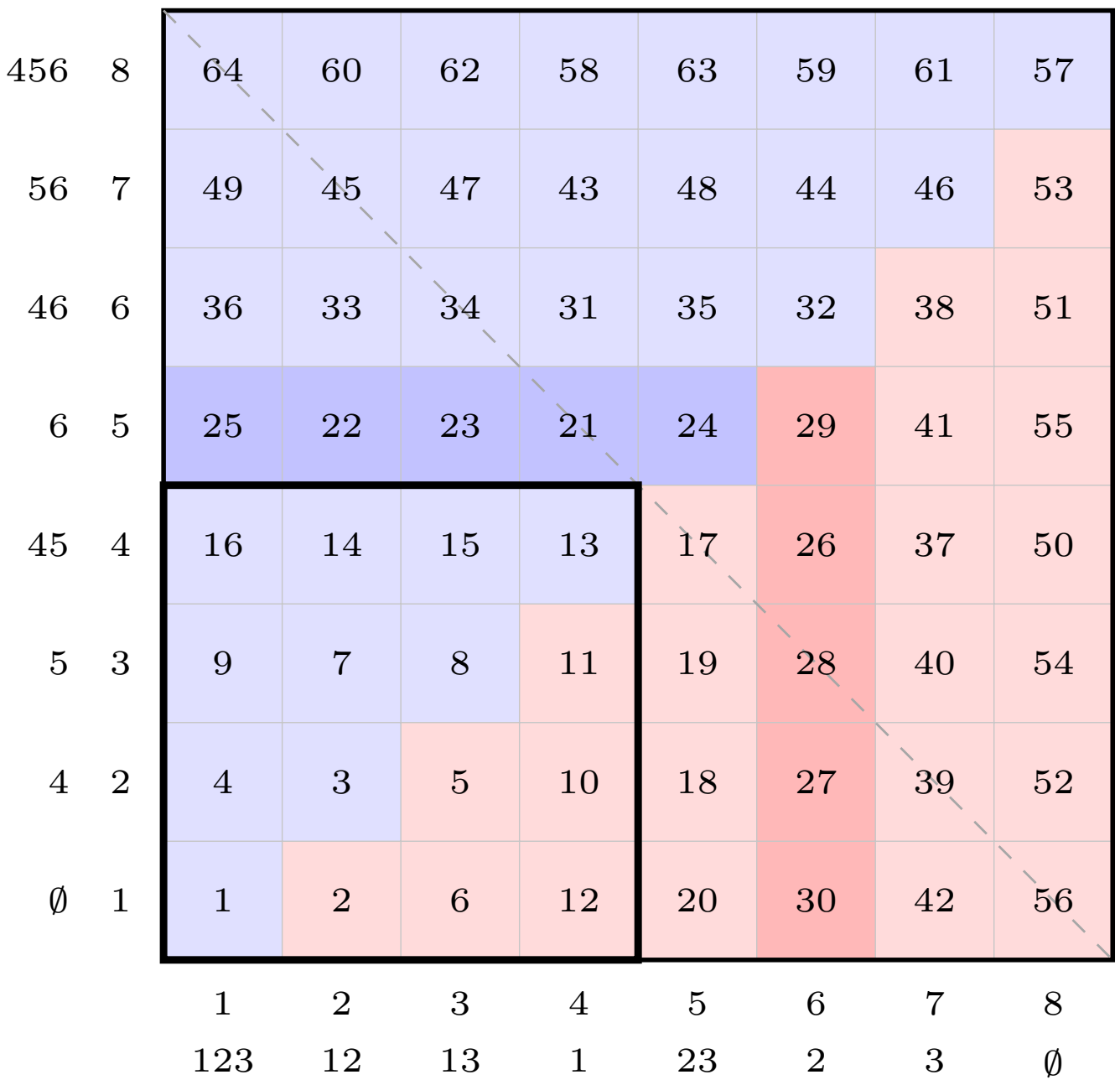
\end{example}

\subsection{A geometric view}\label{sec:geometry}
We now take the blocks $\D_k$ and $\U_k$ as the basic objects, and for each block we describe two things: where its members are located in the cube $2^{[n]}$, and which new sets the block contributes to the down-closure and to the up-closure.

\subsubsection*{Horizontal and vertical cubes}
Let $F_1,\dots,F_{2^h}$ be the subsets of $[h]$ in lex order, and let $S_1,\dots,S_{2^h}$ be the subsets of $[n-h+1,n]$ in squashed order, so that $z(A)=i$ if and only if $F(A)=F_i$, and $z'(A)=j$ if and only if $S(A)=S_j$. The rows and the columns of the $z$-$z'$ plane are the families
\begin{align*}
  \mathcal R_j &= \{A\subseteq[n]\,:\,z'(A)=j\}=\{A\,:\,S_j\subseteq A\subseteq[n-h]\cup S_j\}, && j=1,\dots,2^h,\\
  \mathcal K_i &= \{A\subseteq[n]\,:\,z(A)=i\}=\{A\,:\,F_i\subseteq A\subseteq F_i\cup[h+1,n]\}, && i=1,\dots,2^h.
\end{align*}
Each of them is an interval of size $M$ in the Boolean lattice, that is, a subcube of dimension $n-h=\lceil n/2\rceil$. We call the $\mathcal R_j$, which are translates of $2^{[n-h]}$, the \emph{horizontal cubes}, and the $\mathcal K_i$, which are translates of $2^{[h+1,n]}$, the \emph{vertical cubes}. So $2^{[n]}$ is partitioned in two ways into $2^h$ cubes of dimension $\lceil n/2\rceil$, and every horizontal cube meets every vertical cube in exactly $\kappa$ sets: $\mathcal R_j\cap\mathcal K_i=\{F_i\cup S_j\}$ if $n$ is even, and $\mathcal R_j\cap\mathcal K_i=\{F_i\cup S_j,\,F_i\cup\{h+1\}\cup S_j\}$ if $n$ is odd. The $z$-$z'$ plane of Figure~\ref{fig:order_6} is the picture obtained by contracting every horizontal cube to a row and every vertical cube to a column. By~\eqref{eq:z-val}, $\mathcal R_j=\{A\,:\,(j-1)M\le\val(A)<jM\}$, so the squashed order runs through the horizontal cubes $\mathcal R_1,\mathcal R_2,\dots$ one after the other, and dually the lex order runs through the vertical cubes $\mathcal K_1,\mathcal K_2,\dots$ one after the other.

The relation between the cubes and the inclusion order is governed by the following monotonicity: if $A\subseteq B$ then $z'(A)\le z'(B)$ and $z(A)\ge z(B)$. Hence, moving up in $2^{[n]}$ leads only to horizontal cubes with larger index and to vertical cubes with smaller index. In particular, for every $k$ the union $\mathcal R_1\cup\dots\cup\mathcal R_k=\Isq{kM}$ is a downset and the union $\mathcal K_1\cup\dots\cup\mathcal K_k=\Irl{kM}$ is an upset.

\begin{example}\label{ex:F9}
Let $n=6$ and $m=9$, so that $h=3$, $M=8$, and the horizontal and vertical cubes are $3$-cubes. The first three subsets of $[3]$ in lex order are $F_1=\{1,2,3\}$, $F_2=\{1,2\}$ and $F_3=\{1,3\}$, and the first three subsets of $\{4,5,6\}$ in squashed order are $S_1=\emptyset$, $S_2=\{4\}$ and $S_3=\{5\}$. Hence the initial segment $\F_9=\G_3=\D_1\cup\U_1\cup\D_2\cup\U_2\cup\D_3$ (see Figure~\ref{fig:order_6}) is
\[\F_9=\{A\,:\,z(A)\leq 3,\ z'(A)\leq 3\}=\{F_i\cup S_j\,:\,1\leq i,j\leq 3\}=\{A\cup B\,:\,A\in\A,\ B\in\B\},\]
that is, $\F_9$ is the product (Lemma~\ref{lem:product}) of the downset $\A=\{\emptyset,\{4\},\{5\}\}$ in $2^{\{4,5,6\}}$ and the upset $\B=\{\{1,2,3\},\allowbreak\{1,2\},\allowbreak\{1,3\}\}$ in $2^{[3]}$, see Figure~\ref{fig:F9}(a). By Lemma~\ref{lem:product},
\[\down{\F_9}=\{A\,:\,A\cap\{4,5,6\}\in\A\}=\{A\,:\,z'(A)\leq3\},\qquad\up{\F_9}=\{A\,:\,A\cap[3]\in\B\}=\{A\,:\,z(A)\leq3\}.\]
In the $z$-$z'$ plane, the down-closure consists of the three rows $z'\leq 3$, the up-closure consists of the three columns $z\leq 3$, and $\F_9$ is their intersection, the lower left $3\times 3$ square in Figure~\ref{fig:order_6}. In the cube $2^{[6]}$, this means that the down-closure is the union of the three horizontal $3$-cubes $\mathcal R_1$, $\mathcal R_2$, $\mathcal R_3$, and the up-closure is the union of the three vertical $3$-cubes $\mathcal K_1$, $\mathcal K_2$, $\mathcal K_3$, see Figure~\ref{fig:F9}(b). In particular, $\down{\F_9}=\Isq{24}$, $\up{\F_9}=\Irl{24}$, $\F_9=\Isq{24}\cap\Irl{24}$, and $\lvert\ud{\F_9}\rvert=24+24-9=39=\Phi(6,9)$. As $9\cdot2^6=24^2$ is a square, this is in accordance with Theorem~\ref{thm:structure}. For general $k$, see Proposition~\ref{prop:block_cover} and Remark~\ref{rem:products} below.
\end{example}

\begin{figure}[htb]
  \centering
  \input{pics/69_example}
  \caption{The initial segment $\F_9$ for $n=6$ (Example~\ref{ex:F9}); black vertices are members of $\F_9$. (a)~$\F_9$ is the product of the downset $\A=\{\emptyset,\{4\},\{5\}\}$ in $2^{\{4,5,6\}}$ and the upset $\B=\{\{1,2\},\{1,3\},\{1,2,3\}\}$ in $2^{[3]}$. (b)~The down-closure $\down{\F_9}$ is the union of the horizontal cubes $\mathcal R_j=\{A\,:\,A\cap\{4,5,6\}=S_j\}$, $j=1,2,3$ (blue), and the up-closure $\up{\F_9}$ is the union of the vertical cubes $\mathcal K_i=\{A\,:\,A\cap[3]=F_i\}$, $i=1,2,3$ (red). Each of these six $3$-cubes contains exactly three members of $\F_9$. \aifig}\label{fig:F9}
\end{figure}

\begin{figure}[htb]
  \centering
  \begin{tikzpicture}[scale=0.355,every node/.style={inner sep=1pt}]
  \begin{scope}
  \fill[black!42] (0,0) rectangle (4,4);
  \fill[black!17] (0,4) rectangle (4,8);
  \fill[black!28] (4,0) rectangle (8,4);
  \fill[black!17] (4,4) rectangle (8,8);
  \fill[black!7] (8,0) rectangle (12,4);
  \fill[black!7] (8,4) rectangle (12,8);
  \fill[black!7] (12,0) rectangle (16,4);
  \fill[black!7] (12,4) rectangle (16,8);
  \draw[gray!50,very thin] (0,0) grid (16,16);
  \foreach \t in {0,4,8,12,16}{\draw[thick] (\t,0)--(\t,16); \draw[thick] (0,\t)--(16,\t);}
  \node[rotate=90,anchor=east,font=\tiny] at (0.5,-0.15) {$\emptyset$};
  \node[rotate=90,anchor=east,font=\tiny] at (1.5,-0.15) {$1$};
  \node[rotate=90,anchor=east,font=\tiny] at (2.5,-0.15) {$3$};
  \node[rotate=90,anchor=east,font=\tiny] at (3.5,-0.15) {$13$};
  \node[rotate=90,anchor=east,font=\tiny] at (4.5,-0.15) {$5$};
  \node[rotate=90,anchor=east,font=\tiny] at (5.5,-0.15) {$15$};
  \node[rotate=90,anchor=east,font=\tiny] at (6.5,-0.15) {$35$};
  \node[rotate=90,anchor=east,font=\tiny] at (7.5,-0.15) {$135$};
  \node[rotate=90,anchor=east,font=\tiny] at (8.5,-0.15) {$7$};
  \node[rotate=90,anchor=east,font=\tiny] at (9.5,-0.15) {$17$};
  \node[rotate=90,anchor=east,font=\tiny] at (10.5,-0.15) {$37$};
  \node[rotate=90,anchor=east,font=\tiny] at (11.5,-0.15) {$137$};
  \node[rotate=90,anchor=east,font=\tiny] at (12.5,-0.15) {$57$};
  \node[rotate=90,anchor=east,font=\tiny] at (13.5,-0.15) {$157$};
  \node[rotate=90,anchor=east,font=\tiny] at (14.5,-0.15) {$357$};
  \node[rotate=90,anchor=east,font=\tiny] at (15.5,-0.15) {$1357$};
  \node[anchor=east,font=\tiny] at (-0.15,0.5) {$\emptyset$};
  \node[anchor=east,font=\tiny] at (-0.15,1.5) {$2$};
  \node[anchor=east,font=\tiny] at (-0.15,2.5) {$4$};
  \node[anchor=east,font=\tiny] at (-0.15,3.5) {$24$};
  \node[anchor=east,font=\tiny] at (-0.15,4.5) {$6$};
  \node[anchor=east,font=\tiny] at (-0.15,5.5) {$26$};
  \node[anchor=east,font=\tiny] at (-0.15,6.5) {$46$};
  \node[anchor=east,font=\tiny] at (-0.15,7.5) {$246$};
  \node[anchor=east,font=\tiny] at (-0.15,8.5) {$8$};
  \node[anchor=east,font=\tiny] at (-0.15,9.5) {$28$};
  \node[anchor=east,font=\tiny] at (-0.15,10.5) {$48$};
  \node[anchor=east,font=\tiny] at (-0.15,11.5) {$248$};
  \node[anchor=east,font=\tiny] at (-0.15,12.5) {$68$};
  \node[anchor=east,font=\tiny] at (-0.15,13.5) {$268$};
  \node[anchor=east,font=\tiny] at (-0.15,14.5) {$468$};
  \node[anchor=east,font=\tiny] at (-0.15,15.5) {$2468$};
  \node[font=\scriptsize] at (2,2) {$\mathcal R_{1}$};
  \node[font=\scriptsize] at (2,6) {$\mathcal R_{3}$};
  \node[font=\scriptsize] at (2,10) {$\mathcal R_{9}$};
  \node[font=\scriptsize] at (2,14) {$\mathcal R_{11}$};
  \node[font=\scriptsize] at (6,2) {$\mathcal R_{2}$};
  \node[font=\scriptsize] at (6,6) {$\mathcal R_{4}$};
  \node[font=\scriptsize] at (6,10) {$\mathcal R_{10}$};
  \node[font=\scriptsize] at (6,14) {$\mathcal R_{12}$};
  \node[font=\scriptsize] at (10,2) {$\mathcal R_{5}$};
  \node[font=\scriptsize] at (10,6) {$\mathcal R_{7}$};
  \node[font=\scriptsize] at (10,10) {$\mathcal R_{13}$};
  \node[font=\scriptsize] at (10,14) {$\mathcal R_{15}$};
  \node[font=\scriptsize] at (14,2) {$\mathcal R_{6}$};
  \node[font=\scriptsize] at (14,6) {$\mathcal R_{8}$};
  \node[font=\scriptsize] at (14,10) {$\mathcal R_{14}$};
  \node[font=\scriptsize] at (14,14) {$\mathcal R_{16}$};
  \node[font=\small] at (8,-3.0) {(a)};
  \end{scope}
  \begin{scope}[xshift=19.5cm]
  \fill[blue!20] (0,8) rectangle (1,9);
  \fill[blue!20] (1,8) rectangle (2,9);
  \fill[blue!20] (0,9) rectangle (1,10);
  \fill[blue!20] (1,9) rectangle (2,10);
  \fill[blue!20] (2,8) rectangle (3,9);
  \fill[blue!20] (3,8) rectangle (4,9);
  \fill[blue!20] (2,9) rectangle (3,10);
  \fill[blue!20] (3,9) rectangle (4,10);
  \fill[blue!20] (0,10) rectangle (1,11);
  \fill[blue!20] (1,10) rectangle (2,11);
  \fill[blue!20] (0,11) rectangle (1,12);
  \fill[blue!20] (1,11) rectangle (2,12);
  \fill[blue!20] (2,10) rectangle (3,11);
  \fill[blue!20] (3,10) rectangle (4,11);
  \fill[blue!20] (2,11) rectangle (3,12);
  \fill[blue!20] (3,11) rectangle (4,12);
  \fill[red!22] (2,1) rectangle (3,2);
  \fill[red!22] (6,1) rectangle (7,2);
  \fill[red!22] (2,5) rectangle (3,6);
  \fill[red!22] (6,5) rectangle (7,6);
  \fill[red!22] (10,1) rectangle (11,2);
  \fill[red!22] (14,1) rectangle (15,2);
  \fill[red!22] (10,5) rectangle (11,6);
  \fill[red!22] (14,5) rectangle (15,6);
  \fill[red!22] (2,9) rectangle (3,10);
  \fill[red!22] (6,9) rectangle (7,10);
  \fill[red!22] (2,13) rectangle (3,14);
  \fill[red!22] (6,13) rectangle (7,14);
  \fill[red!22] (10,9) rectangle (11,10);
  \fill[red!22] (14,9) rectangle (15,10);
  \fill[red!22] (10,13) rectangle (11,14);
  \fill[red!22] (14,13) rectangle (15,14);
  \fill[blue!45] (1,8) rectangle (2,9);
  \fill[blue!45] (1,9) rectangle (2,10);
  \fill[blue!45] (3,8) rectangle (4,9);
  \fill[blue!45] (3,9) rectangle (4,10);
  \fill[blue!45] (1,10) rectangle (2,11);
  \fill[blue!45] (1,11) rectangle (2,12);
  \fill[blue!45] (3,10) rectangle (4,11);
  \fill[blue!45] (2,11) rectangle (3,12);
  \fill[blue!45] (3,11) rectangle (4,12);
  \fill[red!45] (14,5) rectangle (15,6);
  \fill[red!45] (6,5) rectangle (7,6);
  \fill[red!45] (14,1) rectangle (15,2);
  \fill[red!45] (6,1) rectangle (7,2);
  \fill[red!45] (10,5) rectangle (11,6);
  \fill[red!45] (2,5) rectangle (3,6);
  \fill[red!45] (10,1) rectangle (11,2);
  \fill[red!45] (2,9) rectangle (3,10);
  \fill[red!45] (2,1) rectangle (3,2);
  \draw[gray!50,very thin] (0,0) grid (16,16);
  \foreach \t in {0,4,8,12,16}{\draw[thick] (\t,0)--(\t,16); \draw[thick] (0,\t)--(16,\t);}
  \node[rotate=90,anchor=east,font=\tiny] at (0.5,-0.15) {$\emptyset$};
  \node[rotate=90,anchor=east,font=\tiny] at (1.5,-0.15) {$1$};
  \node[rotate=90,anchor=east,font=\tiny] at (2.5,-0.15) {$3$};
  \node[rotate=90,anchor=east,font=\tiny] at (3.5,-0.15) {$13$};
  \node[rotate=90,anchor=east,font=\tiny] at (4.5,-0.15) {$5$};
  \node[rotate=90,anchor=east,font=\tiny] at (5.5,-0.15) {$15$};
  \node[rotate=90,anchor=east,font=\tiny] at (6.5,-0.15) {$35$};
  \node[rotate=90,anchor=east,font=\tiny] at (7.5,-0.15) {$135$};
  \node[rotate=90,anchor=east,font=\tiny] at (8.5,-0.15) {$7$};
  \node[rotate=90,anchor=east,font=\tiny] at (9.5,-0.15) {$17$};
  \node[rotate=90,anchor=east,font=\tiny] at (10.5,-0.15) {$37$};
  \node[rotate=90,anchor=east,font=\tiny] at (11.5,-0.15) {$137$};
  \node[rotate=90,anchor=east,font=\tiny] at (12.5,-0.15) {$57$};
  \node[rotate=90,anchor=east,font=\tiny] at (13.5,-0.15) {$157$};
  \node[rotate=90,anchor=east,font=\tiny] at (14.5,-0.15) {$357$};
  \node[rotate=90,anchor=east,font=\tiny] at (15.5,-0.15) {$1357$};
  \node[anchor=east,font=\tiny] at (-0.15,0.5) {$\emptyset$};
  \node[anchor=east,font=\tiny] at (-0.15,1.5) {$2$};
  \node[anchor=east,font=\tiny] at (-0.15,2.5) {$4$};
  \node[anchor=east,font=\tiny] at (-0.15,3.5) {$24$};
  \node[anchor=east,font=\tiny] at (-0.15,4.5) {$6$};
  \node[anchor=east,font=\tiny] at (-0.15,5.5) {$26$};
  \node[anchor=east,font=\tiny] at (-0.15,6.5) {$46$};
  \node[anchor=east,font=\tiny] at (-0.15,7.5) {$246$};
  \node[anchor=east,font=\tiny] at (-0.15,8.5) {$8$};
  \node[anchor=east,font=\tiny] at (-0.15,9.5) {$28$};
  \node[anchor=east,font=\tiny] at (-0.15,10.5) {$48$};
  \node[anchor=east,font=\tiny] at (-0.15,11.5) {$248$};
  \node[anchor=east,font=\tiny] at (-0.15,12.5) {$68$};
  \node[anchor=east,font=\tiny] at (-0.15,13.5) {$268$};
  \node[anchor=east,font=\tiny] at (-0.15,14.5) {$468$};
  \node[anchor=east,font=\tiny] at (-0.15,15.5) {$2468$};
  \node[font=\tiny] at (1.5,8.5) {$1$};
  \node[font=\tiny] at (1.5,9.5) {$2$};
  \node[font=\tiny] at (3.5,8.5) {$3$};
  \node[font=\tiny] at (3.5,9.5) {$4$};
  \node[font=\tiny] at (1.5,10.5) {$5$};
  \node[font=\tiny] at (1.5,11.5) {$6$};
  \node[font=\tiny] at (3.5,10.5) {$7$};
  \node[font=\tiny] at (2.5,11.5) {$8$};
  \node[font=\tiny] at (3.5,11.5) {$9$};
  \node[font=\tiny] at (14.5,5.5) {$1$};
  \node[font=\tiny] at (6.5,5.5) {$2$};
  \node[font=\tiny] at (14.5,1.5) {$3$};
  \node[font=\tiny] at (6.5,1.5) {$4$};
  \node[font=\tiny] at (10.5,5.5) {$5$};
  \node[font=\tiny] at (2.5,5.5) {$6$};
  \node[font=\tiny] at (10.5,1.5) {$7$};
  \node[font=\tiny] at (2.5,9.5) {$8$};
  \node[font=\tiny] at (2.5,1.5) {$9$};
  \node[font=\small] at (8,-3.0) {(b)};
  \end{scope}
\end{tikzpicture}
  \caption{The cube $2^{[8]}$ as the union of the sixteen horizontal $4$-cubes $\mathcal R_1,\dots,\mathcal R_{16}$ (Example~\ref{ex:cubes8}). Columns are labelled by $A\cap\{1,3,5,7\}$, rows by $A\cap\{2,4,6,8\}$. (a)~The shaded unions $\mathcal R_1\cup\dots\cup\mathcal R_{2^j}$ are the subcubes $2^{[4+j]}$ for $j=0,1,2,3$ (Corollary~\ref{cor:cube_filtration}). (b)~The blocks $\D_9$ (dark blue) and $\U_9$ (dark red), with the numbers giving the order inside each block. $\D_9$ adds the horizontal cube $\mathcal R_9$ (blue) to the down-closure, and $\U_9$ adds the vertical cube $\mathcal K_{10}=\{A\,:\,A\cap[4]=\{2,3\}\}$ (red) to the up-closure (Proposition~\ref{prop:block_cover}). \aifig}\label{fig:cubes8}
\end{figure}
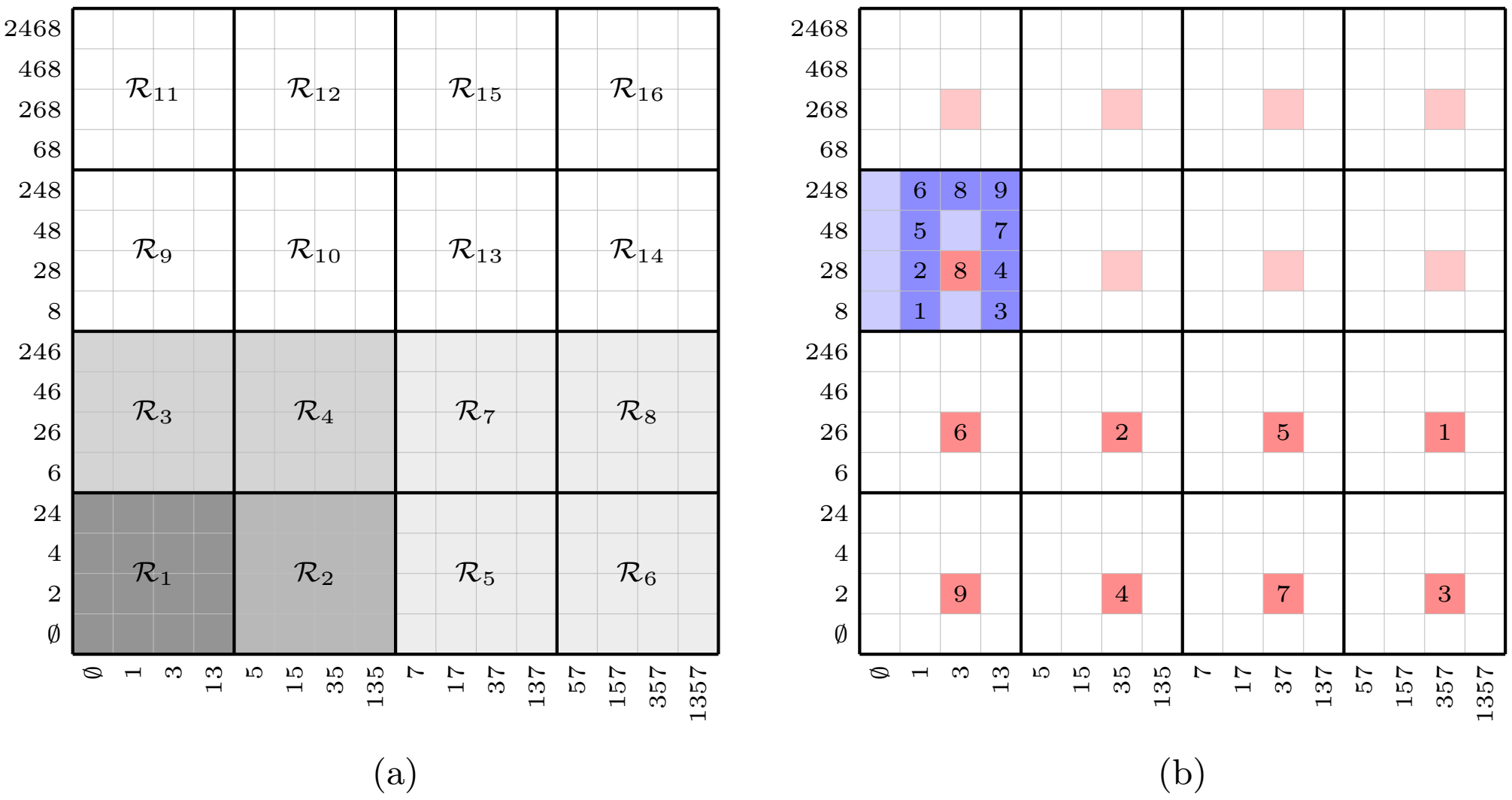

\begin{example}\label{ex:cubes8}
For $n=8$ we have $h=4$, $M=16$, and the horizontal and vertical cubes are $4$-cubes. In Figure~\ref{fig:cubes8}, the $256$ subsets of $[8]$ are arranged in a $16\times16$ array, where the column of a set $A$ is determined by $A\cap\{1,3,5,7\}$ and its row by $A\cap\{2,4,6,8\}$, both listed in squashed order. The thick lines cut the array into sixteen $4\times 4$ squares, and each square is a horizontal cube $\mathcal R_j$: on a square the second half $S(A)=A\cap\{5,6,7,8\}=S_j$ is constant, while the first half $F(A)$ ranges over $2^{[4]}$. The vertical cube $\mathcal K_i$ consists of the sixteen cells which occupy the same position in each of the squares, namely the position of $F_i$ in the first square $\mathcal R_1=2^{[4]}$.
\end{example}

\subsubsection*{Where the blocks are located}
By the definition of the blocks,
\begin{equation}\label{eq:block_position}
\D_k=\mathcal R_k\cap(\mathcal K_1\cup\dots\cup\mathcal K_k)\quad(1\le k\le 2^h),\qquad\U_k=\mathcal K_{k+1}\cap(\mathcal R_1\cup\dots\cup\mathcal R_k)\quad(1\le k\le 2^h-1).
\end{equation}
So inside the cube $\mathcal R_k$, the block $\D_k$ consists of the sets whose first half is one of $F_1,\dots,F_k$, listed in squashed order; inside the cube $\mathcal K_{k+1}$, the block $\U_k$ consists of the sets whose second half is one of $S_1,\dots,S_k$, listed in lex order. The positions of the individual sets within the cube are described by the bit reversal permutation (see Lemma~\ref{lem:cube_values}). In Figure~\ref{fig:cubes8}(b), the block $\U_9$ is the line of cells in the position of $F_{10}=\{2,3\}$ in the squares $\mathcal R_1,\dots,\mathcal R_9$, and $\D_9$ consists of the cells of $\mathcal R_9$ in the positions of $F_1,\dots,F_9$.

\subsubsection*{What the blocks cover}
The families $\G_k$ and $\HH_k$, which consist of complete blocks, are products in the sense of Lemma~\ref{lem:product}. Let $X=[h+1,n]$ and $Y=[h]$, and for $0\le k\le 2^h$ let
\[\A_k=\{A\subseteq X\,:\,z'(A)\le k\},\qquad\B_k=\{B\subseteq Y\,:\,z(B)\le k\}\]
(for odd $n$, the middle element $h+1$ lies in $X$, and $z'$ does not depend on it). By the monotonicity of $z$ and $z'$, $\A_k$ is a downset in $2^X$ and $\B_k$ is an upset in $2^Y$, with $\abs{\A_k}=\kappa k$ and $\abs{\B_k}=k$, and
\[\G_k=\{S\subseteq[n]\,:\,S\cap X\in\A_k,\ S\cap Y\in\B_k\},\qquad\HH_k=\{S\subseteq[n]\,:\,S\cap X\in\A_k,\ S\cap Y\in\B_{k+1}\}.\]
\begin{proposition}\label{prop:block_cover}
For every $k\in\{0,1,\dots,2^h\}$,
\begin{align*}
    \G_k^{\downarrow} &=\{A\,:\,z'(A)\leq k\}=\mathcal R_1\cup\dots\cup\mathcal R_k=\Isq{kM}, & \G_k^{\uparrow} &= \{A\,:\,z(A)\leq k\}=\mathcal K_1\cup\dots\cup\mathcal K_k=\Irl{kM},
\end{align*}
and for every $k\in[2^h-1]$, $\HH_k^{\downarrow}=\G_k^{\downarrow}$ and $\HH_k^{\uparrow} = \{A\,:\,z(A)\leq k+1\}=\mathcal K_1\cup\dots\cup\mathcal K_{k+1}=\Irl{(k+1)M}$. Consequently:
\begin{enumerate}[label=(\roman*)]
  \item For $2\le k\le 2^h$, adding the block $\D_k$ to $\HH_{k-1}$ adds the horizontal cube $\mathcal R_k$ to the down-closure and does not change the up-closure, and
  $\ud{\G_k}\setminus\ud{\HH_{k-1}}=\mathcal R_k\setminus\D_k$.
  \item For $1\le k\le 2^h-1$, adding the block $\U_k$ to $\G_k$ adds the vertical cube $\mathcal K_{k+1}$ to the up-closure and does not change the down-closure, and
  $\ud{\HH_k}\setminus\ud{\G_k}=\mathcal K_{k+1}\setminus\U_k$.
\end{enumerate}
In particular, every block other than $\D_1$ consists of sets that are already comparable to earlier members, $\D_k\subseteq\HH_{k-1}^{\uparrow}$ and $\U_k\subseteq\G_k^{\downarrow}$, and adding such a block (of size $\kappa k$) increases the number of comparable sets by exactly $M-\kappa k$.
\end{proposition}
\begin{proof}
For $k=0$ all these families are empty. For $k\ge1$, the families $\A_k$, $\A_{k+1}$, $\B_k$ and $\B_{k+1}$ are nonempty, and Lemma~\ref{lem:product} gives the closures of $\G_k$ and $\HH_k$,
because $T\cap X\in\A_k$ if and only if $z'(T)\le k$, and $T\cap Y\in\B_k$ if and only if $z(T)\le k$. The descriptions as unions of cubes and as initial segments follow from the definitions of $\mathcal R_j$ and $\mathcal K_i$ and from~\eqref{eq:z-val}.
For~(i), we obtain $\G_k^{\downarrow}=\HH_{k-1}^{\downarrow}\cup\mathcal R_k$ and $\G_k^{\uparrow}=\HH_{k-1}^{\uparrow}=\mathcal K_1\cup\dots\cup\mathcal K_k$, hence
$\ud{\G_k}\setminus\ud{\HH_{k-1}}=\mathcal R_k\setminus(\mathcal K_1\cup\dots\cup\mathcal K_k)=\mathcal R_k\setminus\D_k$ by~\eqref{eq:block_position}. Similarly, for~(ii),
$\ud{\HH_k}\setminus\ud{\G_k}=\mathcal K_{k+1}\setminus(\mathcal R_1\cup\dots\cup\mathcal R_k)=\mathcal K_{k+1}\setminus\U_k$. The final statement follows from $|\mathcal R_k|=|\mathcal K_{k+1}|=M$ and $|\D_k|=|\U_k|=\kappa k$.
\end{proof}
\begin{remark}[Products and the equality case]\label{rem:products}
The number $m2^n$ is a square if and only if $m=\kappa k^2$ for some integer $k$: for even $n$ this means that $m$ is a square, and for odd $n$ that $2m$ is a square.
As $\abs{\A_k}2^{\abs{Y}}=\abs{\B_k}2^{\abs{X}}=kM=\sqrt{2^n\kappa k^2}$, the initial segments $\F_m$ with $m2^n$ a square are exactly the families $\G_k$, and they are witness families of the product form described in Theorem~\ref{thm:structure},
with $\lvert\ud{\G_k}\rvert=2kM-\kappa k^2=f(n,\kappa k^2)$. The families $\HH_k$ are products as well, with $\lvert\ud{\HH_k}\rvert=(2k+1)M-\kappa k(k+1)$ by Lemma~\ref{lem:product}
(that products give many witness families for $m=\kappa k^2$ is also noted in~\cite[Section~8]{Gowty2024}).
So the order $\le_\ast$ grows a product, alternately enlarging the upset factor from $\B_k$ to $\B_{k+1}$ (the block $\U_k$) and the downset factor from $\A_k$ to $\A_{k+1}$ (the block $\D_{k+1}$).
Inside each block, the sets are added in an order for which only one of the two closures changes (Corollary~\ref{cor:in_between}).
\end{remark}

\subsubsection*{The cube filtration}
\begin{corollary}\label{cor:cube_filtration}
For $j=0,1,\dots,h$,
\[\mathcal R_1\cup\dots\cup\mathcal R_{2^j}=2^{[n-h+j]}\qquad\text{and}\qquad\mathcal K_1\cup\dots\cup\mathcal K_{2^j}=\{A\subseteq[n]\,:\,[h-j]\subseteq A\}.\]
Consequently, $\G_{2^j}^{\downarrow}=2^{[n-h+j]}$, $\G_{2^j}^{\uparrow}=\{A\,:\,[h-j]\subseteq A\}$, and $\G_{2^j}=\{A\,:\,[h-j]\subseteq A\subseteq[n-h+j]\}$ is the centred subcube $\mathcal C_{n,\kappa-1+2j}$ of Remark~\ref{remark:products_for_nice_2-powers}.
\end{corollary}
\begin{proof}
The first $2^j$ subsets of $[n-h+1,n]$ in squashed order are the subsets of $[n-h+1,n-h+j]$, and the first $2^j$ subsets of $[h]$ in lex  order are the sets containing $[h-j]$. The statements about $\G_{2^j}$ follow with Proposition~\ref{prop:block_cover} and $\G_{2^j}=\{A\,:\,\max\{z(A),z'(A)\}\le 2^j\}=\G_{2^j}^{\downarrow}\cap\G_{2^j}^{\uparrow}$.
\end{proof}
In words, as $m$ increases the down-closures of the initial segments $\F_m$ grow through the chain of subcubes
\[2^{[n-h]}\subset 2^{[n-h+1]}\subset\dots\subset 2^{[n]},\]
and between $2^{[n-h+j]}$ and $2^{[n-h+j+1]}$ the $2^j$ horizontal cubes $\mathcal R_{2^j+1},\dots,\mathcal R_{2^{j+1}}$ are added one at a time, one for every $\D$-block. Dually, the up-closures grow through the chain $\{A\,:\,[h]\subseteq A\}\subset\{A\,:\,[h-1]\subseteq A\}\subset\dots\subset2^{[n]}$, one vertical cube for every $\U$-block. For $n=8$, Figure~\ref{fig:cubes8}(a) shows the chain $2^{[4]}\subset 2^{[5]}\subset 2^{[6]}\subset 2^{[7]}\subset 2^{[8]}$.

\subsection{Self-similarity and conjugation}\label{sec:selfsim_conj}
We now establish two symmetries of the order $\le_\ast$, a self-similarity and a conjugation. They correspond to the two cases of the recursion~\eqref{eq:GHM-recursion} (Corollary~\ref{cor:phi_recursion}).

\subsubsection*{Self-similarity}
For $n\ge 2$, let $\sigma:2^{[n-2]}\to 2^{[n]}$ be the map
\[\sigma(P)=\{1\}\cup\{i+1\,:\,i\in P\}.\]
\begin{proposition}[Self-similarity]\label{prop:selfsim}
Let $n\ge 2$. Then
\[\F_{2^{n-2}}=\G_{2^{h-1}}=\{A\subseteq[n]\,:\,1\in A,\ n\notin A\},\]
and $\sigma$ is an order isomorphism from $(2^{[n-2]},\le^{n-2}_\ast)$ onto $(\F_{2^{n-2}},\le^n_\ast)$. In particular,
\[\F^{(n)}_m=\sigma\left(\F^{(n-2)}_m\right)\qquad\text{for }0\le m\le 2^{n-2},\]
where $\F^{(n)}_m$ and $\F^{(n-2)}_m$ denote the initial segments of $\le^n_\ast$ and $\le^{n-2}_\ast$, respectively.
\end{proposition}
\begin{proof}
By Corollary~\ref{cor:cube_filtration} with $j=h-1$, we have $\G_{2^{h-1}}=\{A\,:\,\{1\}\subseteq A\subseteq[n-1]\}$, and as $\abs{\G_{2^{h-1}}}=\kappa2^{2(h-1)}=2^{n-2}$, $\G_{2^{h-1}}=\F_{2^{n-2}}$.
Clearly, $\sigma$ is a bijection from $2^{[n-2]}$ onto this family. For $P,Q\subseteq[n-2]$ we have $\sigma(P)\symdif\sigma(Q)=\{i+1\,:\,i\in P\symdif Q\}$, and $i\in P$ if and only if $i+1\in\sigma(P)$.
By the definitions of the two orders, $\sigma$ preserves the squashed and the lex order:
\[P\lesscolex Q\iff\sigma(P)\lesscolex\sigma(Q),\qquad P\lesslex Q\iff\sigma(P)\lesslex\sigma(Q).\]
The same holds for the two halves. The parameters for the ground set $[n-2]$ are $h-1$ and $\kappa$, its first half is $[h-1]$ and its second half is $[n-h,n-2]$, and
\[\sigma(P)\cap[h]=\{1\}\cup\{i+1\,:\,i\in P\cap[h-1]\},\qquad \sigma(P)\cap[n-h+1,n]=\{i+1\,:\,i\in P\cap[n-h,n-2]\}.\]
The map $F\mapsto\{1\}\cup\{i+1\,:\,i\in F\}$ is a bijection from $2^{[h-1]}$ onto the family of the subsets of $[h]$ containing $1$, which are the first $2^{h-1}$ subsets of $[h]$ in lex order, and
by the argument above it preserves the lex order. Similarly, $S\mapsto\{i+1\,:\,i\in S\}$ is a bijection from $2^{[n-h,n-2]}$ onto the family of the subsets of $[n-h+1,n]$ not containing $n$,
which are the first $2^{h-1}$ subsets of $[n-h+1,n]$ in squashed order, and it preserves the squashed order. Hence
\[z(\sigma(P))=z(P)\qquad\text{and}\qquad z'(\sigma(P))=z'(P)\qquad\text{for every }P\subseteq[n-2],\]
where on the right-hand sides $z$ and $z'$ are computed with respect to the ground set $[n-2]$. Consequently, $\sigma$ maps the blocks $\D_k$ ($1\le k\le 2^{h-1}$) and $\U_k$ ($1\le k\le 2^{h-1}-1$)
of $\le^{n-2}_\ast$ onto the blocks $\D_k$ and $\U_k$ of $\le^n_\ast$ with the same index, and as it preserves the squashed and the lex order, it also preserves the order inside every block.
Since the blocks appear in the same order, $\sigma$ is an order isomorphism onto $\D_1\cup\U_1\cup\dots\cup\U_{2^{h-1}-1}\cup\D_{2^{h-1}}=\G_{2^{h-1}}$.
\end{proof}

\begin{figure}[htb]
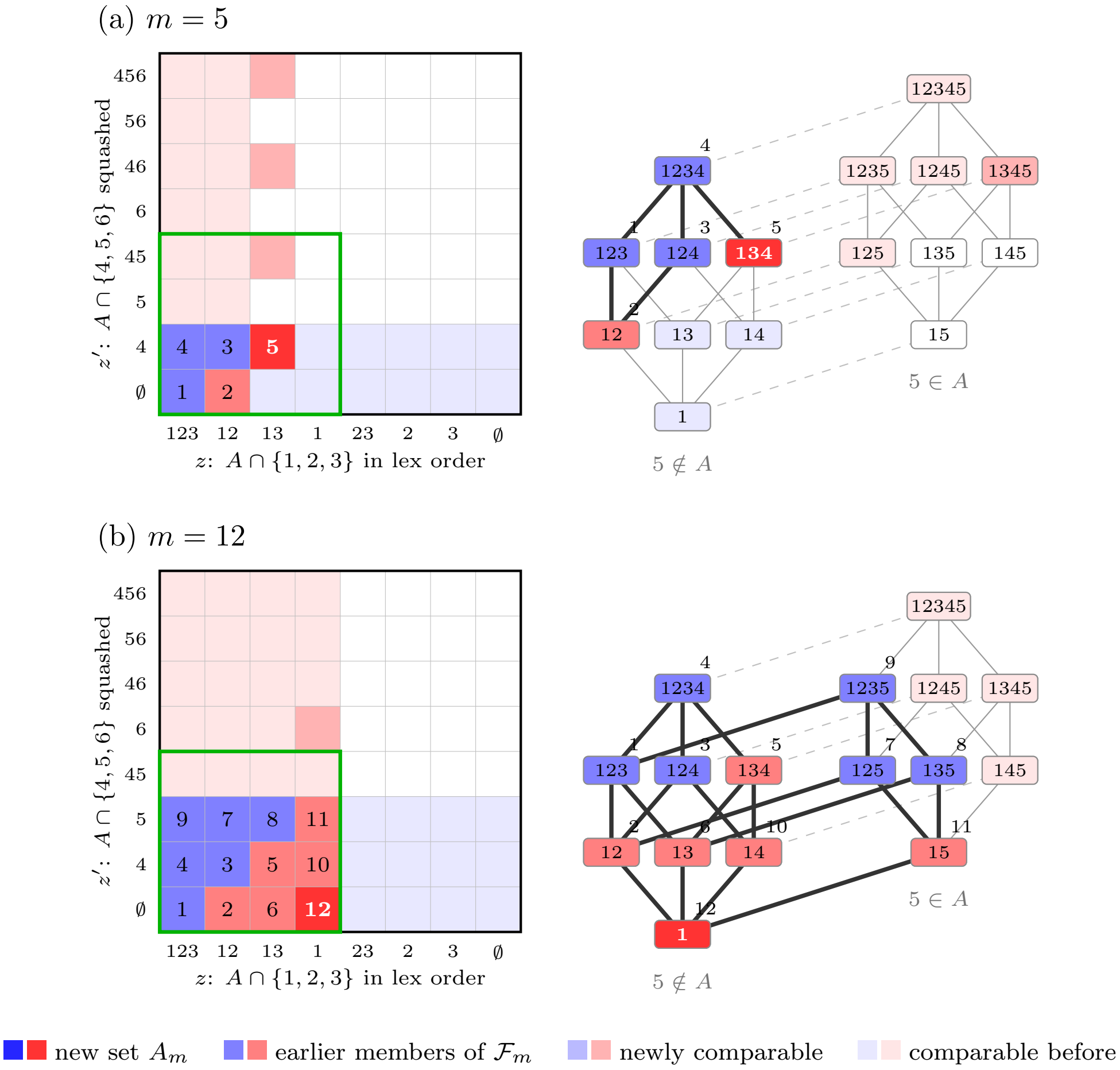

  \centering
  \begin{tabular}{@{}c@{\qquad}c@{}}
    \multicolumn{2}{l}{(a) $m=5$}\\[1ex]
    \cubefourgrid{6} & \cubefourhasse{6}\\[2ex]
    \multicolumn{2}{l}{(b) $m=12$}\\[1ex]
    \cubefourgrid{13} & \cubefourhasse{13}
  \end{tabular}\\[2ex]
  \cubelegend
  \caption{The initial segments $\F_5$ and $\F_{12}$ for $n=6$ (Example~\ref{ex:cube4}). Left: the $z$-$z'$ plane as in Figure~\ref{fig:order_6}; the green square is the $4$-cube $\{A\,:\,1\in A,\ 6\notin A\}=\F_{16}$.
  Right: the Hasse diagram of this $4$-cube, drawn as two $3$-cubes ($5\notin A$ and $5\in A$); thick edges join members of $\F_m$. Blue refers to $\D$-blocks and the down-closure, red to $\U$-blocks and the up-closure;
  the numbers are the positions in $\le_\ast$. \aifig}\label{fig:cube4}
\end{figure}

\begin{example}\label{ex:cube4}
For $n=6$, Proposition~\ref{prop:selfsim} says that the first $16$ sets of $\le^6_\ast$ form the $4$-cube $\{A\,:\,1\in A,\ 6\notin A\}$, which is the square $z,z'\le 4$ in Figure~\ref{fig:order_6},
and that they appear in the same order as the sets $\sigma^{-1}(A)$ in $\le^4_\ast$. Figure~\ref{fig:cube4} shows the initial segments $\F_5$ and $\F_{12}$ in the $z$-$z'$ plane and in the Hasse diagram of this $4$-cube.
The set $A_5=\{1,3,4\}=\sigma(\{2,3\})$ is the first member of $\U_2$, and $\lvert\down{\F_5}\rvert=16$, $\lvert\up{\F_5}\rvert=20$, so that $\lvert\ud{\F_5}\rvert=31=2\Phi(4,5)+5$.
The set $A_{12}=\{1\}=\sigma(\emptyset)$ is the last member of $\U_3$, so that $\F_{12}=\HH_3$, and $\lvert\down{\F_{12}}\rvert=24$, $\lvert\up{\F_{12}}\rvert=32$, $\lvert\ud{\F_{12}}\rvert=44=2\Phi(4,12)+12$.
\end{example}

\subsubsection*{Conjugation of complete blocks}
For the second symmetry we use the conjugation $\F\mapsto 2^{[n]}\setminus\rho\bigl(\ud{\F}\bigr)$, which also plays a central role in the recursive
construction of the chain in~\cite[Section~6]{Gowty2024}. Note that $\rho$ is an automorphism of $(2^{[n]},\subseteq)$, hence
$\rho\bigl(\ud{\F}\bigr)=\ud{\rho(\F)}$, and $2^{[n]}\setminus\rho\bigl(\ud{\F}\bigr)$ is the largest family which forms a cross-Sperner pair with $\rho(\F)$.

As $A\lesscolex B$ if and only if $\rho(B)\lesslex\rho(A)$, the map $\rho$ sends the $j$-th subset of $[n-h+1,n]$ in squashed order to the $(2^h+1-j)$-th subset of $[h]$ in lex order and vice versa,
and it fixes the middle element $h+1$ if $n$ is odd. Hence
\begin{equation}\label{eq:z_rho}
  z(\rho(A))=2^h+1-z'(A)\qquad\text{and}\qquad z'(\rho(A))=2^h+1-z(A)\qquad\text{for every }A\subseteq[n],
\end{equation}
that is, $\rho$ acts on the $z$-$z'$ plane as the reflection in the antidiagonal. In particular, $\rho(\mathcal R_j)=\mathcal K_{2^h+1-j}$ and $\rho(\mathcal K_j)=\mathcal R_{2^h+1-j}$ for $j=1,\dots,2^h$.
\begin{lemma}\label{lem:conj_blocks}\hfill
\begin{enumerate}[label=(\roman*)]
  \item $2^{[n]}\setminus\rho\bigl(\ud{\G_k}\bigr)=\G_{2^h-k}$ for $0\le k\le 2^h$, and $2^{[n]}\setminus\rho\bigl(\ud{\HH_k}\bigr)=\HH_{2^h-1-k}$ for $1\le k\le 2^h-1$.
  \item $\rho(\mathcal R_k\setminus\D_k)=\U_{2^h-k}$ and $\rho(\mathcal K_{k+1}\setminus\U_k)=\D_{2^h-k}$ for $1\le k\le 2^h-1$.
\end{enumerate}
\end{lemma}
\begin{proof}
\begin{enumerate}[label=(\roman*)]
  \item By Proposition~\ref{prop:block_cover}, $\ud{\G_k}=\{A\,:\,z(A)\le k\text{ or }z'(A)\le k\}$ (for $k=0$ both sides are empty). Using~\eqref{eq:z_rho}, we obtain that $A\notin\rho\bigl(\ud{\G_k}\bigr)$, that is, $\rho(A)\notin\ud{\G_k}$,
  if and only if $2^h+1-z'(A)>k$ and $2^h+1-z(A)>k$, which is equivalent to $\max\{z(A),z'(A)\}\le 2^h-k$, that is, $A\in\G_{2^h-k}$. Similarly, $\ud{\HH_k}=\{A\,:\,z(A)\le k+1\text{ or }z'(A)\le k\}$,
  and $\rho(A)\notin\ud{\HH_k}$ if and only if $z(A)-1\le 2^h-1-k$ and $z'(A)\le 2^h-1-k$, that is, $A\in\HH_{2^h-1-k}$.
  \item By~\eqref{eq:z_rho}, $\rho$ maps $\mathcal R_k\setminus\D_k=\{A\,:\,z'(A)=k,\,z(A)>k\}$ onto $\{A\,:\,z(A)=2^h+1-k,\,z'(A)\le 2^h-k\}=\U_{2^h-k}$, and
  $\mathcal K_{k+1}\setminus\U_k=\{A\,:\,z(A)=k+1,\,z'(A)>k\}$ onto $\{A\,:\,z'(A)=2^h-k,\,z(A)\le 2^h-k\}=\D_{2^h-k}$.\qedhere
\end{enumerate}
\end{proof}
By Proposition~\ref{prop:block_cover}, Lemma~\ref{lem:conj_blocks}(ii) says that $\rho$ maps the sets which become comparable when $\D_k$ is added onto the block $\U_{2^h-k}$,
and the block $\D_k$ onto the sets which become comparable when $\U_{2^h-k}$ is added; see Example~\ref{ex:conj8} and Figure~\ref{fig:conj} below.
\begin{figure}[htb]
  \centering
  \begin{minipage}[c]{0.45\textwidth}
    \centering\begin{tikzpicture}[scale=0.355,every node/.style={inner sep=1pt}]
  \fill[blue!20] (12,0) rectangle +(1,1);
  \fill[blue!20] (13,0) rectangle +(1,1);
  \fill[blue!20] (12,1) rectangle +(1,1);
  \fill[blue!50] (13,1) rectangle +(1,1);
  \fill[blue!20] (14,0) rectangle +(1,1);
  \fill[blue!50] (15,0) rectangle +(1,1);
  \fill[blue!20] (14,1) rectangle +(1,1);
  \fill[blue!50] (15,1) rectangle +(1,1);
  \fill[blue!20] (12,2) rectangle +(1,1);
  \fill[blue!20] (13,2) rectangle +(1,1);
  \fill[blue!20] (12,3) rectangle +(1,1);
  \fill[blue!50] (13,3) rectangle +(1,1);
  \fill[blue!20] (14,2) rectangle +(1,1);
  \fill[blue!50] (15,2) rectangle +(1,1);
  \fill[blue!20] (14,3) rectangle +(1,1);
  \fill[blue!50] (15,3) rectangle +(1,1);
  \fill[red!50] (4,7) rectangle +(1,1);
  \fill[red!50] (12,7) rectangle +(1,1);
  \fill[red!50] (4,11) rectangle +(1,1);
  \fill[red!22] (4,15) rectangle +(1,1);
  \fill[red!22] (12,11) rectangle +(1,1);
  \fill[red!50] (8,3) rectangle +(1,1);
  \fill[red!50] (0,3) rectangle +(1,1);
  \fill[red!50] (0,7) rectangle +(1,1);
  \fill[red!50] (8,7) rectangle +(1,1);
  \fill[red!50] (0,11) rectangle +(1,1);
  \fill[red!22] (0,15) rectangle +(1,1);
  \fill[red!22] (8,11) rectangle +(1,1);
  \fill[red!22] (8,15) rectangle +(1,1);
  \fill[red!22] (12,15) rectangle +(1,1);
  \fill[red!50] (4,3) rectangle +(1,1);
  \fill[red!50] (12,4) -- (13,4) -- (13,3) -- cycle;
  \draw[gray!50,very thin] (0,0) grid (16,16);
  \foreach \t in {0,4,8,12,16}{\draw[thick] (\t,0)--(\t,16); \draw[thick] (0,\t)--(16,\t);}
  \node[rotate=90,anchor=east,font=\tiny] at (0.5,-0.15) {$\emptyset$};
  \node[rotate=90,anchor=east,font=\tiny] at (1.5,-0.15) {$1$};
  \node[rotate=90,anchor=east,font=\tiny] at (2.5,-0.15) {$3$};
  \node[rotate=90,anchor=east,font=\tiny] at (3.5,-0.15) {$13$};
  \node[rotate=90,anchor=east,font=\tiny] at (4.5,-0.15) {$5$};
  \node[rotate=90,anchor=east,font=\tiny] at (5.5,-0.15) {$15$};
  \node[rotate=90,anchor=east,font=\tiny] at (6.5,-0.15) {$35$};
  \node[rotate=90,anchor=east,font=\tiny] at (7.5,-0.15) {$135$};
  \node[rotate=90,anchor=east,font=\tiny] at (8.5,-0.15) {$7$};
  \node[rotate=90,anchor=east,font=\tiny] at (9.5,-0.15) {$17$};
  \node[rotate=90,anchor=east,font=\tiny] at (10.5,-0.15) {$37$};
  \node[rotate=90,anchor=east,font=\tiny] at (11.5,-0.15) {$137$};
  \node[rotate=90,anchor=east,font=\tiny] at (12.5,-0.15) {$57$};
  \node[rotate=90,anchor=east,font=\tiny] at (13.5,-0.15) {$157$};
  \node[rotate=90,anchor=east,font=\tiny] at (14.5,-0.15) {$357$};
  \node[rotate=90,anchor=east,font=\tiny] at (15.5,-0.15) {$1357$};
  \node[anchor=east,font=\tiny] at (-0.15,0.5) {$\emptyset$};
  \node[anchor=east,font=\tiny] at (-0.15,1.5) {$2$};
  \node[anchor=east,font=\tiny] at (-0.15,2.5) {$4$};
  \node[anchor=east,font=\tiny] at (-0.15,3.5) {$24$};
  \node[anchor=east,font=\tiny] at (-0.15,4.5) {$6$};
  \node[anchor=east,font=\tiny] at (-0.15,5.5) {$26$};
  \node[anchor=east,font=\tiny] at (-0.15,6.5) {$46$};
  \node[anchor=east,font=\tiny] at (-0.15,7.5) {$246$};
  \node[anchor=east,font=\tiny] at (-0.15,8.5) {$8$};
  \node[anchor=east,font=\tiny] at (-0.15,9.5) {$28$};
  \node[anchor=east,font=\tiny] at (-0.15,10.5) {$48$};
  \node[anchor=east,font=\tiny] at (-0.15,11.5) {$248$};
  \node[anchor=east,font=\tiny] at (-0.15,12.5) {$68$};
  \node[anchor=east,font=\tiny] at (-0.15,13.5) {$268$};
  \node[anchor=east,font=\tiny] at (-0.15,14.5) {$468$};
  \node[anchor=east,font=\tiny] at (-0.15,15.5) {$2468$};
  \node[font=\tiny,text=blue!60!black] at (12.5,0.5) {1};
  \node[font=\tiny,text=blue!60!black] at (13.5,0.5) {2};
  \node[font=\tiny,text=blue!60!black] at (12.5,1.5) {3};
  \node[font=\tiny,text=white] at (13.5,1.5) {\textbf{4}};
  \node[font=\tiny,text=blue!60!black] at (14.5,0.5) {5};
  \node[font=\tiny,text=white] at (15.5,0.5) {\textbf{6}};
  \node[font=\tiny,text=blue!60!black] at (14.5,1.5) {7};
  \node[font=\tiny,text=white] at (15.5,1.5) {\textbf{8}};
  \node[font=\tiny,text=blue!60!black] at (12.5,2.5) {9};
  \node[font=\tiny,text=blue!60!black] at (13.5,2.5) {10};
  \node[font=\tiny,text=white] at (13.5,3.5) {\textbf{12}};
  \node[font=\tiny,text=blue!60!black] at (14.5,2.5) {13};
  \node[font=\tiny,text=white] at (15.5,2.5) {\textbf{14}};
  \node[font=\tiny,text=blue!60!black] at (14.5,3.5) {15};
  \node[font=\tiny,text=white] at (15.5,3.5) {\textbf{16}};
  \node[font=\tiny,text=white] at (4.5,7.5) {\textbf{13}};
  \node[font=\tiny,text=white] at (12.5,7.5) {\textbf{15}};
  \node[font=\tiny,text=white] at (4.5,11.5) {\textbf{10}};
  \node[font=\tiny,text=red!60!black] at (4.5,15.5) {14};
  \node[font=\tiny,text=red!60!black] at (12.5,11.5) {12};
  \node[font=\tiny,text=white] at (8.5,3.5) {\textbf{3}};
  \node[font=\tiny,text=white] at (0.5,3.5) {\textbf{1}};
  \node[font=\tiny,text=white] at (0.5,7.5) {\textbf{5}};
  \node[font=\tiny,text=white] at (8.5,7.5) {\textbf{7}};
  \node[font=\tiny,text=white] at (0.5,11.5) {\textbf{2}};
  \node[font=\tiny,text=red!60!black] at (0.5,15.5) {6};
  \node[font=\tiny,text=red!60!black] at (8.5,11.5) {4};
  \node[font=\tiny,text=red!60!black] at (8.5,15.5) {8};
  \node[font=\tiny,text=red!60!black] at (12.5,15.5) {16};
  \node[font=\tiny,text=white] at (4.5,3.5) {\textbf{9}};
  \node[font=\tiny] at (12.5,3.5) {\textbf{11}};
  \draw[very thick] (12,2) rectangle (14,4);
  \draw[very thick] (4,3) rectangle +(1,1);
  \draw[very thick] (4,11) rectangle +(1,1);
  \draw[very thick] (12,11) rectangle +(1,1);
\end{tikzpicture}
  \end{minipage}\hfill
  \begin{minipage}[c]{0.52\textwidth}
    \centering\footnotesize
    \begin{tabular}{@{}lll@{\hspace{4pt}}c@{}}
    \toprule
    $A\in\D_6$ & $B\in\mathcal R_6\setminus\D_6$ & $\rho(B)\in\U_{10}$ & \\
    \midrule
    $\{1,2,5,7\}$ & $\{5,7\}$ & $\{2,4\}$ & \tikz[remember picture,baseline=0pt]\coordinate (conjtop) at (0,1.6ex);\\
     & $\{1,5,7\}$ & $\{2,4,8\}$ & \\
     & $\{2,5,7\}$ & $\{2,4,7\}$ & \\
    \addlinespace[5pt]
    $\{1,3,5,7\}$ & $\{3,5,7\}$ & $\{2,4,6\}$ & \\
    \addlinespace[5pt]
    $\{1,2,3,5,7\}$ & $\{2,3,5,7\}$ & $\{2,4,6,7\}$ & \\
    \addlinespace[5pt]
    $\{1,2,4,5,7\}$ & $\{4,5,7\}$ & $\{2,4,5\}$ & \\
     & $\{1,4,5,7\}$ & $\{2,4,5,8\}$ & \\
     & $\{2,4,5,7\}$ & $\{2,4,5,7\}$ & \\
    \addlinespace[5pt]
    $\{1,3,4,5,7\}$ & $\{3,4,5,7\}$ & $\{2,4,5,6\}$ & \\
    \addlinespace[5pt]
    $\{1,2,3,4,5,7\}$ & $\{2,3,4,5,7\}$ & $\{2,4,5,6,7\}$ & \tikz[remember picture,baseline=0pt]\coordinate (conjbot) at (0,-0.2ex);\\
    \bottomrule
    \end{tabular}%
    \begin{tikzpicture}[remember picture,overlay]
      \draw[-{Stealth[length=4pt]},thin] (conjbot) -- (conjtop) node[midway,rotate=90,below,font=\scriptsize] {$\U_{10}$ in lex order};
    \end{tikzpicture}
  \end{minipage}
  \caption{Conjugation for $n=8$ and $k=6$ (Example~\ref{ex:conj8}). Left: the horizontal cube $\mathcal R_6$ (blue) and the vertical cube $\mathcal K_{11}=\rho(\mathcal R_6)$ (red)
  in the arrangement of Figure~\ref{fig:cubes8}, with the blocks $\D_6$ and $\U_{10}$ in dark colours. Right: the members of $\D_6$ in squashed order, the sets which become comparable
  when they are added, and the images of these sets under $\rho$. \aifig}\label{fig:conj}
\end{figure}

\subsubsection*{What happens inside a block}
To extend Lemma~\ref{lem:conj_blocks} to initial segments ending inside a block, we need to know in which order the sets of $\mathcal R_k\setminus\D_k$ become comparable when the sets of $\D_k$ are added
one at a time, and similarly for the blocks $\U_k$. This follows from a general property of the squashed and the lex order.
\begin{lemma}\label{lem:sq_lex_closure}
Let $0\le x,y\le 2^n$ be such that the family $\mathcal I=\Isq{x}\cap\Irl{y}$ is nonempty, and let $X$ and $Y$ be the last members of $\mathcal I$ in squashed order and in lex order, respectively. Then
\[\down{\mathcal I}=\{C\subseteq[n]\,:\,C\leqcolex X\}\qquad\text{and}\qquad\up{\mathcal I}=\{C\subseteq[n]\,:\,C\leqlex Y\}.\]
\end{lemma}
\begin{proof}
If $C\subseteq A\in\mathcal I$ then $C\leqcolex A\leqcolex X$, and if $C\supseteq A\in\mathcal I$ then $C\leqlex A\leqlex Y$. This proves the inclusions ``$\subseteq$''.

For the converse of the first statement, let $C\leqcolex X$. We have to find a set $D\in\mathcal I$ with $C\subseteq D$. If $C=X$, we take $D=X$, so assume $C\neq X$. As $[n]$ is the first set in lex order,
$[n]\in\Irl{y}$, and we can choose $s\in\{0,1,\dots,n\}$ minimal with $D\coloneqq C\cup[s]\in\Irl{y}$. Clearly $C\subseteq D$, and as $X\in\Isq{x}$ it is sufficient to show $D\leqcolex X$.
Let $i=\max(C\symdif X)$, so that $i\in X\setminus C$ and $C\cap[i+1,n]=X\cap[i+1,n]$.
\begin{itemize}
  \item If $[i-1]\subseteq X$, then $C\cup[i]=X\in\Irl{y}$, hence $s\le i$. For $s=i$ we have $D=X$, and for $s<i$ we have $\max(D\symdif X)=i\in X$, hence $D\lesscolex X$.
  \item If $[i-1]\not\subseteq X$, let $j=\min([i-1]\setminus X)$. Then both $C\cup[i-1]$ and $X$ contain $[j-1]$, and $j\in(C\cup[i-1])\setminus X$, hence $C\cup[i-1]\lesslex X$. As $X\in\Irl{y}$,
  it follows that $C\cup[i-1]\in\Irl{y}$, hence $s\le i-1$, and $\max(D\symdif X)=i\in X$, that is, $D\lesscolex X$.
\end{itemize}
For the converse of the second statement, we use the map $\tau:2^{[n]}\to 2^{[n]}$, $\tau(A)=[n]\setminus\rho(A)$. It is an involution which reverses inclusion. For $A\neq B$ and $i=\max(A\symdif B)$, we have
$\tau(A)\symdif\tau(B)=\rho(A\symdif B)$, hence $\min(\tau(A)\symdif\tau(B))=n+1-i$, and $n+1-i\in\tau(A)$ if and only if $i\notin A$, that is, $i\in B$. Therefore
$A\lesscolex B\iff\tau(A)\lesslex\tau(B)$, and as $\tau$ is an involution, also $A\lesslex B\iff\tau(A)\lesscolex\tau(B)$. Consequently, $\tau(\mathcal I)=\Isq{y}\cap\Irl{x}$, the last member of $\tau(\mathcal I)$
in squashed order is $\tau(Y)$, and by the first part
\[\up{\mathcal I}=\tau\left(\down{\tau(\mathcal I)}\right)=\tau\left(\left\{C\,:\,C\leqcolex\tau(Y)\right\}\right)=\{C\,:\,C\leqlex Y\}.\qedhere\]
\end{proof}
Note that the down-closure of $\mathcal I$ is determined by its last member $X$ in squashed order, not by $x$. For example, for $n=4$ the family $\mathcal I=\Isq{13}\cap\Irl{6}$ consists of the sets
$12$, $13$, $123$ and $124$. Its down-closure is $\Isq{12}=\{C\,:\,C\leqcolex 124\}$ and not $\Isq{13}$, because the thirteenth set $34$ in squashed order is not contained in any member of $\mathcal I$,
and its up-closure is $\Irl{6}=\{C\,:\,C\leqlex 13\}$.

\begin{lemma}[Adding a block one set at a time]\label{lem:in_between}\hfill
\begin{enumerate}[label=(\roman*)]
  \item Let $1\le k\le 2^h$, let $X_1\lesscolex X_2\lesscolex\dots\lesscolex X_{\kappa k}$ be the members of $\D_k$, and let $1\le t\le\kappa k$. Then
  \[\down{\{X_1,\dots,X_t\}}\cap\mathcal R_k=\left\{C\in\mathcal R_k\,:\,C\leqcolex X_t\right\}.\]
  \item Let $1\le k\le 2^h-1$, let $Y_1\lesslex Y_2\lesslex\dots\lesslex Y_{\kappa k}$ be the members of $\U_k$, and let $1\le t\le\kappa k$. Then
  \[\up{\{Y_1,\dots,Y_t\}}\cap\mathcal K_{k+1}=\left\{C\in\mathcal K_{k+1}\,:\,C\leqlex Y_t\right\}.\]
\end{enumerate}
\end{lemma}
\begin{proof}
\begin{enumerate}[label=(\roman*)]
  \item The inclusion ``$\subseteq$'' is clear, as $C\subseteq X_i$ implies $C\leqcolex X_i\leqcolex X_t$. For the converse, let $C\in\mathcal R_k$ with $C\leqcolex X_t$. By~\eqref{eq:z-val}, $\Irl{kM}=\{A\,:\,z(A)\le k\}$,
  hence $\{X_1,\dots,X_t\}=\mathcal R_k\cap\mathcal I$ for $\mathcal I=\Isq{x}\cap\Irl{kM}$ with $x=1+\val(X_t)$, and $X_t$ is the last member of $\mathcal I$ in squashed order. By Lemma~\ref{lem:sq_lex_closure}, there is a set $D\in\mathcal I$
  with $C\subseteq D$. From $C\subseteq D$ and $\val(D)\le\val(X_t)$ it follows that $k=z'(C)\le z'(D)\le z'(X_t)=k$, hence $D\in\mathcal R_k\cap\mathcal I=\{X_1,\dots,X_t\}$.
  \item The argument is dual. The inclusion ``$\subseteq$'' is clear. Let $C\in\mathcal K_{k+1}$ with $C\leqlex Y_t$, and let $\mathcal I=\Isq{kM}\cap\Irl{y}$ with $y=2^n-\val(\rho(Y_t))$. Then
  $\{Y_1,\dots,Y_t\}=\mathcal K_{k+1}\cap\mathcal I$, and $Y_t$ is the last member of $\mathcal I$ in lex order. By Lemma~\ref{lem:sq_lex_closure}, there is a set $D\in\mathcal I$ with $D\subseteq C$, and
  $k+1=z(C)\le z(D)\le z(Y_t)=k+1$ implies $D\in\mathcal K_{k+1}\cap\mathcal I=\{Y_1,\dots,Y_t\}$.\qedhere
\end{enumerate}
\end{proof}
In words: if the sets of $\D_k$ are added one at a time in squashed order, then the sets of $\mathcal R_k\setminus\D_k$ become comparable in squashed order, namely, adding $X_t$ makes exactly those sets
$C\in\mathcal R_k\setminus\D_k$ comparable which lie between $X_{t-1}$ and $X_t$ in squashed order. Dually, if the sets of $\U_k$ are added in lex order, then the sets
of $\mathcal K_{k+1}\setminus\U_k$ become comparable in lex order.
\begin{example}\label{ex:conj8}
Let $n=8$ and $k=6$, so that $h=4$, $M=16$ and $2^h-k=10$, and consider Figure~\ref{fig:conj}, which uses the arrangement of Figure~\ref{fig:cubes8}. The sixth subset of $\{5,6,7,8\}$ in squashed order is
$S_6=\{5,7\}$, so the horizontal cube $\mathcal R_6=\{A\,:\,A\cap\{5,6,7,8\}=\{5,7\}\}$ is the bottom right square, and the numbers in its cells give the positions in squashed order inside $\mathcal R_6$.
The first six subsets of $[4]$ in lex order are $[4]$, $\{1,2,3\}$, $\{1,2,4\}$, $\{1,2\}$, $\{1,3,4\}$ and $\{1,3\}$, and adding $\{5,7\}$ to them gives the six members of the block $\D_6$ (dark blue).
The remaining ten sets of $\mathcal R_6$ (light blue) form the family $\mathcal R_6\setminus\D_6$ of the sets which become comparable when $\D_6$ is added.

As $\rho(\{5,7\})=\{2,4\}$ is the eleventh subset of $[4]$ in lex order, $\rho(\mathcal R_6)$ is the vertical cube $\mathcal K_{11}=\{A\,:\,A\cap[4]=\{2,4\}\}$. The cell with number $p$ in $\mathcal K_{11}$
is the image under $\rho$ of the cell with number $p$ in $\mathcal R_6$, and as $\rho$ turns the squashed order into the reverse lex order, the lex order runs through $\mathcal K_{11}$ in the order
$16,15,\dots,1$. By Lemma~\ref{lem:conj_blocks}(ii), $\rho$ maps $\mathcal R_6\setminus\D_6$ onto the block $\U_{10}$ (dark red), and $\D_6$ onto the family $\mathcal K_{11}\setminus\U_{10}$ of the sets
which become comparable when $\U_{10}$ is added (light red). The set $\{2,4,5,7\}=\rho(\{2,4,5,7\})$ lies in $\mathcal R_6\setminus\D_6$ and in $\U_{10}$ (split cell).

The table on the right of Figure~\ref{fig:conj} lists the members $A$ of $\D_6$ in squashed order and, for each of them, the sets $B\in\mathcal R_6\setminus\D_6$ which become comparable when $A$ is added.
By Lemma~\ref{lem:in_between}(i), these are the sets of $\mathcal R_6\setminus\D_6$ between the predecessor of $A$ in $\D_6$ and $A$ itself in squashed order. For instance, adding $\{1,2,4,5,7\}$
(number $12$) makes the sets $\{4,5,7\}$, $\{1,4,5,7\}$ and $\{2,4,5,7\}$ (numbers $9$, $10$ and $11$) comparable; these four sets and their images under $\rho$ are framed.
The members of $\D_6$ have the numbers $4$, $6$, $8$, $12$, $14$ and $16$. They are spread evenly through $\mathcal R_6$, so that adding them one at a time makes $3$, $1$, $1$, $3$, $1$ and $1$ new sets comparable;
by Lemma~\ref{lem:cube_values} below, their positions are given by the bit reversal permutation.
The third column of the table consists of the images under $\rho$ of the sets in the second column, that is, of the members of $\U_{10}$. Read from the bottom to the top, it lists $\U_{10}$
in lex order, that is, in the order $\le_\ast$.
\end{example}
Together with Proposition~\ref{prop:block_cover}, Lemma~\ref{lem:in_between} gives the closures of all initial segments.
\begin{corollary}\label{cor:in_between}
Let $1\le m\le 2^n$.
\begin{enumerate}[label=(\roman*)]
  \item If $\HH_{k-1}\subset\F_m\subseteq\G_k$ for some $k\in[2^h]$, that is, $\F_m=\HH_{k-1}\cup\{X_1,\dots,X_t\}$ with $1\le t\le\kappa k$ and $X_1,\dots,X_t$ as in Lemma~\ref{lem:in_between}(i), then
  \[\down{\F_m}=\left\{C\,:\,C\leqcolex X_t\right\},\qquad \up{\F_m}=\up{\G_k}=\mathcal K_1\cup\dots\cup\mathcal K_k,\qquad\ud{\F_m}=\ud{\G_k}\setminus\left\{C\in\mathcal R_k\setminus\D_k\,:\,X_t\lesscolex C\right\}.\]
  \item If $\G_k\subset\F_m\subseteq\HH_k$ for some $k\in[2^h-1]$, that is, $\F_m=\G_k\cup\{Y_1,\dots,Y_t\}$ with $1\le t\le\kappa k$ and $Y_1,\dots,Y_t$ as in Lemma~\ref{lem:in_between}(ii), then
  \[\down{\F_m}=\down{\G_k}=\mathcal R_1\cup\dots\cup\mathcal R_k,\qquad \up{\F_m}=\left\{C\,:\,C\leqlex Y_t\right\},\qquad\ud{\F_m}=\ud{\HH_k}\setminus\left\{C\in\mathcal K_{k+1}\setminus\U_k\,:\,Y_t\lesslex C\right\}.\]
\end{enumerate}
In particular, every initial segment $\F_m$ is convex, that is, $\F_m=\down{\F_m}\cap\up{\F_m}$.
\end{corollary}
\begin{proof}
\begin{enumerate}[label=(\roman*)]
  \item As the squashed order runs through the horizontal cubes one after the other, $\{C\,:\,C\leqcolex X_t\}=\mathcal R_1\cup\dots\cup\mathcal R_{k-1}\cup\{C\in\mathcal R_k\,:\,C\leqcolex X_t\}$.
  The subsets of the members of $\D_k$ lie in $\mathcal R_1\cup\dots\cup\mathcal R_k$, and for $k\ge 2$, $\down{\HH_{k-1}}=\mathcal R_1\cup\dots\cup\mathcal R_{k-1}$ by Proposition~\ref{prop:block_cover}. Together with
  Lemma~\ref{lem:in_between}(i) this gives the expression for $\down{\F_m}$. For the up-closure, $\up{\F_m}\subseteq\up{\G_k}=\mathcal K_1\cup\dots\cup\mathcal K_k$. Conversely, for $k\ge 2$, $\up{\G_k}=\up{\HH_{k-1}}\subseteq\up{\F_m}$
  by Proposition~\ref{prop:block_cover}, and for $k=1$, $X_1=[h]$ and $\up{\{[h]\}}=\mathcal K_1$. As $\ud{\G_k}=\mathcal R_1\cup\dots\cup\mathcal R_k\cup\mathcal K_1\cup\dots\cup\mathcal K_k$ and
  $\mathcal R_k\cap(\mathcal K_1\cup\dots\cup\mathcal K_k)=\D_k$ (see~\eqref{eq:block_position}), the expression for $\ud{\F_m}$ follows. Finally,
  \begin{multline*}
  \down{\F_m}\cap\up{\F_m}=\{C\,:\,C\leqcolex X_t,\ z(C)\le k\}\\=\{C\,:\,z'(C)\le k-1,\ z(C)\le k\}\cup\{C\in\D_k\,:\,C\leqcolex X_t\}=\HH_{k-1}\cup\{X_1,\dots,X_t\}=\F_m.
  \end{multline*}
  \item Dually, $\{C\,:\,C\leqlex Y_t\}=\mathcal K_1\cup\dots\cup\mathcal K_k\cup\{C\in\mathcal K_{k+1}\,:\,C\leqlex Y_t\}$, the supersets of the members of $\U_k$ lie in $\mathcal K_1\cup\dots\cup\mathcal K_{k+1}$,
  and $\up{\G_k}=\mathcal K_1\cup\dots\cup\mathcal K_k$, so the expression for $\up{\F_m}$ follows from Lemma~\ref{lem:in_between}(ii). By Proposition~\ref{prop:block_cover}, $\down{\G_k}\subseteq\down{\F_m}\subseteq\down{\HH_k}=\down{\G_k}$.
  The expression for $\ud{\F_m}$ follows from $\ud{\HH_k}=\mathcal R_1\cup\dots\cup\mathcal R_k\cup\mathcal K_1\cup\dots\cup\mathcal K_{k+1}$ and $\mathcal K_{k+1}\cap(\mathcal R_1\cup\dots\cup\mathcal R_k)=\U_k$, and
  \[\down{\F_m}\cap\up{\F_m}=\{C\,:\,z'(C)\le k,\ C\leqlex Y_t\}=\G_k\cup\{C\in\U_k\,:\,C\leqlex Y_t\}=\F_m.\]
\end{enumerate}
Every nonempty initial segment is of one of these two forms (note that $\G_k=\HH_{k-1}\cup\D_k$ and $\HH_k=\G_k\cup\U_k$), and $\F_0=\emptyset$ is trivially convex.
\end{proof}
So at each stage exactly one of the two closures grows, and it does so by filling a single cube of dimension $\lceil n/2\rceil$ in a compressed way: if $\F_m$ ends inside $\D_k$, then the up-closure is
$\mathcal K_1\cup\dots\cup\mathcal K_k$ and the down-closure is $\mathcal R_1\cup\dots\cup\mathcal R_{k-1}$ together with an initial segment of the squashed order on $\mathcal R_k$, and if $\F_m$ ends inside $\U_k$,
then the down-closure is $\mathcal R_1\cup\dots\cup\mathcal R_k$ and the up-closure is $\mathcal K_1\cup\dots\cup\mathcal K_k$ together with an initial segment of the lex order on $\mathcal K_{k+1}$.

\begin{figure}[p]
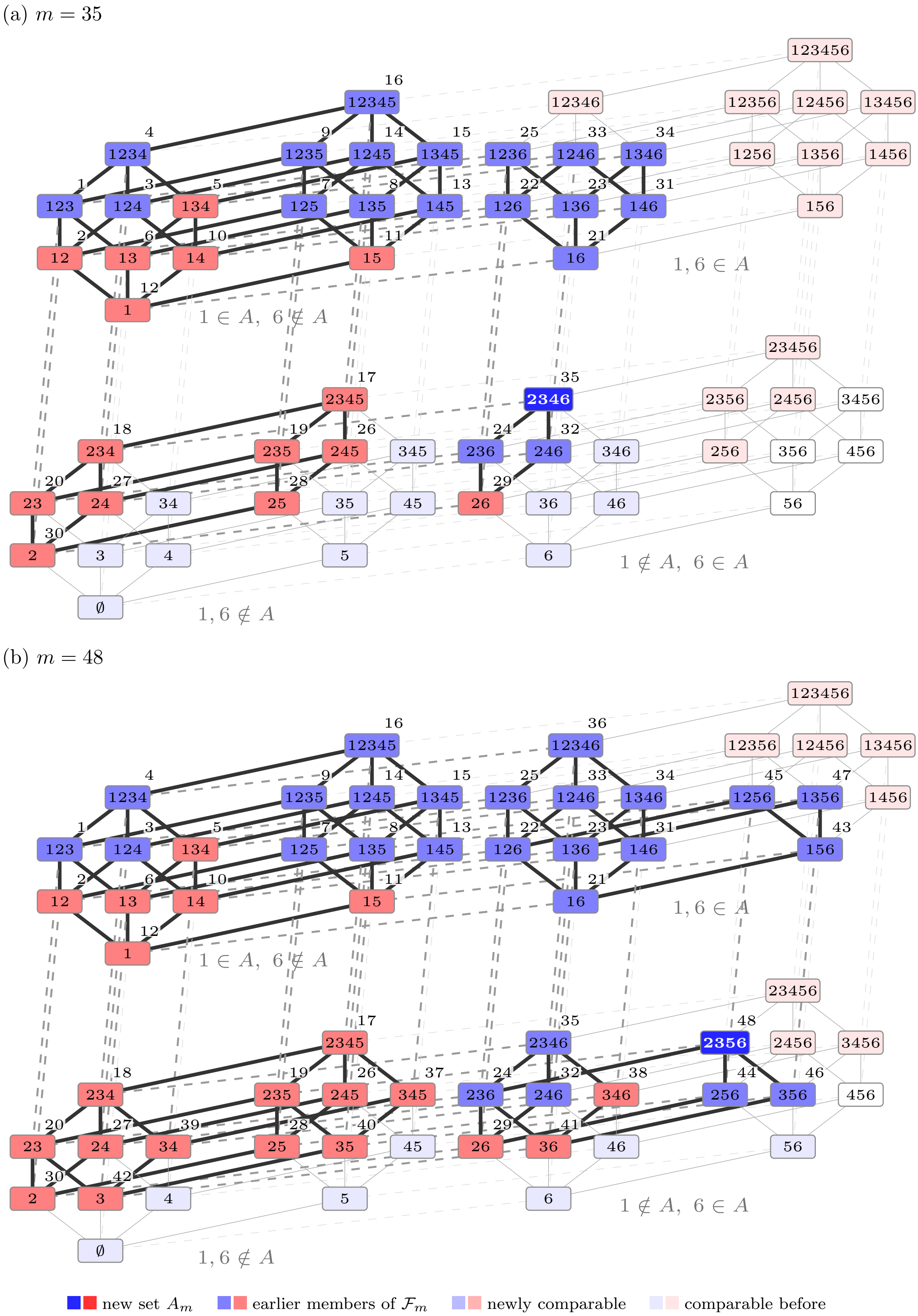

  \centering
  \begin{tabular}{@{}l@{}}
    (a) $m=35$\\ \scalebox{1.35}{\cubesixpicture{35}}\\[1ex]
    (b) $m=48$\\ \scalebox{1.35}{\cubesixpicture{48}}
  \end{tabular}\\[1.5ex]
  \cubelegend
  \caption{The initial segments $\F_{35}$ and $\F_{48}$ for $n=6$ in the Hasse diagram of $2^{[6]}$ (Example~\ref{ex:cube6}), drawn as four copies of the $4$-cube on $\{2,3,4,5\}$, with
  \mbox{$\F_{16}=\{A\,:\,1\in A,\ 6\notin A\}$} at the top left. Thick edges join members of $\F_m$, and the numbers are the positions in $\le_\ast$. Colours as in Figure~\ref{fig:cube4}. \aifig}\label{fig:cube6}
\end{figure}

\begin{example}\label{ex:cube6}
Figure~\ref{fig:cube6} shows the initial segments $\F_{35}$ and $\F_{48}$ for $n=6$ in the Hasse diagram of $2^{[6]}$, drawn as four copies of the $4$-cube $2^{\{2,3,4,5\}}$, one for each value of $A\cap\{1,6\}$.
The copy $\{A\,:\,1\in A,\ 6\notin A\}$ (top left) is filled by $\F_{16}$ (Example~\ref{ex:cube4}).
\begin{itemize}
  \item $A_{35}=\{2,3,4,6\}$ is the fifth member of $\D_6$ in squashed order. By Corollary~\ref{cor:in_between}(i), $\up{\F_{35}}=\up{\G_6}=\Irl{48}$, and $\down{\F_{35}}=\Isq{47}$ consists of the
  horizontal cubes $\mathcal R_1,\dots,\mathcal R_5$ and all sets of $\mathcal R_6$ except $\{1,2,3,4,6\}=A_{36}$, so that $\lvert\ud{\F_{35}}\rvert=47+48-35=60$.
  \item $A_{40}=\{3,5\}$ is the fourth member of $\U_6$ in lex order. By Corollary~\ref{cor:in_between}(ii), $\down{\F_{40}}=\down{\G_6}=\Isq{48}$ and $\up{\F_{40}}=\Irl{54}$, so that $\lvert\ud{\F_{40}}\rvert=48+54-40=62$.
  \item $A_{48}=\{2,3,5,6\}$ is the sixth member of $\D_7$, and $\down{\F_{48}}=\Isq{55}$, $\up{\F_{48}}=\Irl{56}$, $\lvert\ud{\F_{48}}\rvert=55+56-48=63$. Here $A_{48}$ is already comparable to a member of $\F_{47}$,
  and adding it does not make any new set comparable.
\end{itemize}
\end{example}

\subsubsection*{Conjugation of initial segments}
We can now fill in what happens between the families $\G_k$ and $\HH_k$ in Lemma~\ref{lem:conj_blocks}.
\begin{proposition}[Conjugation]\label{prop:conjugation}
For $0\le m\le 2^n$, let $m^\ast=2^n-\lvert\ud{\F_m}\rvert$. Then
\[\F_{m^\ast}\;=\;2^{[n]}\setminus\rho\bigl(\ud{\F_m}\bigr).\]
\end{proposition}
\begin{proof}
For $m=0$ both sides are equal to $2^{[n]}$, so let $m\ge 1$. The right-hand side has $2^n-\lvert\ud{\F_m}\rvert=m^\ast$ elements, so it is sufficient to show that it is an initial segment of $\le_\ast$.
We use the two cases of Corollary~\ref{cor:in_between}, and put $k'=2^h-k$. Recall that $A\lesscolex B$ if and only if $\rho(B)\lesslex\rho(A)$.
\begin{description}
  \item[Case 1 ($\HH_{k-1}\subset\F_m\subseteq\G_k$)] By Corollary~\ref{cor:in_between}(i) and Lemma~\ref{lem:conj_blocks},
  \[2^{[n]}\setminus\rho\bigl(\ud{\F_m}\bigr)=\Bigl(2^{[n]}\setminus\rho\bigl(\ud{\G_k}\bigr)\Bigr)\cup\rho\left(\left\{C\in\mathcal R_k\setminus\D_k\,:\,X_t\lesscolex C\right\}\right)
  =\G_{k'}\cup\left\{B\in\U_{k'}\,:\,B\lesslex\rho(X_t)\right\},\]
  where for $k=2^h$ the second part is empty because $\mathcal R_{2^h}=\D_{2^h}$. As $\U_{k'}$ immediately follows $\G_{k'}$ in $\le_\ast$, and $\le_\ast$ agrees with the lex order on $\U_{k'}$, this is an initial segment of $\le_\ast$.
  \item[Case 2 ($\G_k\subset\F_m\subseteq\HH_k$)] By Corollary~\ref{cor:in_between}(ii) and Lemma~\ref{lem:conj_blocks},
  \[2^{[n]}\setminus\rho\bigl(\ud{\F_m}\bigr)=\Bigl(2^{[n]}\setminus\rho\bigl(\ud{\HH_k}\bigr)\Bigr)\cup\rho\left(\left\{C\in\mathcal K_{k+1}\setminus\U_k\,:\,Y_t\lesslex C\right\}\right)
  =\HH_{k'-1}\cup\left\{B\in\D_{k'}\,:\,B\lesscolex\rho(Y_t)\right\}.\]
  As $\D_{k'}$ immediately follows $\HH_{k'-1}$ in $\le_\ast$, and $\le_\ast$ agrees with the squashed order on $\D_{k'}$, this is an initial segment of $\le_\ast$.\qedhere
\end{description}
\end{proof}
So conjugation maps the initial segments ending inside $\D_k$ to initial segments ending inside $\U_{2^h-k}$ (or to $\G_{2^h-k}$), and the initial segments ending inside $\U_k$ to initial segments
ending inside $\D_{2^h-k}$ (or to $\HH_{2^h-k-1}$).
\begin{example}\label{ex:conj6}
Let $n=6$ and $m=7$, see Figure~\ref{fig:conj6}. Then $\F_7=\HH_2\cup\{X_1\}$, where $X_1=\{1,2,5\}$ is the first member of $\D_3$ in squashed order. By Corollary~\ref{cor:in_between}(i),
the up-closure of $\F_7$ consists of the columns $z\le 3$, and its down-closure consists of the rows $z'\le 2$ together with the sets $C\leqcolex X_1$ in row $3$, which are the cells with $z\in\{2,4,6,8\}$.
Hence $\lvert\ud{\F_7}\rvert=37$ and $7^\ast=27$. The complement of $\ud{\F_7}$ consists of the $5\times5$ square $z,z'\ge 4$ and the two cells $(z,z')=(5,3)$ and $(7,3)$.
By~\eqref{eq:z_rho}, $\rho$ acts as the reflection $(z,z')\mapsto(9-z',9-z)$ in the antidiagonal, and it maps this complement onto $\G_5$ together with the cells $(6,4)$ and $(6,2)$, that is,
onto the positions $1,\dots,27$ in Figure~\ref{fig:order_6}.
\end{example}
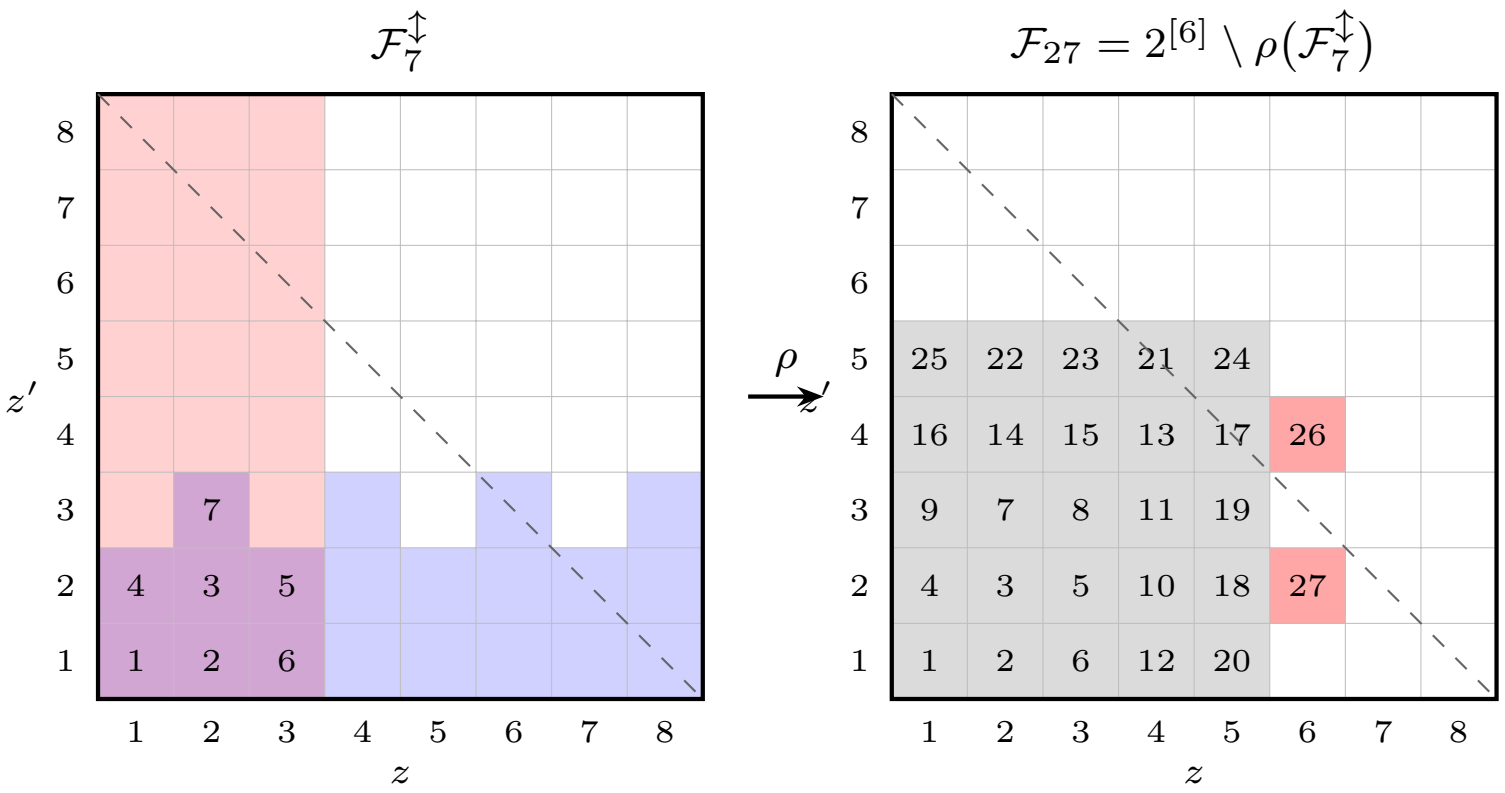
\begin{figure}[htb]
  \centering
  \begin{tikzpicture}[scale=0.5,every node/.style={font=\tiny}]
\begin{scope}[xshift=0.0cm]
  \fill[blue!18] (7,0) rectangle (8,1);
  \fill[blue!18] (3,0) rectangle (4,1);
  \fill[blue!18] (5,0) rectangle (6,1);
  \fill[violet!35] (1,0) rectangle (2,1);
  \node at (1.5,0.5) {$2$};
  \fill[blue!18] (6,0) rectangle (7,1);
  \fill[violet!35] (2,0) rectangle (3,1);
  \node at (2.5,0.5) {$6$};
  \fill[blue!18] (4,0) rectangle (5,1);
  \fill[violet!35] (0,0) rectangle (1,1);
  \node at (0.5,0.5) {$1$};
  \fill[blue!18] (7,1) rectangle (8,2);
  \fill[blue!18] (3,1) rectangle (4,2);
  \fill[blue!18] (5,1) rectangle (6,2);
  \fill[violet!35] (1,1) rectangle (2,2);
  \node at (1.5,1.5) {$3$};
  \fill[blue!18] (6,1) rectangle (7,2);
  \fill[violet!35] (2,1) rectangle (3,2);
  \node at (2.5,1.5) {$5$};
  \fill[blue!18] (4,1) rectangle (5,2);
  \fill[violet!35] (0,1) rectangle (1,2);
  \node at (0.5,1.5) {$4$};
  \fill[blue!18] (7,2) rectangle (8,3);
  \fill[blue!18] (3,2) rectangle (4,3);
  \fill[blue!18] (5,2) rectangle (6,3);
  \fill[violet!35] (1,2) rectangle (2,3);
  \node at (1.5,2.5) {$7$};
  \fill[red!18] (2,2) rectangle (3,3);
  \fill[red!18] (0,2) rectangle (1,3);
  \fill[red!18] (1,3) rectangle (2,4);
  \fill[red!18] (2,3) rectangle (3,4);
  \fill[red!18] (0,3) rectangle (1,4);
  \fill[red!18] (1,4) rectangle (2,5);
  \fill[red!18] (2,4) rectangle (3,5);
  \fill[red!18] (0,4) rectangle (1,5);
  \fill[red!18] (1,5) rectangle (2,6);
  \fill[red!18] (2,5) rectangle (3,6);
  \fill[red!18] (0,5) rectangle (1,6);
  \fill[red!18] (1,6) rectangle (2,7);
  \fill[red!18] (2,6) rectangle (3,7);
  \fill[red!18] (0,6) rectangle (1,7);
  \fill[red!18] (1,7) rectangle (2,8);
  \fill[red!18] (2,7) rectangle (3,8);
  \fill[red!18] (0,7) rectangle (1,8);
  \draw[gray!50,very thin] (0,0) grid (8,8);
  \draw[thick] (0,0) rectangle (8,8);
  \draw[black!60,dashed] (0,8) -- (8,0);
  \foreach \i in {1,...,8}{\node[below] at (\i-0.5,-0.05) {$\i$}; \node[left] at (-0.05,\i-0.5) {$\i$};}
  \node[font=\scriptsize] at (4,-1.0) {$z$};
  \node[font=\scriptsize] at (-1.0,4) {$z'$};
  \node[font=\footnotesize] at (4,8.7) {$\ud{\F_7}$};
\end{scope}
\begin{scope}[xshift=10.5cm]
  \fill[black!14] (3,0) rectangle (4,1);
  \node at (3.5,0.5) {$12$};
  \fill[black!14] (1,0) rectangle (2,1);
  \node at (1.5,0.5) {$2$};
  \fill[black!14] (2,0) rectangle (3,1);
  \node at (2.5,0.5) {$6$};
  \fill[black!14] (4,0) rectangle (5,1);
  \node at (4.5,0.5) {$20$};
  \fill[black!14] (0,0) rectangle (1,1);
  \node at (0.5,0.5) {$1$};
  \fill[black!14] (3,1) rectangle (4,2);
  \node at (3.5,1.5) {$10$};
  \fill[red!35] (5,1) rectangle (6,2);
  \node at (5.5,1.5) {$27$};
  \fill[black!14] (1,1) rectangle (2,2);
  \node at (1.5,1.5) {$3$};
  \fill[black!14] (2,1) rectangle (3,2);
  \node at (2.5,1.5) {$5$};
  \fill[black!14] (4,1) rectangle (5,2);
  \node at (4.5,1.5) {$18$};
  \fill[black!14] (0,1) rectangle (1,2);
  \node at (0.5,1.5) {$4$};
  \fill[black!14] (3,2) rectangle (4,3);
  \node at (3.5,2.5) {$11$};
  \fill[black!14] (1,2) rectangle (2,3);
  \node at (1.5,2.5) {$7$};
  \fill[black!14] (2,2) rectangle (3,3);
  \node at (2.5,2.5) {$8$};
  \fill[black!14] (4,2) rectangle (5,3);
  \node at (4.5,2.5) {$19$};
  \fill[black!14] (0,2) rectangle (1,3);
  \node at (0.5,2.5) {$9$};
  \fill[black!14] (3,3) rectangle (4,4);
  \node at (3.5,3.5) {$13$};
  \fill[red!35] (5,3) rectangle (6,4);
  \node at (5.5,3.5) {$26$};
  \fill[black!14] (1,3) rectangle (2,4);
  \node at (1.5,3.5) {$14$};
  \fill[black!14] (2,3) rectangle (3,4);
  \node at (2.5,3.5) {$15$};
  \fill[black!14] (4,3) rectangle (5,4);
  \node at (4.5,3.5) {$17$};
  \fill[black!14] (0,3) rectangle (1,4);
  \node at (0.5,3.5) {$16$};
  \fill[black!14] (3,4) rectangle (4,5);
  \node at (3.5,4.5) {$21$};
  \fill[black!14] (1,4) rectangle (2,5);
  \node at (1.5,4.5) {$22$};
  \fill[black!14] (2,4) rectangle (3,5);
  \node at (2.5,4.5) {$23$};
  \fill[black!14] (4,4) rectangle (5,5);
  \node at (4.5,4.5) {$24$};
  \fill[black!14] (0,4) rectangle (1,5);
  \node at (0.5,4.5) {$25$};
  \draw[gray!50,very thin] (0,0) grid (8,8);
  \draw[thick] (0,0) rectangle (8,8);
  \draw[black!60,dashed] (0,8) -- (8,0);
  \foreach \i in {1,...,8}{\node[below] at (\i-0.5,-0.05) {$\i$}; \node[left] at (-0.05,\i-0.5) {$\i$};}
  \node[font=\scriptsize] at (4,-1.0) {$z$};
  \node[font=\scriptsize] at (-1.0,4) {$z'$};
  \node[font=\footnotesize] at (4,8.7) {$\F_{27}=2^{[6]}\setminus\rho\bigl(\ud{\F_7}\bigr)$};
\end{scope}
\draw[-{Stealth[length=5pt]},thick] (8.6,4) -- node[above,font=\footnotesize] {$\rho$} (9.6,4);
\end{tikzpicture}
  \caption{Conjugation for $n=6$ and $m=7$ in the $z$-$z'$ plane (Example~\ref{ex:conj6}). Left: $\F_7$ (positions $1,\dots,7$), its down-closure (blue), its up-closure (red) and their intersection (violet); the white cells are the $27$ sets not comparable to any member of $\F_7$. Right: their images under $\rho$, the reflection in the dashed antidiagonal, form the initial segment $\F_{27}$ (positions $1,\dots,27$). \aifig}\label{fig:conj6}
\end{figure}

\subsubsection*{The recursion}
\begin{corollary}\label{cor:phi_recursion}
For $n\ge 0$ and $0\le m\le 2^n$, let $\phi_n(m)=\lvert\ud{{\F^{(n)}_m}}\rvert$. Then
\begin{enumerate}[label=(\roman*)]
  \item $\phi_0(0)=\phi_1(0)=0$, $\phi_0(1)=1$, and $\phi_1(1)=\phi_1(2)=2$,
  \item $\phi_n(m)=2\phi_{n-2}(m)+m$ for $n\ge 2$ and $0\le m\le 2^{n-2}$, and
  \item $\phi_n(m)=2^n-\max\{s\,:\,\phi_n(s)\le 2^n-m\}$ for $n\ge 0$ and $0\le m\le 2^n$. For $n\ge 2$ and $m>2^{n-2}$, the maximum is attained by some $s\le 2^{n-2}$.
\end{enumerate}
In other words, the numbers $\phi_n(m)$ satisfy the recursion~\eqref{eq:GHM-recursion}.
\end{corollary}
\begin{proof}
\begin{enumerate}[label=(\roman*)]
  \item For $n\le 1$, every nonempty family $\F\subseteq 2^{[n]}$ satisfies $\ud{\F}=2^{[n]}$.
  \item By Proposition~\ref{prop:selfsim}, $\F^{(n)}_m=\sigma(\F)$ for $\F=\F^{(n-2)}_m$. For $T\subseteq[n]$, let $\pi(T)=\{i-1\,:\,i\in T\cap[2,n-1]\}$. Then $T\subseteq\sigma(P)$ if and only if $n\notin T$ and $\pi(T)\subseteq P$,
  and $T\supseteq\sigma(P)$ if and only if $1\in T$ and $\pi(T)\supseteq P$. Hence (compare~\cite[Lemma 2.3]{Gowty2024})
  \[\down{\sigma(\F)}=\left\{T\,:\,n\notin T,\ \pi(T)\in\down{\F}\right\},\qquad\up{\sigma(\F)}=\left\{T\,:\,1\in T,\ \pi(T)\in\up{\F}\right\},\]
  and $\down{\sigma(\F)}\cap\up{\sigma(\F)}=\sigma\left(\down{\F}\cap\up{\F}\right)=\sigma(\F)$, where we used that $\F$ is convex (Corollary~\ref{cor:in_between}). Therefore
  \[\phi_n(m)=2\lvert\down{\F}\rvert+2\lvert\up{\F}\rvert-\lvert\F\rvert=2\bigl(\lvert\down{\F}\rvert+\lvert\up{\F}\rvert-\lvert\F\rvert\bigr)+\lvert\F\rvert=2\phi_{n-2}(m)+m.\]
  \item Let $s$ be such that $\phi_n(s)\le 2^n-m$. Then $s^\ast=2^n-\phi_n(s)\ge m$, and by Proposition~\ref{prop:conjugation},
  \[\F_m\subseteq\F_{s^\ast}=2^{[n]}\setminus\rho\bigl(\ud{\F_s}\bigr)=2^{[n]}\setminus\ud{\rho(\F_s)}.\]
  So no member of $\F_m$ is comparable to a member of $\rho(\F_s)$, that is, $\rho(\F_s)\cap\ud{\F_m}=\emptyset$, and therefore $\phi_n(m)\le 2^n-\lvert\rho(\F_s)\rvert=2^n-s$. On the other hand, by
  Proposition~\ref{prop:conjugation}, no member of $\F_{m^\ast}$ is comparable to a member of $\rho(\F_m)$, hence $\phi_n(m^\ast)\le 2^n-m$, and $m^\ast=2^n-\phi_n(m)$. This proves the first statement.
  For the second statement, note that $\phi_n$ is nondecreasing, as the initial segments are nested, and by~(ii), $\phi_n(2^{n-2})=2\cdot 2^{n-2}+2^{n-2}=3\cdot 2^{n-2}$. So for $m>2^{n-2}$ and $s>2^{n-2}$,
  $\phi_n(s)\ge 3\cdot 2^{n-2}>2^n-m$.\qedhere
\end{enumerate}
\end{proof}
For $\Phi$ itself, the statement corresponding to~(iii) is Lemma~\ref{lem:duality}, that is,~\cite[Lemma~2.1]{Gowty2024}, and the proof of~(iii) above is the same argument. In~\cite{Gowty2024} it is phrased as the self-conjugacy of the integer partition with parts $\Phi(n,1),\dots,\Phi(n,2^n)$:
its Ferrers diagram is symmetric with respect to the antidiagonal, as illustrated in~\cite[Fig.~1]{Gowty2024}.

\subsection{Initial segments and their closures}\label{sec:closures}
We can now prove parts~\ref{item:main_intersection} and~\ref{item:main_closures} of Theorem~\ref{thm:main}: every $\F_m$ is the intersection of an initial segment of the squashed order with an initial segment of the
lex order, and its closures are exactly these two initial segments.
\begin{proposition}\label{prop:grid}
For every $m\in[2^n]$, let
\begin{equation}\label{eq:Fm_as_intersection}
a_m=1+\max\limits_{i\leq m}\val(A_i)\qquad\text{and}\qquad b_m=2^n-\min\limits_{i\leq m}\val(\rho A_i).
\end{equation}
Then
\[\F_m=\Isq{a_m}\cap\Irl{b_m},\qquad\down{\F_m}=\Isq{a_m},\qquad\up{\F_m}=\Irl{b_m},\qquad\lvert\ud{\F_m}\rvert=a_m+b_m-m.\]
In particular, $\G_k=\Isq{kM}\cap\Irl{kM}$ for $k\in[2^h]$ and $\HH_k=\Isq{kM}\cap\Irl{(k+1)M}$ for $k\in[2^h-1]$.
\end{proposition}
The numbers $a_m$ and $b_m$ in~\eqref{eq:Fm_as_intersection} are the numbers from Theorem~\ref{thm:main}, that is,
$a_m$ is minimal with $\F_m\subseteq\Isq{a_m}$ and $b_m$ is minimal with $\F_m\subseteq\Irl{b_m}$.
For $n=6$ and $m=7$, the proposition is illustrated in Figure~\ref{fig:conj6} (left): $a_7=20$ and $b_7=24$.
\begin{proof}
 Recall that $\mathcal R_1\cup\dots\cup\mathcal R_k=\Isq{kM}$ and $\mathcal K_1\cup\dots\cup\mathcal K_k=\Irl{kM}$. By Corollary~\ref{cor:in_between}, in both of its cases
$\down{\F_m}$ is an initial segment of the squashed order, and $\up{\F_m}$ is an initial segment of the lex order. If $\down{\F_m}=\Isq{x}$, then $x=a_m$: $\F_m\subseteq\down{\F_m}=\Isq{x}$ implies $x\geq a_m$, $\Isq{x}=\down{\F_m}\subseteq\down{(\Isq{a_m})}=\Isq{a_m}$ implies $x\leq a_m$.
Similarly, $\up{\F_m}=\Irl{b_m}$. As $\F_m$ is convex (Corollary~\ref{cor:in_between}), $\F_m=\down{\F_m}\cap\up{\F_m}=\Isq{a_m}\cap\Irl{b_m}$, and
$\lvert\ud{\F_m}\rvert=\lvert\Isq{a_m}\rvert+\lvert\Irl{b_m}\rvert-\lvert\Isq{a_m}\cap\Irl{b_m}\rvert=a_m+b_m-m$. The statements about $\G_k$ and $\HH_k$ follow directly from~\eqref{eq:z-val}.
\end{proof}
Proposition~\ref{prop:grid} proves parts~\ref{item:main_intersection} and~\ref{item:main_closures} of Theorem~\ref{thm:main}.

\subsection{The parameters \texorpdfstring{$a_m$}{a\_m} and \texorpdfstring{$b_m$}{b\_m}}\label{sec:ab}
Our next goal is a pair of formulas for the numbers $a_m$ and $b_m$. These values can be expressed nicely using the functions $\delta_{2\kappa k}$ defined in~\eqref{eq:def_delta} and the bit reversal permutations of Section~\ref{sec:bitreversal}.

Inside a horizontal cube, the members of a block and the remaining sets can be described explicitly. Recall that $M=2^{n-h}$.
\begin{lemma}\label{lem:cube_values}
Let $1\le j\le 2^h$ and $N=n-h$. Then
\begin{align*}
  \{\val(A)-(j-1)M\,:\,A\in\D_j\}&=\{M-1-\beta_N(u)\,:\,0\le u<\kappa j\},\\
  \{\val(A)-(j-1)M\,:\,A\in\mathcal R_j\setminus\D_j\}&=\{\beta_N(u)\,:\,0\le u<M-\kappa j\}.
\end{align*}
Consequently, for $1\le t\le\kappa j$, the $t$-th member of $\D_j$ in squashed order has value $M(j-1+\delta_{\kappa j}(t))-1$, and for $1\le t\le M-\kappa j$, the $t$-th largest member of
$\mathcal R_j\setminus\D_j$ in squashed order has value $M(j-\delta_{M-\kappa j}(t))$.
\end{lemma}
\begin{proof}
For $A\in\mathcal R_j$, we have $A\cap[N+1,n]=S_j$, and as the subsets of $[N+1,n]$ in squashed order have the values $0,M,2M,\dots$, $\val(A)=(j-1)M+\val(B)$ for $B=A\cap[N]$. The map $A\mapsto A\cap[N]$
is a bijection from $\mathcal R_j$ onto $2^{[N]}$. The set $[N]\setminus[h]$ is empty if $n$ is even and equal to $\{h+1\}$ if $n$ is odd, and in the lex order on $2^{[N]}$ the sets are compared first by their
intersections with $[h]$. Hence $z(A)\le j$ if and only if $B$ is one of the first $\kappa j$ subsets of $[N]$ in lex order, that is, if and only if $\beta_N(\val(B))\ge M-\kappa j$. As $\beta_N$ is an involution,
\begin{multline*}
\{v\,:\,\beta_N(v)\geq M-\kappa j\}=\beta_N\left(\{M-\kappa j,\dots,M-1\}\right)\\=\{\beta_N(M-1-u)\,:\,0\le u<\kappa j\}=\{M-1-\beta_N(u)\,:\,0\le u<\kappa j\},
\end{multline*}
and $\{v\,:\,\beta_N(v)<M-\kappa j\}=\beta_N(\{0,\dots,M-\kappa j-1\})$. This proves the two equations. By Lemma~\ref{lem:beta-delta} with $r=N$, the $t$-th smallest element of the first set is
$M-1-\lambda_{\kappa j+1-t}(\kappa j)=M\delta_{\kappa j}(t)-1$, and the $t$-th largest element of the second set is $\lambda_{(M-\kappa j)+1-t}(M-\kappa j)=M(1-\delta_{M-\kappa j}(t))$.
\end{proof}

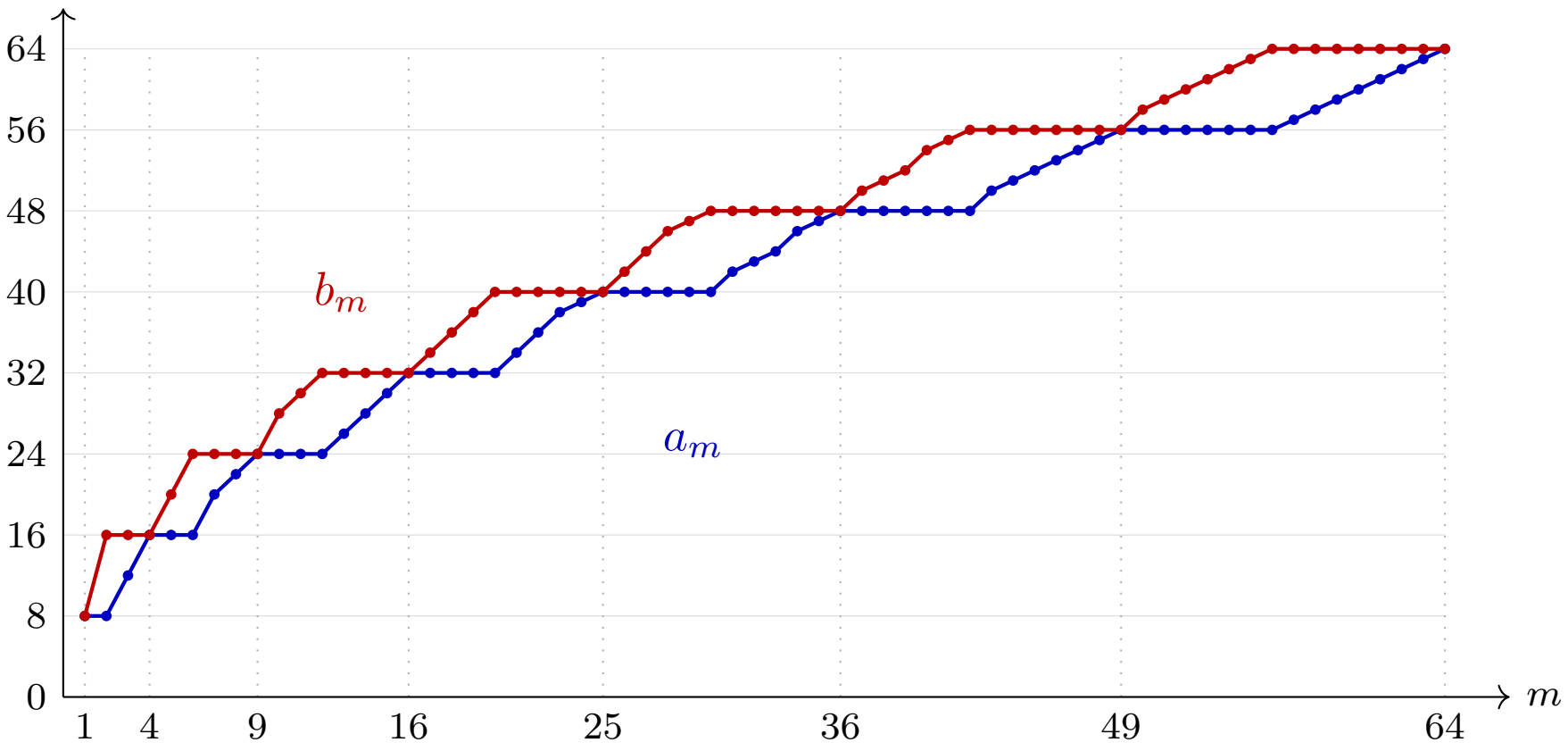
\begin{figure}[htb]
  \centering
  \begin{tikzpicture}[x=0.160cm,y=0.075cm,every node/.style={font=\footnotesize}]
  \draw[gray!30,very thin] (0,8) -- (64,8);
  \draw[gray!30,very thin] (0,16) -- (64,16);
  \draw[gray!30,very thin] (0,24) -- (64,24);
  \draw[gray!30,very thin] (0,32) -- (64,32);
  \draw[gray!30,very thin] (0,40) -- (64,40);
  \draw[gray!30,very thin] (0,48) -- (64,48);
  \draw[gray!30,very thin] (0,56) -- (64,56);
  \draw[gray!30,very thin] (0,64) -- (64,64);
  \draw[gray!60,dotted] (1,0) -- (1,64);
  \node[below] at (1,0) {$1$};
  \draw[gray!60,dotted] (4,0) -- (4,64);
  \node[below] at (4,0) {$4$};
  \draw[gray!60,dotted] (9,0) -- (9,64);
  \node[below] at (9,0) {$9$};
  \draw[gray!60,dotted] (16,0) -- (16,64);
  \node[below] at (16,0) {$16$};
  \draw[gray!60,dotted] (25,0) -- (25,64);
  \node[below] at (25,0) {$25$};
  \draw[gray!60,dotted] (36,0) -- (36,64);
  \node[below] at (36,0) {$36$};
  \draw[gray!60,dotted] (49,0) -- (49,64);
  \node[below] at (49,0) {$49$};
  \draw[gray!60,dotted] (64,0) -- (64,64);
  \node[below] at (64,0) {$64$};
  \draw[->] (0,0) -- (67,0) node[right] {$m$};
  \draw[->] (0,0) -- (0,68);
  \node[left] at (0,0) {$0$};
  \node[left] at (0,8) {$8$};
  \node[left] at (0,16) {$16$};
  \node[left] at (0,24) {$24$};
  \node[left] at (0,32) {$32$};
  \node[left] at (0,40) {$40$};
  \node[left] at (0,48) {$48$};
  \node[left] at (0,56) {$56$};
  \node[left] at (0,64) {$64$};
  \draw[blue!75!black,thick] plot[mark=*,mark size=0.7pt] coordinates {(1,8) (2,8) (3,12) (4,16) (5,16) (6,16) (7,20) (8,22) (9,24) (10,24) (11,24) (12,24) (13,26) (14,28) (15,30) (16,32) (17,32) (18,32) (19,32) (20,32) (21,34) (22,36) (23,38) (24,39) (25,40) (26,40) (27,40) (28,40) (29,40) (30,40) (31,42) (32,43) (33,44) (34,46) (35,47) (36,48) (37,48) (38,48) (39,48) (40,48) (41,48) (42,48) (43,50) (44,51) (45,52) (46,53) (47,54) (48,55) (49,56) (50,56) (51,56) (52,56) (53,56) (54,56) (55,56) (56,56) (57,57) (58,58) (59,59) (60,60) (61,61) (62,62) (63,63) (64,64)};
  \draw[red!75!black,thick] plot[mark=*,mark size=0.7pt] coordinates {(1,8) (2,16) (3,16) (4,16) (5,20) (6,24) (7,24) (8,24) (9,24) (10,28) (11,30) (12,32) (13,32) (14,32) (15,32) (16,32) (17,34) (18,36) (19,38) (20,40) (21,40) (22,40) (23,40) (24,40) (25,40) (26,42) (27,44) (28,46) (29,47) (30,48) (31,48) (32,48) (33,48) (34,48) (35,48) (36,48) (37,50) (38,51) (39,52) (40,54) (41,55) (42,56) (43,56) (44,56) (45,56) (46,56) (47,56) (48,56) (49,56) (50,58) (51,59) (52,60) (53,61) (54,62) (55,63) (56,64) (57,64) (58,64) (59,64) (60,64) (61,64) (62,64) (63,64) (64,64)};
  \node[blue!75!black,font=\normalsize,anchor=west] at (27,25) {$a_m$};
  \node[red!75!black,font=\normalsize,anchor=east] at (15,40) {$b_m$};
\end{tikzpicture}
  \caption{The sizes $a_m=\lvert\down{\F_m}\rvert$ (blue) and $b_m=\lvert\up{\F_m}\rvert$ (red) of the closures of the initial segments of $\le^6_\ast$ (Proposition~\ref{prop:ab}). The dotted lines mark $m=k^2$, where $\F_m=\G_k$ and $a_m=b_m=8k$. \aifig}\label{fig:ab6}
\end{figure}

The following proposition contains the promised formulas for $a_m$ and $b_m$.
\begin{proposition}\label{prop:ab}
Let $1\le m\le2^{n}$, let $k$ be such that $\kappa k(k-1)\leq m<\kappa k(k+1)$, and put
\[t=m-\kappa k(k-1),\qquad\widehat k=k-1+2\delta_{2\kappa k}(t).\]
Then $a_m=M\min\left(k,\widehat k\right)$ and $b_m=M\max\left(k,\widehat k\right)$. In particular
\[a_m+b_m=M\left(2k-1+2\delta_{2\kappa k}(t)\right).\]
\end{proposition}
\begin{proof}
Unpacking the statement, our aim is to prove the following:
\begin{itemize}
    \item In the $\D$-phase ($0\leq t\leq\kappa k$), $a_m= M\widehat{k}$ and $b_m=Mk$, and
    \item in the $\U$-phase ($\kappa k< t< 2\kappa k$), $a_m= Mk$ and $b_m=M\widehat{k}$.
\end{itemize}
For $t=0$ (and then $k\ge 2$), $\F_m=\HH_{k-1}$, whence $b_m=Mk$ and $a_m=M(k-1)=M\widehat k$ by Proposition~\ref{prop:grid}. For $t>0$, we distinguish two cases.
\begin{description}
    \item[Case 1 ($1\leq t\leq\kappa k$)] Then $\F_m=\HH_{k-1}\cup\{X_1,\dots,X_t\}$, where $X_1\lesscolex\dots\lesscolex X_{\kappa k}$ are the members of $\D_k$. By Corollary~\ref{cor:in_between}(i) and Proposition~\ref{prop:grid},
    $b_m=kM$ and $a_m=1+\val(X_t)$. By Lemma~\ref{lem:cube_values} with $j=k$, and as $\delta_{2\kappa k}(t)=\frac12\delta_{\kappa k}(t)$ by~\eqref{eq:def_delta},
    \[a_m=M\left(k-1+\delta_{\kappa k}(t)\right)=M\left(k-1+2\delta_{2\kappa k}(t)\right)=M\widehat k.\]
    \item[Case 2 ($\kappa k< t<2\kappa k$)] Then $k\le 2^h-1$. Write $t=\kappa k+t'$ with $1\le t'<\kappa k$. By~\eqref{eq:def_delta},
    \begin{equation}\label{eq:t_reduction}
        \delta_{\kappa k}(t')=2\delta_{2\kappa k}(t)-1.
    \end{equation}
    Now $\F_m=\G_k\cup\{Y_1,\dots,Y_{t'}\}$, where $Y_1\lesslex\dots\lesslex Y_{\kappa k}$ are the members of $\U_k$, and by Corollary~\ref{cor:in_between}(ii) and Proposition~\ref{prop:grid},
    $a_m=kM$ and $b_m=2^n-\val(\rho(Y_{t'}))$. Here we use conjugation: by Lemma~\ref{lem:conj_blocks}(ii), $\rho$ maps $\U_k$ onto $\mathcal R_{k'}\setminus\D_{k'}$ with $k'=2^h-k$, and as
    $A\lesslex B$ if and only if $\rho(B)\lesscolex\rho(A)$, the set $\rho(Y_{t'})$ is the $t'$-th largest member of $\mathcal R_{k'}\setminus\D_{k'}$ in squashed order. Since $M-\kappa k'=\kappa k$,
    Lemma~\ref{lem:cube_values} with $j=k'$ yields $\val(\rho(Y_{t'}))=M(k'-\delta_{\kappa k}(t'))$, and with $2^n=2^hM$ and~\eqref{eq:t_reduction},
    \[b_m=2^n-M\left(2^h-k-\delta_{\kappa k}(t')\right)=M\left(k+\delta_{\kappa k}(t')\right)=M\left(k-1+2\delta_{2\kappa k}(t)\right)=M\widehat{k}.\]
\end{description}
Finally, $\widehat k\le k$ in the $\D$-phase and $\widehat k>k$ in the $\U$-phase, because $\delta_{2\kappa k}$ is increasing with $\delta_{2\kappa k}(\kappa k)=\frac12$.
\end{proof}
Figure~\ref{fig:ab6} shows $a_m$ and $b_m$ for $n=6$. In the $\D$-phase of block $k$, $b_m=kM$ is constant and $a_m$ increases from $(k-1)M$ to $kM$; in the $\U$-phase, $a_m=kM$ is constant and $b_m$ increases
from $kM$ to $(k+1)M$. So the two closures never differ in size by more than $M$, and they have the same size $kM$ exactly at $m=\kappa k^2$, that is, for the products $\G_k$ of Remark~\ref{rem:products}.

\section{The recursion for \texorpdfstring{$\Phi$}{Phi}}\label{sec:independent_proof}
In this section we give an independent proof of the recursion for $\Phi(n,m)$ (Theorem~\ref{thm:known}\ref{item:GHM-recursion}), deriving it from a theorem of Daykin, Kleitman and West
instead of the generalised shifting argument of~\cite{Gowty2024}. The argument is independent of the order $\le_\ast$. besides the theorem of Daykin, Kleitman and West it only uses
the Harris--Kleitman inequality (Lemma~\ref{lem:HK_ineq}), the duality of Lemma~\ref{lem:duality}, the bit reversal permutations and the functions $\delta_i$ (Section~\ref{sec:bitreversal}).

Let $\mu_n(x,y)$ denote the maximal size of the intersection of a downset of size $x$ and an upset of size~$y$:
\[\mu_n(x,y)=\max\left\{\abs{\mathcal X\cap\mathcal Y}\,:\,\mathcal X\text{ downset in }2^{[n]},\,\mathcal Y\text{ upset in }2^{[n]},\,\abs{\mathcal X}=x,\,\abs{\mathcal Y}=y\right\}.\]
As a consequence of a result of Daykin, Kleitman and West, $\mu_n(x,y)$ is obtained by taking $\mathcal X$ and $\mathcal Y$
to be initial segments of the squashed and the lex order, respectively.
\begin{theorem}[{consequence of~\cite[Theorem~4]{Daykin1979}}]\label{thm:DKW}
    For all $n\geq 0$ and $0\leq x,y\leq 2^n$, $\mu_n(x,y)=\abs{\Isq{x}\cap\Irl{y}}$.
\end{theorem}
\begin{proof}
Daykin, Kleitman and West work in a lattice $L$ that is the direct product of~$n$ chains of size~$q$, whose elements they identify with the $n$-digit $q$-ary numbers.
For $\A,\B\subseteq L$, let $\A\wedge\B=\{A\wedge B\,:\,A\in\A,\ B\in\B\}$. Theorem~4 of~\cite{Daykin1979} states that, among all pairs $(\A,\B)$ with $\abs{\A}=a$ and $\abs{\B}=b$, the size of
$\A\wedge\B$ is minimised when $\A$ and $\B$ consist of the $a$ smallest and the $b$ smallest numbers, written backwards and forwards, respectively. We use the case $q=2$, so that $L=2^{[n]}$,
$\wedge=\cap$, and the $n$-digit binary numbers are the values $\val(A)$. Then the $b$ smallest numbers written forwards form the family $\Isq{b}=\{A\,:\,\val(A)<b\}$, and the $a$ smallest numbers
written backwards form the family $\{A\,:\,\val(\rho A)<a\}=\rho(\Isq{a})$. Both families are downsets.

For arbitrary families we have $\A\cap\B\subseteq\A\wedge\B$, as $C=C\cap C$, and if $\A$ and $\B$ are downsets then $\A\wedge\B=\A\cap\B$, as $A\cap B$ is a subset of both $A$ and $B$.
Hence the minimum of $\abs{\A\cap\B}$ over all pairs of downsets with $\abs{\A}=a$ and $\abs{\B}=b$ is equal to $\abs{\rho(\Isq{a})\cap\Isq{b}}$.

Now let $\mathcal X$ be a downset of size $x$ and $\mathcal Y$ an upset of size $y$. Then $\mathcal Z=2^{[n]}\setminus\mathcal Y$ is a downset of size $2^n-y$, and
$\abs{\mathcal X\cap\mathcal Y}=x-\abs{\mathcal X\cap\mathcal Z}$. So $\abs{\mathcal X\cap\mathcal Y}$ is maximal if $\abs{\mathcal X\cap\mathcal Z}$ is minimal, and by the previous paragraph (with $a=2^n-y$ and $b=x$)
this is the case for $\mathcal X=\Isq{x}$ and $\mathcal Z=\rho(\Isq{2^n-y})=\{A\,:\,\val(\rho A)<2^n-y\}$, that is, $\mathcal Y=\{A\,:\,\val(\rho A)\ge 2^n-y\}=\Irl{y}$.
\end{proof}
In the following lemma we express $\Phi(n,m)$ in terms of $\mu_n(x,y)$, and then reduce the resulting optimisation problem to a single variable.
\begin{lemma}\label{lem:one_variable}\hfill
\begin{enumerate}[label=(\roman*)]
  \item\label{item:pair_formulation} For all $n\geq 0$ and $0\leq m\leq 2^n$,
  \begin{equation}\label{eq:pair_formulation}
    \Phi(n,m)=\min\{x+y-\mu_n(x,y)\,:\,\mu_n(x,y)\geq m\}.
  \end{equation}
  \item\label{item:one_variable_y} Let $1\le m\le x\le 2^n$. Then $\mu_n(x,y)\geq m$ if and only if $y\geq 2^n\delta_x(m)$, and $\mu_n(x,y)=m$ for $y=2^n\delta_x(m)$.
  \item\label{item:one_variable_g} For all $n\geq 0$ and $1\leq m\leq 2^n$,
  \[\Phi(n,m)=\min_{m\leq x\leq 2^{n}}g_{n,m}(x)-m,\qquad\text{where }g_{n,m}(x)=x+2^n\delta_x(m)\text{ for }x\in[m,2^n].\]
\end{enumerate}
\end{lemma}
\begin{proof}
\begin{enumerate}[label=(\roman*)]
  \item Fix $x,y$ with $\mu_n(x,y)\geq m$, a downset $\mathcal X$ and an upset $\mathcal Y$ with $\abs{\mathcal X}=x$, $\abs{\mathcal Y}=y$ and $\abs{\mathcal X\cap\mathcal Y}=\mu_n(x,y)$, and
    choose $\F\subseteq\mathcal X\cap\mathcal Y$ with $|\F|=m$. Then $\down{\F}\subseteq\mathcal X$ and $\up{\F}\subseteq\mathcal Y$, hence
    \[\Phi(n,m)\leq|\ud{\F}|\le|\mathcal X\cup\mathcal Y|=\abs{\mathcal X}+\abs{\mathcal Y}-\abs{\mathcal X\cap\mathcal Y}=x+y-\mu_n(x,y).\]
    Conversely, for every $(n,m)$-witness family $\F$, the pair $\mathcal X=\down{\F}$, $\mathcal Y=\up{\F}$ satisfies $|\mathcal X\cap\mathcal Y|\ge m$, hence
    \[\Phi(n,m)=|\ud{\F}|=|\mathcal X\cup\mathcal Y|=|\mathcal X|+|\mathcal Y|-|\mathcal X\cap\mathcal Y|\geq \min\{x+y-\mu_n(x,y)\,:\,\mu_n(x,y)\geq m\}.\]
  \item By Lemma~\ref{lem:prop_delta}\ref{item:delta_integer} with $r=n$, $2^n\delta_x(m)$ is an integer. Using
    \[\Isq{x}=\{A\,:\,0\leq \val A\leq x-1\},\qquad\Irl{y}=\{A\,:\,\val(\rho A)\geq 2^n-y\}\]
    and $\val(\rho(A))=\beta_n(\val A)$, Theorem~\ref{thm:DKW} gives
    \[\mu_n(x,y)=\abs{\Isq{x}\cap\Irl{y}}=\abs{\{t\,:\,0\leq t\leq x-1\text{ and }\beta_n(t)\geq 2^n-y\}}.\]
    Let $\lambda_1(x)<\lambda_2(x)<\dots<\lambda_x(x)$ be the elements of $\{\beta_n(t)\,:\,0\leq t\leq x-1\}$. As these numbers are distinct, $\mu_n(x,y)\geq m$ if and only if $2^n-y\leq \lambda_{x+1-m}(x)$,
    and $\mu_n(x,y)=m$ if $2^n-y=\lambda_{x+1-m}(x)$. By Lemma~\ref{lem:beta-delta} with $r=n$, $\lambda_{x+1-m}(x)=2^n(1-\delta_x(m))$, and~(ii) follows.
  \item If $\mu_n(x,y)\ge m$ then $x\ge m$. For fixed $x$, the map $y\mapsto y-\mu_n(x,y)$ is nondecreasing, as $\mu_n(x,y+1)\leq\mu_n(x,y)+1$ by Theorem~\ref{thm:DKW}.
    So in~\eqref{eq:pair_formulation} we may take for $y$ the smallest value with $\mu_n(x,y)\ge m$, which is $y=2^n\delta_x(m)$ by~(ii), and then $x+y-\mu_n(x,y)=g_{n,m}(x)-m$.\qedhere
\end{enumerate}
\end{proof}

\begin{figure}[htb]
  \centering
  \begin{tikzpicture}[x=0.130cm,y=0.120cm,every node/.style={font=\tiny}]
  \fill[black!7] (14,40) rectangle (32,78);
  \draw[->] (0,40) -- (67,40) node[right] {$x$};
  \draw[->] (0,40) -- (0,80);
  \node[left] at (0,40) {$40$};
  \node[left] at (0,50) {$50$};
  \node[left] at (0,60) {$60$};
  \node[left] at (0,70) {$70$};
  \draw (7,40) -- (7,39.2); \node[below] at (7,39) {$7$};
  \draw (14,40) -- (14,39.2); \node[below] at (14,39) {$14$};
  \draw (20,40) -- (20,39.2); \node[below] at (20,39) {$20$};
  \draw (32,40) -- (32,39.2); \node[below] at (32,39) {$32$};
  \draw (64,40) -- (64,39.2); \node[below] at (64,39) {$64$};
  \draw[gray,thin] plot[smooth] coordinates {(7.00,71.000) (7.25,69.043) (7.50,67.233) (7.75,65.556) (8.00,64.000) (8.25,62.553) (8.50,61.206) (8.75,59.950) (9.00,58.778) (9.25,57.682) (9.50,56.658) (9.75,55.699) (10.00,54.800) (10.25,53.957) (10.50,53.167) (10.75,52.424) (11.00,51.727) (11.25,51.072) (11.50,50.457) (11.75,49.878) (12.00,49.333) (12.25,48.821) (12.50,48.340) (12.75,47.887) (13.00,47.462) (13.25,47.061) (13.50,46.685) (13.75,46.332) (14.00,46.000) (14.25,45.689) (14.50,45.397) (14.75,45.123) (15.00,44.867) (15.25,44.627) (15.50,44.403) (15.75,44.194) (16.00,44.000) (16.25,43.819) (16.50,43.652) (16.75,43.496) (17.00,43.353) (17.25,43.221) (17.50,43.100) (17.75,42.989) (18.00,42.889) (18.25,42.798) (18.50,42.716) (18.75,42.643) (19.00,42.579) (19.25,42.523) (19.50,42.474) (19.75,42.434) (20.00,42.400) (20.25,42.373) (20.50,42.354) (20.75,42.340) (21.00,42.333) (21.25,42.332) (21.50,42.337) (21.75,42.348) (22.00,42.364) (22.25,42.385) (22.50,42.411) (22.75,42.442) (23.00,42.478) (23.25,42.519) (23.50,42.564) (23.75,42.613) (24.00,42.667) (24.25,42.724) (24.50,42.786) (24.75,42.851) (25.00,42.920) (25.25,42.993) (25.50,43.069) (25.75,43.148) (26.00,43.231) (26.25,43.317) (26.50,43.406) (26.75,43.498) (27.00,43.593) (27.25,43.690) (27.50,43.791) (27.75,43.894) (28.00,44.000) (28.25,44.108) (28.50,44.219) (28.75,44.333) (29.00,44.448) (29.25,44.566) (29.50,44.686) (29.75,44.809) (30.00,44.933) (30.25,45.060) (30.50,45.189) (30.75,45.319) (31.00,45.452) (31.25,45.586) (31.50,45.722) (31.75,45.860) (32.00,46.000) (32.25,46.141) (32.50,46.285) (32.75,46.429) (33.00,46.576) (33.25,46.724) (33.50,46.873) (33.75,47.024) (34.00,47.176) (34.25,47.330) (34.50,47.486) (34.75,47.642) (35.00,47.800) (35.25,47.959) (35.50,48.120) (35.75,48.281) (36.00,48.444) (36.25,48.609) (36.50,48.774) (36.75,48.940) (37.00,49.108) (37.25,49.277) (37.50,49.447) (37.75,49.618) (38.00,49.789) (38.25,49.962) (38.50,50.136) (38.75,50.311) (39.00,50.487) (39.25,50.664) (39.50,50.842) (39.75,51.020) (40.00,51.200) (40.25,51.380) (40.50,51.562) (40.75,51.744) (41.00,51.927) (41.25,52.111) (41.50,52.295) (41.75,52.481) (42.00,52.667) (42.25,52.854) (42.50,53.041) (42.75,53.230) (43.00,53.419) (43.25,53.608) (43.50,53.799) (43.75,53.990) (44.00,54.182) (44.25,54.374) (44.50,54.567) (44.75,54.761) (45.00,54.956) (45.25,55.151) (45.50,55.346) (45.75,55.542) (46.00,55.739) (46.25,55.936) (46.50,56.134) (46.75,56.333) (47.00,56.532) (47.25,56.731) (47.50,56.932) (47.75,57.132) (48.00,57.333) (48.25,57.535) (48.50,57.737) (48.75,57.940) (49.00,58.143) (49.25,58.346) (49.50,58.551) (49.75,58.755) (50.00,58.960) (50.25,59.165) (50.50,59.371) (50.75,59.578) (51.00,59.784) (51.25,59.991) (51.50,60.199) (51.75,60.407) (52.00,60.615) (52.25,60.824) (52.50,61.033) (52.75,61.243) (53.00,61.453) (53.25,61.663) (53.50,61.874) (53.75,62.085) (54.00,62.296) (54.25,62.508) (54.50,62.720) (54.75,62.933) (55.00,63.145) (55.25,63.359) (55.50,63.572) (55.75,63.786) (56.00,64.000) (56.25,64.214) (56.50,64.429) (56.75,64.644) (57.00,64.860) (57.25,65.075) (57.50,65.291) (57.75,65.508) (58.00,65.724) (58.25,65.941) (58.50,66.158) (58.75,66.376) (59.00,66.593) (59.25,66.811) (59.50,67.029) (59.75,67.248) (60.00,67.467) (60.25,67.686) (60.50,67.905) (60.75,68.124) (61.00,68.344) (61.25,68.564) (61.50,68.785) (61.75,69.005) (62.00,69.226) (62.25,69.447) (62.50,69.668) (62.75,69.889) (63.00,70.111) (63.25,70.333) (63.50,70.555) (63.75,70.777) (64.00,71.000)};
  \draw[gray!70,dashed] (0,44) -- (64,44);
  \draw[black!50,very thin] plot coordinates {(7,71.0) (8,64.0) (9,65.0) (10,58.0) (11,55.0) (12,52.0) (13,53.0) (14,46.0) (15,47.0) (16,44.0) (17,45.0) (18,46.0) (19,47.0) (20,44.0) (21,45.0) (22,44.0) (23,45.0) (24,44.0) (25,45.0) (26,46.0) (27,47.0) (28,44.0) (29,45.0) (30,46.0) (31,47.0) (32,46.0) (33,47.0) (34,48.0) (35,49.0) (36,50.0) (37,51.0) (38,52.0) (39,53.0) (40,52.0) (41,53.0) (42,54.0) (43,55.0) (44,55.0) (45,56.0) (46,57.0) (47,58.0) (48,58.0) (49,59.0) (50,60.0) (51,61.0) (52,62.0) (53,63.0) (54,64.0) (55,65.0) (56,64.0) (57,65.0) (58,66.0) (59,67.0) (60,68.0) (61,69.0) (62,70.0) (63,71.0) (64,71.0)};
  \path[fill=white,draw=black] (7,71.0) circle[radius=1.15pt];
  \path[fill=black] (8,64.0) circle[radius=1.15pt];
  \path[fill=white,draw=black] (9,65.0) circle[radius=1.15pt];
  \path[fill=black] (10,58.0) circle[radius=1.15pt];
  \path[fill=white,draw=black] (11,55.0) circle[radius=1.15pt];
  \path[fill=black] (12,52.0) circle[radius=1.15pt];
  \path[fill=white,draw=black] (13,53.0) circle[radius=1.15pt];
  \path[fill=black] (14,46.0) circle[radius=1.15pt];
  \path[fill=white,draw=black] (15,47.0) circle[radius=1.15pt];
  \path[fill=black] (16,44.0) circle[radius=1.15pt];
  \path[fill=white,draw=black] (17,45.0) circle[radius=1.15pt];
  \path[fill=black] (18,46.0) circle[radius=1.15pt];
  \path[fill=white,draw=black] (19,47.0) circle[radius=1.15pt];
  \path[fill=black] (20,44.0) circle[radius=1.15pt];
  \path[fill=white,draw=black] (21,45.0) circle[radius=1.15pt];
  \path[fill=black] (22,44.0) circle[radius=1.15pt];
  \path[fill=white,draw=black] (23,45.0) circle[radius=1.15pt];
  \path[fill=black] (24,44.0) circle[radius=1.15pt];
  \path[fill=white,draw=black] (25,45.0) circle[radius=1.15pt];
  \path[fill=black] (26,46.0) circle[radius=1.15pt];
  \path[fill=white,draw=black] (27,47.0) circle[radius=1.15pt];
  \path[fill=black] (28,44.0) circle[radius=1.15pt];
  \path[fill=white,draw=black] (29,45.0) circle[radius=1.15pt];
  \path[fill=black] (30,46.0) circle[radius=1.15pt];
  \path[fill=white,draw=black] (31,47.0) circle[radius=1.15pt];
  \path[fill=black] (32,46.0) circle[radius=1.15pt];
  \path[fill=white,draw=black] (33,47.0) circle[radius=1.15pt];
  \path[fill=black] (34,48.0) circle[radius=1.15pt];
  \path[fill=white,draw=black] (35,49.0) circle[radius=1.15pt];
  \path[fill=black] (36,50.0) circle[radius=1.15pt];
  \path[fill=white,draw=black] (37,51.0) circle[radius=1.15pt];
  \path[fill=black] (38,52.0) circle[radius=1.15pt];
  \path[fill=white,draw=black] (39,53.0) circle[radius=1.15pt];
  \path[fill=black] (40,52.0) circle[radius=1.15pt];
  \path[fill=white,draw=black] (41,53.0) circle[radius=1.15pt];
  \path[fill=black] (42,54.0) circle[radius=1.15pt];
  \path[fill=white,draw=black] (43,55.0) circle[radius=1.15pt];
  \path[fill=black] (44,55.0) circle[radius=1.15pt];
  \path[fill=white,draw=black] (45,56.0) circle[radius=1.15pt];
  \path[fill=black] (46,57.0) circle[radius=1.15pt];
  \path[fill=white,draw=black] (47,58.0) circle[radius=1.15pt];
  \path[fill=black] (48,58.0) circle[radius=1.15pt];
  \path[fill=white,draw=black] (49,59.0) circle[radius=1.15pt];
  \path[fill=black] (50,60.0) circle[radius=1.15pt];
  \path[fill=white,draw=black] (51,61.0) circle[radius=1.15pt];
  \path[fill=black] (52,62.0) circle[radius=1.15pt];
  \path[fill=white,draw=black] (53,63.0) circle[radius=1.15pt];
  \path[fill=black] (54,64.0) circle[radius=1.15pt];
  \path[fill=white,draw=black] (55,65.0) circle[radius=1.15pt];
  \path[fill=black] (56,64.0) circle[radius=1.15pt];
  \path[fill=white,draw=black] (57,65.0) circle[radius=1.15pt];
  \path[fill=black] (58,66.0) circle[radius=1.15pt];
  \path[fill=white,draw=black] (59,67.0) circle[radius=1.15pt];
  \path[fill=black] (60,68.0) circle[radius=1.15pt];
  \path[fill=white,draw=black] (61,69.0) circle[radius=1.15pt];
  \path[fill=black] (62,70.0) circle[radius=1.15pt];
  \path[fill=white,draw=black] (63,71.0) circle[radius=1.15pt];
  \path[fill=black] (64,71.0) circle[radius=1.15pt];
  \node[right,font=\scriptsize] at (64,71.0) {$x+2^6\cdot 7/x$};
  \node[font=\scriptsize] at (23,76) {$[2m,2^{n-1}]$};
\end{tikzpicture}
  \caption{The function $g_{6,7}(x)=x+2^6\delta_x(7)$ of Lemma~\ref{lem:one_variable}, with filled dots for even and hollow dots for odd $x$ (Lemma~\ref{lem:parity}). All minimisers lie in the shaded window $[2m,2^{n-1}]=[14,32]$
  (Lemma~\ref{lem:window}), above the lower bound $x+2^6\cdot7/x$ (grey curve) coming from the Harris--Kleitman inequality. The dashed line is the minimum $44$. \aifig}\label{fig:g67}
\end{figure}
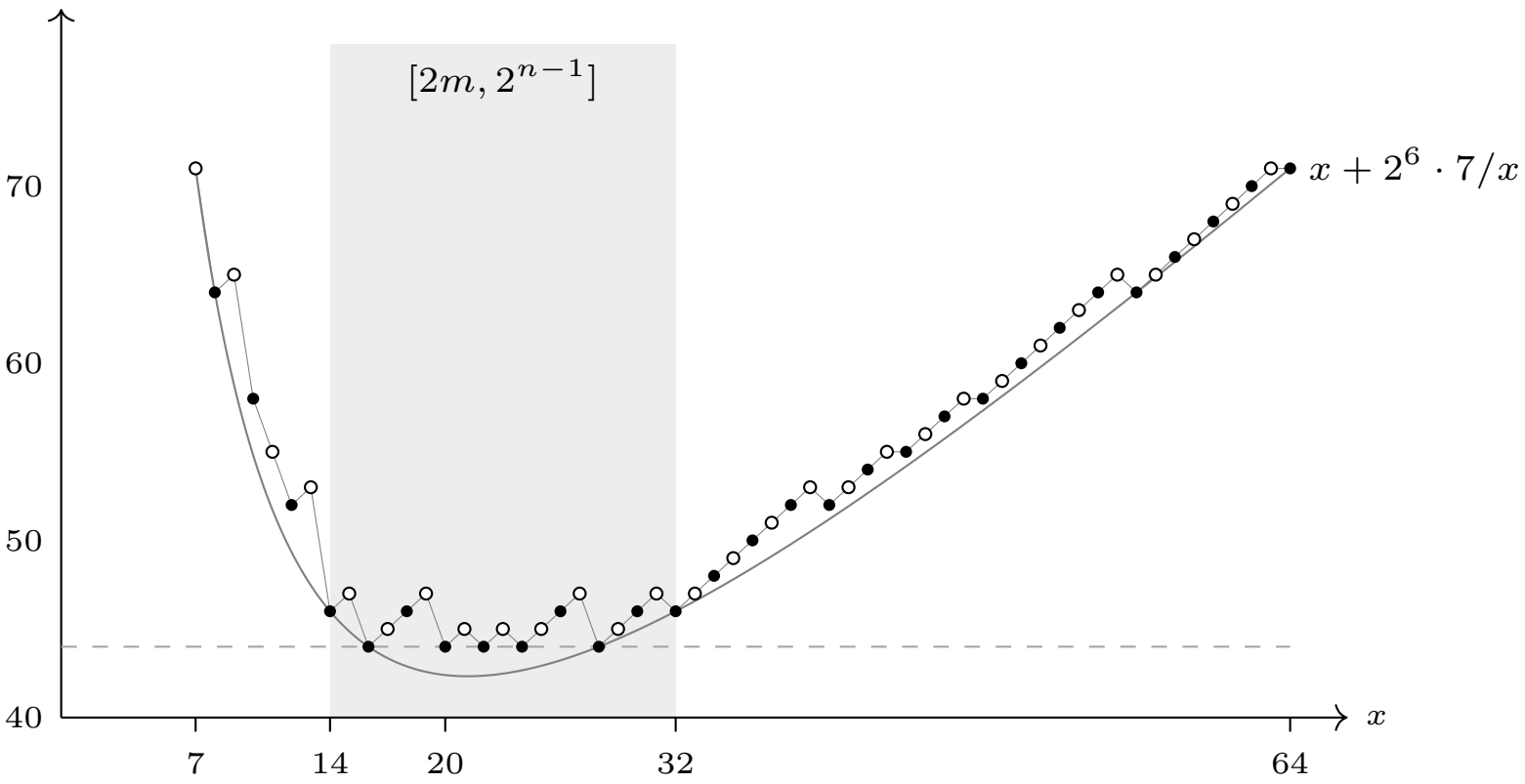

\begin{remark}\label{rem:sq_lex_witness}
Let $1\le m\le 2^n$.
\begin{enumerate}[label=(\alph*)]
  \item If $x$ minimises $g_{n,m}$ and $y=2^n\delta_x(m)$, then $\F=\Isq{x}\cap\Irl{y}$ has exactly $m$ members by Lemma~\ref{lem:one_variable}\ref{item:one_variable_y} and Theorem~\ref{thm:DKW},
  and $\lvert\ud{\F}\rvert\le x+y-m=\Phi(n,m)$. So there is always a witness family of the form $\Isq{x}\cap\Irl{y}$.
  \item The order $\le_\ast$ picks such a minimiser for every $m$: $a_m$ minimises $g_{n,m}$, and $b_m=2^n\delta_{a_m}(m)$. Indeed, $\lvert\Isq{a_m}\cap\Irl{b_m}\rvert=m$ by Proposition~\ref{prop:grid},
  so $b_m\ge 2^n\delta_{a_m}(m)$ by Lemma~\ref{lem:one_variable}\ref{item:one_variable_y}, and by Theorem~\ref{thm:main} and Lemma~\ref{lem:one_variable}\ref{item:one_variable_g},
  \[a_m+b_m-m=\Phi(n,m)\le g_{n,m}(a_m)-m=a_m+2^n\delta_{a_m}(m)-m.\]
  For $n=6$ and $m=7$, Figure~\ref{fig:g67} shows that $g_{6,7}$ attains its minimum $44=\Phi(6,7)+7$ at $x\in\{16,20,22,24,28\}$, and $a_7=20$.
\end{enumerate}
\end{remark}

The minimisation of $g_{n,m}$ can be restricted to even $x$ in a window around $\sqrt{2^nm}$.
\begin{lemma}\label{lem:parity}
    Let $1\le m\le x<2^n$, where $x=2t+1$ is odd. Then $g_{n,m}(x)>g_{n,m}(x-1)$ if $m\le t$, and $g_{n,m}(x)\geq g_{n,m}(x+1)$ if $m>t$.
    As a consequence, the minimum of $g_{n,m}$ is always attained at an even $x$.
\end{lemma}
\begin{proof}
    If $m\leq t$, then $x-1\geq m$, and $\delta_{2t+1}(m)=\frac12\delta_t(m)=\delta_{2t}(m)$ by~\eqref{eq:def_delta}, hence
    \[g_{n,m}(x)=x+2^n\delta_{2t}(m)>x-1+2^n\delta_{2t}(m)=g_{n,m}(x-1).\]
    If $m>t$, then $\delta_{2t+1}(m)=\frac12+\frac12\delta_{t+1}(m-t)$ by~\eqref{eq:def_delta}. As $x<2^n$, we have $t+1\le 2^{n-1}$, and Lemma~\ref{lem:prop_delta}\ref{item:delta_inc} with $r=n-1$
    gives $\delta_{t+1}(m-t)\geq\delta_{t+1}(m-t-1)+2^{1-n}$. Moreover, $\delta_{2t+2}(m)=\frac12+\frac12\delta_{t+1}(m-t-1)$: for $m\ge t+2$ this is~\eqref{eq:def_delta}, and for $m=t+1$ both sides
    are equal to $\frac12$. Hence
    \begin{align*}
    g_{n,m}(x)&=x+2^{n-1}+2^{n-1}\delta_{t+1}(m-t)\geq x+1+2^{n-1}+2^{n-1}\delta_{t+1}(m-t-1)\\
    &=x+1+2^n\delta_{2t+2}(m)=g_{n,m}(x+1).
    \end{align*}
    So for every odd $x$, one of its neighbours $x\pm1\in[m,2^n]$ satisfies $g_{n,m}(x\pm1)\le g_{n,m}(x)$, which proves the last statement.
\end{proof}

\begin{lemma}\label{lem:window}
    Let $1\leq m\leq 2^{n-2}$. If $x<2m$ or $x>2^{n-1}$ then $g_{n,m}(x)>g_{n,m}(2^{n-1})=2^{n-1}+2m$.
\end{lemma}
\begin{proof}
    By Lemma~\ref{lem:prop_delta}\ref{item:delta_2powers} with $r=n-1$, $g_{n,m}(2^{n-1})=2^{n-1}+2^n\cdot m/2^{n-1}=2^{n-1}+2m$.
    By Lemma~\ref{lem:one_variable}\ref{item:one_variable_y} and Theorem~\ref{thm:DKW}, the families $\Isq{x}$ and $\Irl{y}$ with $y=2^n\delta_x(m)$ have exactly $m$ common members, so the Harris--Kleitman inequality
    (Lemma~\ref{lem:HK_ineq}) gives $m\le x\delta_x(m)$, hence
    \[g_{n,m}(x)\geq x+\frac{2^nm}{x}.\]
    The right-hand side is strictly decreasing for $x\le\sqrt{2^nm}$ and strictly increasing for $x\ge\sqrt{2^nm}$, and $m\le 2^{n-2}$ implies $2m\le\sqrt{2^nm}\le 2^{n-1}$.
    Hence for $x<2m$ we have $g_{n,m}(x)>2m+(2^nm)/(2m)=2m+2^{n-1}$, and for $x>2^{n-1}$ we have $g_{n,m}(x)>2^{n-1}+(2^nm)/(2^{n-1})=2^{n-1}+2m$.
\end{proof}
We now have all the ingredients for our proof of the recursion.
\begin{theorem}[{\cite[Theorem 1.1]{Gowty2024}}]\label{thm:recursion}
    The numbers $\Phi(n,m)$ satisfy the recursion~\eqref{eq:GHM-recursion}, with the initial values given in Theorem~\ref{thm:known}\ref{item:GHM-recursion}.
\end{theorem}
\begin{proof}
For $n\le 1$, every nonempty family $\F\subseteq2^{[n]}$ satisfies $\ud{\F}=2^{[n]}$, which gives the initial values. Let $n\ge 2$. Note that $\Phi(n,\cdot)$ is nondecreasing,
because removing a member of a family does not increase the number of comparable sets.
\begin{description}
  \item[Case 1 ($m\leq 2^{n-2}$)] For $m=0$ both sides of~\eqref{eq:GHM-recursion} are $0$, so let $m\ge 1$. For $m\le x\le 2^{n-2}$ we have $\delta_{2x}(m)=\frac12\delta_x(m)$ by~\eqref{eq:def_delta}, and hence
  \begin{equation}\label{eq:doubling}
    g_{n,m}(2x)=2x+2^{n-1}\delta_x(m)=2g_{n-2,m}(x).
  \end{equation}
  Let $x\in[m,2^{n-2}]$ be a minimiser of $g_{n-2,m}$, so that $\Phi(n-2,m)=g_{n-2,m}(x)-m$ by Lemma~\ref{lem:one_variable}\ref{item:one_variable_g}. Using Lemma~\ref{lem:one_variable}\ref{item:one_variable_g} for $n$ and~\eqref{eq:doubling},
  \[\Phi(n,m)\leq g_{n,m}(2x)-m=2g_{n-2,m}(x)-m=2\Phi(n-2,m)+m.\]
  Conversely, by Lemmas~\ref{lem:parity} and~\ref{lem:window} there is an even minimiser $x\in[2m,2^{n-1}]$ of $g_{n,m}$, say $x=2t$ with $t\in[m,2^{n-2}]$. Using~\eqref{eq:doubling} again,
  \[\Phi(n,m)=g_{n,m}(2t)-m=2g_{n-2,m}(t)-m\geq2\left(\Phi(n-2,m)+m\right)-m=2\Phi(n-2,m)+m.\]
  \item[Case 2 ($m>2^{n-2}$)] By Lemma~\ref{lem:duality}, $\Phi(n,m)=2^n-s$, where $s$ is the greatest element of $\{0,1,\dots,2^n\}$
  with $\Phi(n,s)\le 2^n-m$. By Case~1, $\Phi(n,2^{n-2})=2\Phi(n-2,2^{n-2})+2^{n-2}=3\cdot2^{n-2}>2^n-m$, and as $\Phi(n,\cdot)$ is nondecreasing, $s<2^{n-2}$. So $s$ is also the
  greatest element of $\{0,1,\dots,2^{n-2}\}$ with $\Phi(n,s)\le 2^n-m$, as claimed in~\eqref{eq:GHM-recursion}.\qedhere
\end{description}
\end{proof}

\section{Optimality and the closed formula}\label{sec:optimality}
We now complete the proof of Theorem~\ref{thm:main} by combining Corollary~\ref{cor:phi_recursion}, which says that the numbers $\lvert\ud{\F_m}\rvert$ satisfy the recursion~\eqref{eq:GHM-recursion},
with Theorem~\ref{thm:recursion}, which says that the numbers $\Phi(n,m)$ satisfy the same recursion. Theorem~\ref{thm:recursion} was first proved in~\cite[Theorem~1.1]{Gowty2024} by a generalised shifting argument;
the proof in Section~\ref{sec:independent_proof} uses the theorem of Daykin, Kleitman and West instead, so that the argument below does not depend on generalised shifting.
\begin{proof}[Proof of Theorem~\ref{thm:main}\ref{item:main_opt}]
Let $\phi_n(m)=\lvert\ud{{\F^{(n)}_m}}\rvert$ as in Corollary~\ref{cor:phi_recursion}. We show $\phi_n(m)=\Phi(n,m)$ for $0\le m\le 2^n$ by induction on $n$, using Theorem~\ref{thm:recursion}.
For $n\le 1$, the claim follows from Corollary~\ref{cor:phi_recursion}(i) and Theorem~\ref{thm:recursion}, as the initial values coincide. Let $n\ge 2$, and assume the claim holds for $n-2$.
\begin{description}
  \item[Case 1 ($m\le 2^{n-2}$)] By Corollary~\ref{cor:phi_recursion}(ii), the induction hypothesis and Theorem~\ref{thm:recursion},
  \[\phi_n(m)=2\phi_{n-2}(m)+m=2\Phi(n-2,m)+m=\Phi(n,m).\]
  \item[Case 2 ($m>2^{n-2}$)] By Case~1, $\phi_n(s)=\Phi(n,s)$ for $0\le s\le 2^{n-2}$. Hence Corollary~\ref{cor:phi_recursion}(iii) and Theorem~\ref{thm:recursion} imply
  \[\phi_n(m)=2^n-\max\{s\le 2^{n-2}\,:\,\phi_n(s)\le 2^n-m\}=2^n-\max\{s\le 2^{n-2}\,:\,\Phi(n,s)\le 2^n-m\}=\Phi(n,m).\qedhere\]
\end{description}
\end{proof}

Combining Theorem~\ref{thm:main} with Proposition~\ref{prop:ab}, we recover the closed formula of Gowty, Horsley and Mammoliti.
\begin{corollary}[{\cite[Theorem 1.3]{Gowty2024}}]\label{cor:closed_formula}
Let $1\le m\le 2^{n}$, let $k$ be such that $\kappa k(k-1)\leq m<\kappa k(k+1)$, and put $t=m-\kappa k(k-1)$. Then
\[\Phi(n,m)\;=\;M\bigl(2k-1+2\delta_{2\kappa k}(t)\bigr)-m.\]
\end{corollary}
\begin{proof}
By Theorem~\ref{thm:main}, $\Phi(n,m)=\lvert\ud{\F_m}\rvert=a_m+b_m-m$, and by Proposition~\ref{prop:ab}, $a_m+b_m=M\bigl(2k-1+2\delta_{2\kappa k}(t)\bigr)$.
\end{proof}
Note that $M=\sqrt{\kappa2^n}$ by~\eqref{eq:sidelength}, so that this is the formula in Theorem~\ref{thm:known}\ref{item:GHM-formula}.

\subsection*{Algorithmic consequences}
Theorem~\ref{thm:main}, Proposition~\ref{prop:ab} and Corollary~\ref{cor:closed_formula} have some simple algorithmic consequences.
\begin{enumerate}[label=(\alph*)]
  \item \emph{Computing $\Phi(n,m)$.} The number $k$ in Corollary~\ref{cor:closed_formula} is $k=\bigl\lfloor\bigl(1+\sqrt{1+4\lfloor m/\kappa\rfloor}\bigr)/2\bigr\rfloor$, which can be computed with one integer square root.
  As $2\kappa k\le 2\kappa 2^h=2M$, the number $D=2M\delta_{2\kappa k}(t)$ is an integer by Lemma~\ref{lem:prop_delta}\ref{item:delta_integer}, and~\eqref{eq:def_delta} computes it by a binary search taking at most $\lceil\log_2(2\kappa k)\rceil\le\lceil n/2\rceil+1$ steps, and $\Phi(n,m)=M(2k-1)+D-m$. So $\Phi(n,m)$ can be computed with $O(n)$ arithmetic operations on integers with $O(n)$ bits. The same procedure gives $a_m$ and $b_m$ (Proposition~\ref{prop:ab}): one of them is $Mk$ and the other one is $M(k-1)+D$.
  \item \emph{Membership in the extremal families.} By Theorem~\ref{thm:main}\ref{item:main_intersection} and the descriptions $\Isq{x}=\{A\,:\,\val(A)<x\}$ and $\Irl{y}=\{A\,:\,\val(\rho A)\ge 2^n-y\}$,
  \[A\in\F_m\iff\val(A)<a_m\ \text{ and }\ \val(\rho A)\ge 2^n-b_m.\]
  Together with~(a), this decides in time $O(n)$ whether a given set $A$ belongs to the $m$-th extremal family $\F_m$, without generating $\F_m$.
  \item \emph{Pruned bit reversal.} The quantities in Lemma~\ref{lem:beta-delta} and in Section~\ref{sec:independent_proof} appear in signal processing, in the analysis of pruned bit-reversal
  interleavers~\cite{Mansour2013,Mansour2013a}. For $1\le k\le 2^r$, the \emph{pruned bit-reversal permutation} of length $k$ maps $x\in\{0,\dots,k-1\}$ to $\beta_r(x+\Delta_x)$, where $x+\Delta_x$ is the $(x+1)$-th smallest
  $y\in\{0,\dots,2^r-1\}$ with $\beta_r(y)<k$, and $\Delta_x$ is called the \emph{pruning gap}. As $\beta_r$ is an involution, these $y$ are the elements of $\beta_r(\{0,\dots,k-1\})$, so Lemma~\ref{lem:beta-delta} gives the closed expression
  \[x+\Delta_x=\lambda_{x+1}(k)=2^r\bigl(1-\delta_k(k-x)\bigr),\]
  which can be evaluated with the binary search described in~(a). In~\cite{Mansour2013a}, the pruning gap is computed by a fixed-point iteration whose steps are evaluated by a recursion of logarithmic depth.
  Similarly, the intersection sizes $\mu_n(x,y)=\#\{t<x\,:\,\beta_n(t)\ge 2^n-y\}$ of Section~\ref{sec:independent_proof} (see the proof of Lemma~\ref{lem:one_variable}) are the \emph{outlier counts} of~\cite{Mansour2013a}.
\end{enumerate}

\section{Concluding remarks and open questions}\label{sec:conclusion}
By Theorem~\ref{thm:structure}, the witness families for the values of $m$ with $m2^n$ a square are exactly the products from Lemma~\ref{lem:product}.
For general $m$, products still give an upper bound on $\Phi(n,m)$. Let $u,v\le 2^n$ be positive integers with $uv=2^nm$. As $2^n$ divides $uv$, there is an $x\in[0,n]$ such that
$2^{n-x}$ divides $u$ and $2^x$ divides $v$, so that $u=\alpha2^{n-x}$ and $v=\beta2^x$ with $\alpha\leq 2^x$ and $\beta\leq 2^{n-x}$. The product of a downset of size $\alpha$ in $2^{[x]}$
and an upset of size $\beta$ in $2^{[x+1,n]}$ has $m$ elements and $u+v-m$ comparable sets by Lemma~\ref{lem:product}. Pairs with $u>2^n$ or $v>2^n$ can be ignored: for them $u+v>2^n+m$, because $t\mapsto t+2^nm/t$ is
increasing for $t\ge\sqrt{2^nm}$, whereas the pair $(2^n,m)$ gives $u+v=2^n+m$. It follows that
\[\Phi(n,m)\leq U(n,m)\coloneqq\min\left\{u+v\,:\,uv=2^nm,\ u,v\in\nats\right\}-m.\]
Equality holds if $m2^n$ is a square, for $m=\kappa k(k+1)$ (where $\HH_k$ is a product witness family, see Remark~\ref{rem:products}), and also for all $m$ in certain windows around the powers of $2$ (\cite[Cor.~4.5]{Gowty2024}),
but not in general: for instance, $\Phi(6,8)=38<40=U(6,8)$. This raises the following question.
\begin{question}\label{q:products}
For which pairs $(n,m)$ is some product as in Lemma~\ref{lem:product} an $(n,m)$-witness family, and what do the witness families look like for these pairs?
\end{question}
More generally, Theorem~\ref{thm:structure} describes all witness families when $m2^n$ is a square, and Remark~\ref{rem:sq_lex_witness} shows that there is always a witness family of the form $\Isq{x}\cap\Irl{y}$.
\begin{question}\label{q:all_witnesses}
Describe all $(n,m)$-witness families for general $m$.
\end{question}

The order $\le_\ast$ is far from being the only total order on $2^{[n]}$ all of whose initial segments are witness families. For $n=4$, we have $\Phi(4,m)=16$ for $m\ge 10$, so only the first ten sets matter,
and a computer search shows that there are $80\,640$ chains $\F_1\subset\F_2\subset\dots\subset\F_{10}$ of witness families with $\lvert\F_m\rvert=m$. Of these, $1\,344$ satisfy the conjugation identity
$\F_{m^\ast}=2^{[4]}\setminus\rho(\ud{\F_m})$ of Proposition~\ref{prop:conjugation} for all $m\le 10$, and $120$ consist of families of the form $\Isq{x}\cap\Irl{y}$. So neither property~\ref{item:main_intersection}
of Theorem~\ref{thm:main} (which implies~\ref{item:main_closures} by Lemma~\ref{lem:sq_lex_closure}) nor the conjugation identity alone characterises the order $\le_\ast$.
\begin{question}\label{q:characterise}
Which natural properties characterise the order $\le_\ast$, up to the symmetries of the problem?
\end{question}
By Remark~\ref{rem:sq_lex_witness}\,(b), $a_m$ minimises the function $g_{n,m}$ of Lemma~\ref{lem:one_variable}. Our proof of this fact goes through the recursion~\eqref{eq:GHM-recursion}.
\begin{question}\label{q:direct}
Is there a direct proof that $a_m$ minimises $g_{n,m}$? Such a proof would give a proof of Theorem~\ref{thm:main}\ref{item:main_opt} that does not use the recursion~\eqref{eq:GHM-recursion}.
\end{question}
There is evidence that it may be possible to consider certain structural aspects of $\Phi(n,m)$ to provide a
closed-form formula for $\Phi(n,m)$. The evidence is provided by consideration of the geometry of $\Phi(n,m)$
and the \emph{marginal value} sequence $(\Phi(n,m)-\Phi(n,m-1))_{m=1,2,\dots,2^n}$. It is a problem of current
interest to determine the validity and usefulness of this approach.

The theorem of Daykin, Kleitman and West holds more generally for products of chains (see the proof of Theorem~\ref{thm:DKW}), and the vertex-isoperimetric problem makes sense for the comparability graph of any poset.
\begin{question}\label{q:posets}
Is there an explicit order with the properties of Theorem~\ref{thm:main} for the comparability graphs of other posets, for instance for products of chains?
\end{question}
For a related problem on a single layer, nested solutions do not exist. For a family $\F$ of $k$-subsets of $[n]$, the \emph{double-sided shadow} of $\F$ consists of the $(k-1)$-sets and the $(k+1)$-sets which are comparable to at least one member of $\F$.
Bashov~\cite{Bashov2013b} showed that, in general, there is no Kruskal--Katona type theorem for the minimisation of the double-sided shadow, that is, there is no total order on the $k$-subsets of $[n]$ all of whose initial segments
minimise the size of the double-sided shadow among all families of the same size. Partial results on the minimum are in~\cite{Bashov2011a,Bashov2011,Bashov2013}.
\begin{question}\label{q:bashov}
Determine, for all $n$, $k$ and $m$, the minimum size of the double-sided shadow of a family of $m$ subsets of $[n]$ of size $k$, or at least its asymptotic behaviour.
\end{question}

\section*{Declaration of generative AI and AI-assisted technologies in the manuscript preparation process}
During the preparation of this work the authors used generative AI in order to draft and revise the exposition; to
implement the tables, the figures (through Python scripts generating Ti\emph{k}Z code) and the \LaTeX{} source;
to check notation, cross-references and proof dependencies for consistency; and to restructure the paper. After using this tool, the authors reviewed and edited the content as needed and take full responsibility for the content of the published article.

\bibliography{antichains}{}
\bibliographystyle{amsplain}

\end{document}